\documentclass[11pt,letterpaper,leqno]{amsart}

\usepackage[margin=1in]{geometry}
\usepackage[T1]{fontenc}
\usepackage{lmodern}
\ifdefined\pdfgentounicode
  \input{glyphtounicode}
  \pdfglyphtounicode{integraldisplay}{222B}
  \pdfglyphtounicode{integraltext}{222B}
  \pdfglyphtounicode{summationdisplay}{2211}
  \pdfglyphtounicode{summationtext}{2211}
  \pdfglyphtounicode{radicalbig}{221A}
  \pdfglyphtounicode{radicalBig}{221A}
  \pdfglyphtounicode{radicalbigg}{221A}
  \pdfglyphtounicode{radicalBigg}{221A}
\fi
\usepackage[expansion=false]{microtype}
\usepackage{amsmath,amssymb,amsthm,mathtools}
\allowdisplaybreaks[1]
\usepackage[colorlinks=true,linkcolor=blue,citecolor=blue,urlcolor=blue]{hyperref}
\numberwithin{equation}{section}

\newtheorem{theorem}{Theorem}[section]
\newtheorem{lemma}[theorem]{Lemma}
\newtheorem{proposition}[theorem]{Proposition}
\newtheorem{corollary}[theorem]{Corollary}

\DeclareMathOperator{\tr}{tr}

\newcommand{\SSS}{\mathbb{S}^{2n+1}}
\newcommand{\HH}{\nabla_H}
\date{}
\hypersetup{pdftitle={The sharp Aubin inequality on the CR sphere},
 pdfauthor={Juncheng Wei, Zetian Yan},
 pdfkeywords={Sobolev inequalities, CR sphere, barycenter, second variation}}

\begin{document}

\title[Sharp Aubin inequalities on CR sphere]
{Sharp Aubin inequalities on CR sphere}

\author{Juncheng Wei}
\address{(J. Wei) Department of Mathematics, The Chinese University of Hong~Kong, Shatin, N.T., Hong~Kong}
\email{wei@math.cuhk.edu.hk}

\author{Zetian Yan}
\address{(Z. Yan) Department of Mathematics, The Chinese University of Hong~Kong, Shatin, N.T., Hong~Kong}
\email{zetianyan@cuhk.edu.hk}


\begin{abstract}
We prove that for every $n\ge1$ and every $u\in S^{1,2}(\SSS)$ satisfying the
zero-barycenter condition $\int_{\SSS}\xi|u|^{2+\frac2n}d\sigma=0$, we have
\[
 \Big(\int_{\SSS}|u|^{2+\frac2n}d\sigma\Big)^{\frac n{n+1}}
 \le\int_{\SSS}|u|^2d\sigma+
 \frac{2^{-\frac1{n+1}}}{n^2}\int_{\SSS}|\HH u|^2d\sigma,
\]
where $d\sigma$ is the normalized surface measure and $\HH$ is the horizontal
gradient on the unit CR sphere. Both coefficients on the right-hand side are
optimal, and equality holds if and only if $u$ is constant. 
\end{abstract}
\maketitle

\section{Introduction}\label{sec:intro}

Let $n\ge1$ and equip the unit sphere $\SSS\subset\mathbb C^{n+1}$
with its standard CR structure and normalized surface measure $d\sigma$.
We write $\xi=(\xi_1,\ldots,\xi_{n+1})$ for the position vector, $J$ for the complex structure and $T(\xi)=J\xi$ for the Reeb vector field. The vector fields
\[
 T_j=\frac{\partial}{\partial\xi_j}-\overline{\xi}_j\sum_{k=1}^{n+1}\xi_k \frac{\partial}{\partial\xi_k}, \qquad j=1,\ldots,n+1,
\]
span $T^{1,0}\SSS$. The horizontal gradient and the sub-Laplacian are given by
\[
 \HH u=2\sum_{j=1}^{n+1}
 \big((T_ju)\overline T_j+(\overline T_ju)T_j\big),
 \qquad
 \Delta_H=2\sum_{j=1}^{n+1}
 (T_j\overline T_j+\overline T_jT_j).
\]
Throughout the paper we set
\[
 Q=2n+2,\qquad p=\frac{2Q}{Q-2}=2+\frac2n,\qquad
 \alpha=2^{-\frac2Q},\qquad \beta=\frac{\alpha}{n^2}.
\]
We denote the Folland--Stein space by $S^{1,2}(\SSS)$ the completion of $C^\infty(\SSS)$ with respect to the norm $(\|u\|_2^2+\|\HH u\|_2^2)^{\frac{1}{2}}$.
All norms and scalar products on the sphere are taken with respect to $d\sigma$.

The sharp CR Sobolev inequality of Jerison and Lee \cite{JLsharp} states that
\begin{equation}\label{ordinary}
 \|u\|_p^2\le\langle u,\mathcal P_2u\rangle=\|u\|_2^2+\frac1{n^2}\|\HH u\|_2^2
\end{equation}
for every $u\in S^{1,2}(\SSS)$, where
$\mathcal P_2=I-\frac1{n^2}\Delta_H$ is the CR conformal sub-Laplacian.
Equality holds precisely for constant multiples of
$|1-e\cdot(\xi+\mathrm iJ\xi)|^{-n}$ with $e\in\mathbb R^Q$
and $|e|<1$. The corresponding inequality on the Heisenberg group
goes back to Folland and Stein \cite{FS}, and its sharp form is
equivalent to \eqref{ordinary} via the Cayley transform.
More generally, sharp CR Sobolev inequalities of fractional order
follow by duality from the sharp Hardy--Littlewood--Sobolev
inequalities of Frank and Lieb \cite{FL}.

In \cite{Yanhigher,Yan}, the second author established improved almost sharp Sobolev inequalities on $\SSS$ under moment constraints, first for operators of higher integral order \cite{Yanhigher} and subsequently for operators of both integral and fractional orders \cite{Yan}.
One motivation for these inequalities was to give a direct proof of the existence of minimizers for the CR Sobolev inequalities. Indeed, by conformal invariance, we may assume that each element of a minimizing sequence has unit $L^p$ norm and satisfies the zero-barycenter condition
\begin{equation}\label{center}
 \int_{\SSS}\xi|u|^p\,d\sigma=0 .
\end{equation}
For $\mathcal P_2$, the improved almost sharp Sobolev inequality in \cite{Yan}
states that for every $\varepsilon>0$ there exists $C_\varepsilon>0$
such that
\begin{equation}\label{almost}
 \|u\|_p^2\le(\beta+\varepsilon)\|\HH u\|_2^2
 +C_\varepsilon\|u\|_2^2
\end{equation}
for every $u\in S^{1,2}(\SSS)$ satisfying \eqref{center}.

The key observation in \cite{Yan} is that any strict improvement of the leading coefficient in \eqref{ordinary} suffices to exclude zero as a weak limit of a minimizing sequence, without knowing the explicit value of the best constant. Indeed, suppose that a normalized minimizing
sequence satisfying \eqref{center} converges weakly to zero in $S^{1,2}(\SSS)$. By compactness, it converges strongly to zero in $L^2(\SSS)$. Since $\langle u,\mathcal P_2u\rangle\to1$ in our normalization, it follows that $\|\HH u\|_2^2\to n^2$. Passing to
the limit in \eqref{almost}, we obtain
\[
 1\le(\beta+\varepsilon)n^2=\alpha+n^2\varepsilon<1
\]
for sufficiently small $\varepsilon>0$, a contradiction.

In the preceding argument, the zero-barycenter condition \eqref{center}
arises naturally from the conformal invariance of the CR Sobolev inequalities.
In this paper we are interested in the sharp improved Sobolev inequality under
\eqref{center}. By \eqref{center}, any weak limit of the probability measures
$|u|^p\,d\sigma$ has zero barycenter and hence each of its atoms
has mass at most $1/2$. Furthermore, as in \cite{WYY}, we consider a family of
antipodally even functions connecting the constant function to two
antipodal bubbles. Fix $e\in\SSS$, write $x=e\cdot\xi$ and
$y=e\cdot J\xi$, and set
\[
 v_\tau=|\cosh\tau-(x+\mathrm i y)\sinh\tau|^{-n},
 \qquad
 u_\tau=\frac{v_\tau+v_{-\tau}}{\|v_\tau+v_{-\tau}\|_p},
 \qquad \tau\ge0.
\]
Each $v_\tau$ is an extremal of \eqref{ordinary} with unit $L^p$
norm, and $u_\tau$ satisfies \eqref{center}. We have $u_0=1$ and,
as $\tau\to\infty$,
\[
 u_\tau^p\,d\sigma\rightharpoonup
 \frac12(\delta_e+\delta_{-e}),\qquad
 \|u_\tau\|_2^2\to0,\qquad
 \|\HH u_\tau\|_2^2\to 2^{1-\frac2p}n^2=\frac1\beta.
\]
Thus, testing \eqref{almost} with $u_\tau$ at $\tau=0$ and letting
$\tau\to\infty$, we see that the coefficients of $\|u\|_2^2$ and
$\|\HH u\|_2^2$ cannot be smaller than one and $\beta$, respectively.
It is therefore natural to ask whether both optimal coefficients
can be attained simultaneously.

The difficulty in passing to the limit in \eqref{almost} is that
there is no uniform bound on $C_\varepsilon$ as $\varepsilon\to0$.
Without moment constraints, the existence of a finite lower-order
coefficient in the Sobolev inequality with the sharp leading coefficient
was established by Hebey and Vaugon \cite{HV} on compact Riemannian
manifolds and by Tang and Zhang \cite{TZ} on compact CR manifolds.

On the round sphere, the corresponding problem goes back to Aubin
\cite{Aubin79}, who proved the analogue of \eqref{almost}.
Hang and Wang \cite{HangWang} gave a new proof using concentration
compactness and extended the result to higher moment constraints.
Under the zero-barycenter condition, Chang and Yang \cite{CY} showed
that the coefficient of the Dirichlet energy can be decreased while
the coefficient of the $L^2$ term remains equal to one.
Frank, Jin, Wang and Xiong \cite{FJWX} obtained the sharp leading
coefficient with a finite lower-order coefficient.
The inequality with both optimal coefficients was proved by Wei, Yan
and Ye, first for antipodally even functions and axially symmetric
functions \cite{WYYeven}, and subsequently without any symmetry
assumption \cite{WYY}. See also Wei and Yan \cite{round} for a
Liouville theorem for the associated Euler--Lagrange equation.

In the limiting case, the analogous problem for the
Moser--Trudinger--Onofri inequality on $\mathbb S^2$ is the
Chang--Yang conjecture, which was proved by Gui and Moradifam
\cite{GM}. On the CR sphere, Branson, Fontana and Morpurgo
\cite{BFM} established the sharp Beckner--Onofri inequality for
CR-pluriharmonic functions. For recent improvements under moment
constraints, we refer to \cite{CL,LS}.

Our main result shows that both optimal coefficients can be attained
simultaneously on the CR sphere in every dimension.

\begin{theorem}\label{high-main}
Let $n\ge1$. For every real- or complex-valued function
$u\in S^{1,2}(\SSS)$ satisfying \eqref{center}, we have
\begin{equation}\label{target}
 \|u\|_p^2\le\alpha\langle u,\mathcal P_2u\rangle
 +(1-\alpha)\|u\|_2^2
 =\|u\|_2^2+\beta\|\HH u\|_2^2 .
\end{equation}
Both coefficients in the expression are optimal, and equality
holds if and only if $u$ is constant.
\end{theorem}

As an immediate consequence of Theorem~\ref{high-main}, we obtain
the following Liouville theorem for positive solutions of the
Euler--Lagrange equation with energy at most that of the constant
solution.

\begin{corollary}\label{cor:rigid}
Let $n\ge1$, $a\in\mathbb R$ and $b\in\mathbb R^Q$. Suppose that
$u$ is a smooth positive solution of
\begin{equation}\label{EL}
 u-\beta\Delta_Hu=(a+b\cdot\xi)u^{p-1},\quad
 \int_{\SSS}u^p\,d\sigma=1,\quad
 \int_{\SSS}\xi u^p\,d\sigma=0,\quad a\le1 .
\end{equation}
Then $u\equiv1$, $a=1$ and $b=0$.
\end{corollary}

\begin{proof}
Testing \eqref{EL} with $u$ and applying Theorem~\ref{high-main},
we obtain
\[
 1=\|u\|_p^2\le\|u\|_2^2+\beta\|\HH u\|_2^2=a\le1 .
\]
Thus equality holds in \eqref{target}, and hence $u\equiv1$ by
the normalization. Substituting into \eqref{EL} gives $a=1$
and $b=0$.
\end{proof}

The main idea of the proof, following \cite{WYY}, is to establish the instability of nonconstant critical points by considering suitable modifications of CR vector fields. To explain
the choice of these variations, recall that the functional
\[
 \|u\|_2^2+\beta\|\HH u\|_2^2
 =\alpha\langle u,\mathcal P_2u\rangle+(1-\alpha)\|u\|_2^2
\]
consists of a CR invariant term $\langle u,\mathcal P_2u\rangle$ and a lower-order term $\|u\|_2^2$.
Since both $\langle u,\mathcal P_2u\rangle$ and $\|u\|_p$ are
invariant under the action of CR automorphisms, the
variation of the functional along a CR vector field is
entirely determined by that of the $L^2$ norm.

Indeed, for a unit vector $e$, write $x=e\cdot\xi$ and
$y=e\cdot J\xi$, and let $u_{e,t}$ denote the CR deformation
of $u$ generated by the infinitesimal CR automorphism $\HH x+2yT$.
A direct computation gives
\[
 \left.\frac12\frac{d^2}{dt^2}\right|_{t=0}
 \|u_{e,t}\|_2^2
 =\int_{\SSS}(3x^2-y^2-1)u^2\,d\sigma.
\]
Summing over an orthonormal basis of $\mathbb R^Q$, we obtain
\[
 \left.\frac12\sum_e\frac{d^2}{dt^2}\right|_{t=0}
 \|u_{e,t}\|_2^2
 =-(Q-2)\|u\|_2^2<0.
\]
Thus, in the absence of the barycenter constraint, the CR
vector fields always provide a direction of negative second
variation. The difficulty is that these variations do not preserve
\eqref{center}. Our strategy is to modify the CR variations
so that they are tangent to both constraints and to show that, unless $u$ is constant, at least one of the modified variations still gives a negative second variation.

Another difficulty comes from the lack of compactness at the
critical exponent. Indeed, for the family $u_\tau$ introduced above,
\[
 \lim_{\tau\to\infty}
 \big(\|u_\tau\|_2^2+\beta\|\HH u_\tau\|_2^2\big)
 =\alpha 2^{\frac2Q}=1,
\]
which is precisely the energy of the constant function.
As in \cite{WYY}, we consider a relaxed minimization problem
which takes into account the masses and positions of the
concentration points.

To explain the main ideas, we assume for simplicity that there is no
concentration and consider a smooth positive solution of \eqref{EL}.
We write
\[
 r=\frac{\|u\|_2^2}{a},\qquad
 M=\int_{\SSS}\xi\xi^{\mathsf T}u^p\,d\sigma,\qquad
 m=\lambda_1(M)\ge\cdots\ge\lambda_Q(M).
\]
For the constant solution we have $r=1$ and $M=I/Q$, while along
the family $u_\tau$ we have $r\to0$ and $M\to e\otimes e$ as
$\tau\to\infty$.

The first difference lies in the choice of conformal variations
preserving the barycenter. For comparison, we use the superscript
${}^\circ$ to denote the corresponding quantities on the round
sphere $\mathbb S^Q$. In either case, $e$ denotes a unit vector in
the corresponding ambient space.

On $\mathbb S^Q$, the rotations fixing $e$ act transitively on
each level set of $x^\circ=e\cdot\xi^\circ$. As in \cite{WYY},
consider the conformal variation
\[
 Z_e^\circ=\nabla^\circ x^\circ\cdot\nabla^\circ u^\circ
 -nx^\circ u^\circ.
\]
The derivatives of the barycenter in the directions $x^\circ u^\circ$
and $Z_e^\circ$ are $pM^\circ e$ and $-B^\circ e$, respectively,
where
\[
 B^\circ=I-M^\circ.
\]
Thus, for any principal eigenvector $M^\circ e=m^\circ e$,
the two derivatives are parallel, and the modified conformal
variation
\[
 \Phi_e^\circ=Z_e^\circ+\frac{1-m^\circ}{pm^\circ}x^\circ u^\circ
\]
is tangent to both constraints.

On the CR sphere, every unitary transformation fixing $e$ also
fixes $Je$ and hence preserves both $x=e\cdot\xi$ and
$y=e\cdot J\xi$. The infinitesimal CR automorphism $\HH x+2yT$
induces the conformal variation
\[
 Z_e=\HH x\cdot\HH u+2yTu-nxu
     =\nabla x\cdot\nabla u+yTu-nxu.
\]
Both $xu$ and $Z_e$ preserve the $L^p$ norm to first order, and
the corresponding derivatives of the barycenter are
\[
 p\int_{\SSS}\xi u^{p-1}(xu)\,d\sigma=pMe,\qquad
 p\int_{\SSS}\xi u^{p-1}Z_e\,d\sigma=-Be,
\]
where
\[
 B=I-M+JMJ^{\mathsf T}.
\]
The additional term
\[
 JMJ^{\mathsf T}e=\int_{\SSS}yJ\xi u^p\,d\sigma
\]
comes from differentiation along the Reeb direction. Consequently,
$M$ and $B$ need not commute, and the two derivatives need not be
parallel even when $e$ is a principal eigenvector of $M$.
We therefore correct $Z_e$ by a general linear function of $\xi$
multiplied by $u$. More precisely, for every $e\in\mathbb R^Q$,
we define
\[
 \Phi_e=Z_e+\frac{(M^{-1}Be)\cdot\xi}{p}u.
\]
By construction, $\Phi_e$ is tangent to both constraints.
To recover a correction by a multiple of $xu$ as in \cite{WYY},
we consider the generalized eigenvalue problem
\[
 \rho=\max_{|e|=1}\frac{e^{\mathsf T}Me}{e^{\mathsf T}Be}
 =\max_{|e|=1}
 \frac{e^{\mathsf T}Me}
 {1-e^{\mathsf T}Me+(Je)^{\mathsf T}MJe}.
\]
For a maximizing vector $e$, we have $Me=\rho Be$ and hence
\[
 \Phi_e=Z_e+\frac1{p\rho}xu.
\]

A second difference arises in the choice of weights when summing
the second variations. In \cite{WYY}, we considered the weighted sum
\[
 \sum_{i=1}^{Q+1}w_i^\circ
 \mathcal Q^\circ(\Phi_{e_i}^\circ,\Phi_{e_i}^\circ),
\]
where $\{e_i\}$ is an orthonormal eigenbasis of $M^\circ$ and
the positive weights $w_i^\circ$ are chosen so that the coefficients
of the second moments
\[
 \int_{\mathbb S^Q}(e_i\cdot\xi^\circ)^2
 (u^\circ)^2\,d\sigma^\circ
\]
are independent of $i$. Summing over $i$ then gives a multiple
of $\|u^\circ\|_2^2$.

On the CR sphere, integration by parts gives
\[
 2\int_{\SSS}xuZ_e\,d\sigma
 =\int_{\SSS}(3x^2-y^2-1)u^2\,d\sigma.
\]
Thus the second variation involves the second moments of $u^2$
in both the $e$ and $Je$ directions. Since $M$ and $JMJ^{\mathsf T}$
need not commute, a choice of scalar weights in an eigenbasis of
$M$ no longer leads to the same cancellation.

To overcome this difficulty, we exploit the linearity of $\Phi_e$
in $e$ and replace the scalar weights by a matrix acting on the
directions of the variations. The natural choice is the inverse
of the matrix appearing in the correction term of $\Phi_e$.
Indeed,
\[
 \left(\frac1pM^{-1}B\right)^{-1}=pB^{-1}M,
 \qquad
 \Phi_{pB^{-1}Me}=xu+Z_{pB^{-1}Me}.
\]
In particular, for any orthonormal basis $\{e_i\}_{i=1}^Q$
of $\mathbb R^Q$, we have
\[
 \sum_{i=1}^Q
 \big(\Phi_{pB^{-1}Me_i}-Z_{pB^{-1}Me_i}\big)^2
 =\sum_{i=1}^Q(e_i\cdot\xi)^2u^2=u^2.
\]
Denoting by $\mathcal Q$ the constrained second variation,
we obtain by bilinearity
\[
 \sum_{i=1}^Q
 \mathcal Q(\Phi_{pB^{-1}Me_i},\Phi_{pB^{-1}Me_i})
 =p^2\sum_{i,j=1}^Q
 (e_i^{\mathsf T}B^{-1}M^2B^{-1}e_j)
 \mathcal Q(\Phi_{e_i},\Phi_{e_j}).
\]
Thus $p^2B^{-1}M^2B^{-1}$ plays the role of the diagonal weight
matrix in \cite{WYY}. In fact, if $M$ and $B$ commute, choosing
a common orthonormal eigenbasis reduces the above sum to
\[
 \sum_{i=1}^Q
 \left(\frac{p\,e_i^{\mathsf T}Me_i}
 {e_i^{\mathsf T}Be_i}\right)^2
 \mathcal Q(\Phi_{e_i},\Phi_{e_i}).
\]

If $M=I/Q$, then $B=I$ and $pB^{-1}M=I/n$. In this case,
a direct computation gives
\[
 \frac1a\sum_{i=1}^Q
 \mathcal Q(\Phi_{pB^{-1}Me_i},\Phi_{pB^{-1}Me_i})
 =-(p-2)(1-r)<0
\]
whenever $r<1$. For general $M$, we expand the sum about
$pB^{-1}M=I/n$. The error terms involve the multiplier $b$
and the deviations
\[
 pB^{-1}M-\frac1nI,\qquad
 \frac1a\int_{\SSS}\xi\xi^{\mathsf T}u^2\,d\sigma-\frac rQ I.
\]
The key observation is that these error terms can be controlled
by an upper bound for $\rho$. For $n\ge4$, the stability condition
$\mathcal Q(\Phi_e,\Phi_e)\ge0$ in the maximizing direction implies
$\rho<1/7$, which suffices to make the sum of the second variations
negative whenever $r<1$. For $n=3$, the same argument initially
gives only $m\le\rho<2/5$. Proposition~\ref{mass-both} then yields
$r<11/18$. Returning to the second variation in the maximizing
direction, we obtain the improved bound $\rho<9/40$, which again
suffices to establish instability.

In CR dimensions one and two, we follow the argument for the
three-dimensional case in \cite{WYY}. We apply the dual Sobolev
inequality to the positive and negative parts of $xu^{p-1}$ and
average over the directions $e$. The resulting integral operator
$\mathcal T$ is obtained by multiplying the kernel of
$\mathcal P_2^{-1}$ by $G(\xi\cdot\eta)$, where
\[
 G(t)=\frac{\sqrt{1-t^2}+t(\pi-\arccos t)}{\pi}.
\]
In particular, the kernel of $\mathcal T$ is proportional to
\[
 \frac{G(\xi\cdot\eta)}
 {|1-\xi\cdot\eta+\mathrm i\,\eta\cdot J\xi|^n}.
\]
The additional dependence on $\eta\cdot J\xi$ requires us to
distinguish spherical harmonics of the same total degree and
estimate the eigenvalues of $\mathcal T$ on each space
$\mathcal H_{j,k}$ of bidegree $(j,k)$.

A key ingredient in \cite{WYY} is an upper bound for the quantity
\[
 1-\tr(M^2)
 =\int_{\SSS}\int_{\SSS}
 \big[1-(\xi\cdot\eta)^2\big]
 u(\xi)^pu(\eta)^p\,d\sigma(\xi)d\sigma(\eta),
\]
which measures the deviation of the critical measure from a pair
of antipodal point masses. In \cite{WYY}, combining the angular
estimate with spherical harmonic estimates leaves only the case
where the critical measure is concentrated near two antipodal
points. Instability is then established by considering the second
variations in directions transverse to a principal eigenvector
of the moment matrix.

In the CR case, we improve the angular estimate by retaining the
remainder in the interpolation inequality for the positive and
negative parts of $x$. More precisely, we obtain
\[
 \frac1\alpha\langle u^{p-1},\mathcal T u^{p-1}\rangle
 \le\left[1-\left(1-\frac2\pi\right)
 (1-\tr(M^2))\right]^{\frac2Q}
 -(1-\tr(M^2))
 \begin{cases}
  \frac1{48},&n=1,\\[2mm]
  \frac{1-\alpha}{12},&n=2.
 \end{cases}
\]
The last term gives a further improvement of precisely the same
order as $1-\tr(M^2)$ near the antipodal limit. Combining this
estimate with the spectral estimates for $\mathcal T$ and the
moment estimates derived from the equation, we obtain a
contradiction for every $0<r<1$. Thus, in both dimensions,
we establish rigidity without assuming stability.

The paper is organized as follows. In Section~\ref{sec:two}, we
establish the variational identities and Sobolev estimates used
throughout the paper. We also derive an upper bound for $r$ in
terms of $m$ in CR dimensions two and three.
In Section~\ref{sec:stab}, we prove the instability of nonconstant
solutions of the relaxed problem for $n\ge3$.
Section~\ref{sec:low} is devoted to the rigidity of solutions in
CR dimensions one and two. Finally, in
Section~\ref{sec:variational}, we justify the variational reduction
and complete the proof of Theorem~\ref{high-main}.

\subsection*{Acknowledgments}
Zetian Yan was supported by research grants from the Research Grants Council of
the Hong Kong Special Administrative Region, China (Project Nos.~CUHK 14307123,
CUHK 14306624 and CUHK 14308325).

\subsection*{Disclosure on AI assistance}
The main mathematical ideas and the overall strategy of the proof were developed by the authors. In the course of this work, the authors used ChatGPT and Codex to explore alternative arguments, derive and refine intermediate estimates, check calculations and identify
potential gaps in the proofs. These tools also assisted in the preparation and revision of the manuscript. The authors have independently verified all mathematical details and calculations, including those obtained with the assistance of these tools, and take full responsibility for the content of the manuscript.

\section{Variational identities}\label{sec:two}

As in \cite{WYY}, we include the masses and positions of the
atoms in the minimization problem. We derive below
the estimates common to Sections~\ref{sec:stab} and~\ref{sec:low}
without assuming stability. The existence of a minimizer is proved
in Section~\ref{sec:variational}.

We allow at most countably many atoms at points $\xi^{(i)}\in\SSS$.
A function $f$ of finite energy consists of a regular part
$f\in S^{1,2}(\SSS)$ and values $f_i$ at the atoms with
$\sum_i f_i^2<\infty$. These values are independent of the regular
part and of one another, even if some of the points coincide.
For integrable $f$ we write
\[
 \int_* f=\int_{\SSS} f\,d\sigma+\sum_i f_i,
 \qquad \xi=\xi^{(i)}\quad\text{at the $i$-th atom}.
\]
In integrals with respect to $d\sigma$ we
omit the domain $\SSS$.

The \emph{relaxed problem} is to minimize
\begin{equation}\label{relaxed-energy}
 \int(\beta|\HH u|^2+u^2)\,d\sigma+\alpha\sum_iu_i^2
 \quad\text{subject to}\quad
 \int_*|u|^p=1,\qquad\int_*\xi|u|^p=0
\end{equation}
over the regular part of $u$, the atomic values $u_i$ and their
positions $\xi^{(i)}$.
By \eqref{ordinary} and the subadditivity of $t^{2/p}$, every
real $f$ of finite energy satisfies
\begin{equation}\label{relaxed-sobolev}
 \alpha\Big(\int_*|f|^p\Big)^{\frac2p}
 \le\alpha\langle f,\mathcal P_2f\rangle
 =\int(\beta|\HH f|^2+\alpha f^2)\,d\sigma+\alpha\sum_if_i^2.
\end{equation}

By a \emph{solution of the relaxed problem} we mean a smooth positive
function $u$ on $\SSS$ together with finitely many atoms of masses
$u_i^p$, where $u_i>0$. The set of atoms may be empty. We require
the constraints in \eqref{relaxed-energy} and the differential equation
in \eqref{EL} with $a\le1$. At each atom we also require
\begin{equation}\label{atom}
 \alpha u_i=(a+b\cdot\xi^{(i)})u_i^{p-1},\qquad
 b\parallel\xi^{(i)}\quad\text{if }b\ne0.
\end{equation}
Throughout this section we fix such a solution and set
\begin{equation}\label{moments}
 r=\frac1a\int u^2\,d\sigma,\qquad
 M=\int_*\xi\xi^{\mathsf T}u^p,\qquad
 m=\lambda_1(M),\qquad B=I-M+JMJ^{\mathsf T},
\end{equation}
where $\lambda_1(M)\ge\cdots\ge\lambda_Q(M)$. Thus
$\tr M=1$ and $B\succeq I-M$. Testing the equation \eqref{relaxed-energy} on $\SSS$ with $u$
and summing \eqref{atom} against $u_i$, we obtain
\begin{equation}\label{mass-eq}
 a=\int(\beta|\HH u|^2+u^2)\,d\sigma+\alpha\sum_iu_i^2,\qquad
 \beta\int|\HH u|^2\,d\sigma+\alpha\sum_iu_i^2=a(1-r).
\end{equation}
Hence $0<r\le1$. If $r=1$, then $u=1$ and there are no atoms.
By \eqref{relaxed-sobolev},
$\alpha\langle u,\mathcal P_2u\rangle=a[1-(1-\alpha)r]\ge\alpha$.

For a unit vector $e\in\mathbb R^Q$ we write $x=e\cdot\xi$ and
$y=e\cdot J\xi$. We denote the operator and Frobenius norms by
$\|\cdot\|_{\rm op}$ and $\|\cdot\|_{\rm F}$, respectively.

The next lemma is the analogue of \cite[Lemmas~2.1 and~2.2]{round}.
We shall use \eqref{gap} with $f=(c+x)u$ to estimate $b$ and
\eqref{shift} with $f=xu$ to estimate $\int x^2u^2\,d\sigma$.

\begin{lemma}\label{sob-lemma}
For every real $f$ of finite energy defined on $\SSS$ and at the atoms of $u$,
\begin{equation}\label{gap}
 \alpha\langle f,\mathcal P_2f\rangle\ge
 \int_*u^{p-2}f^2-(1-\alpha)\Big(\int_*u^{p-1}f\Big)^2.
\end{equation}
If $\int_*u^{p-1}f=0$, then
\begin{equation}\label{shift}
 \frac\alpha a\langle f,\mathcal P_2f\rangle\ge
 \Big(1+\frac{(1-\alpha)r}{\max\{1,Q(1-\alpha^2)-1\}}\Big)\int_*u^{p-2}f^2.
\end{equation}
\end{lemma}

\begin{proof}
Assume $f\ne0$ and set $f_\pm=\max\{\pm f,0\}$. If either part vanishes,
we omit the corresponding terms, including the associated row and
column below. We consider the probability measure with density $u^p$ on $\SSS$ and mass $u_i^p$ at the $i$-th atom. Applying Cauchy--Schwarz inequality on
$\{f>0\}$ and $\{f<0\}$ and interpolating of $f_\pm/u$ between $L^1$ and $L^p$ give, respectively,
\[
 \sum_\pm\frac{(\int_*u^{p-1}f_\pm)^2}{\int_*u^{p-2}f_\pm^2}\le1,\qquad
 \Big(\int_*f_\pm^p\Big)^{\frac2p}\ge
 \frac{(\int_*u^{p-2}f_\pm^2)^{1+\frac2Q}}{(\int_*u^{p-1}f_\pm)^{\frac4Q}}.
\]
The first inequality yields
\[
 \begin{pmatrix}
 \frac{\int_*u^{p-2}f_+^2}{(\int_*u^{p-1}f_+)^2}&0\\
 0&\frac{\int_*u^{p-2}f_-^2}{(\int_*u^{p-1}f_-)^2}
 \end{pmatrix}
 \succeq2I-
 \begin{pmatrix}
 \frac{\int_*u^{p-1}f_+}{(\int_*u^{p-2}f_+^2)^{\frac12}}\\
 -\frac{\int_*u^{p-1}f_-}{(\int_*u^{p-2}f_-^2)^{\frac12}}
 \end{pmatrix}
 \begin{pmatrix}
 \frac{\int_*u^{p-1}f_+}{(\int_*u^{p-2}f_+^2)^{\frac12}}&
 -\frac{\int_*u^{p-1}f_-}{(\int_*u^{p-2}f_-^2)^{\frac12}}
 \end{pmatrix},
\]
since the difference of two sides has nonnegative diagonal entries and nonnegative
determinant. The spectrum of the matrix on the right lies in $[1,2]$.
By the L\"owner--Heinz inequality and the concavity of $t^{2/Q}$,
\[
 \alpha t^{\frac2Q}\ge \alpha+(1-\alpha)(t-1)
 =1-(1-\alpha)(2-t),\qquad 1\le t\le2.
\]
It follows that
\[
 \alpha\operatorname{diag}_{\pm}\left[
 \left(\frac{\int_*u^{p-2}f_\pm^2}
 {(\int_*u^{p-1}f_\pm)^2}\right)^{\frac2Q}\right]
 \succeq I-(1-\alpha)
 \begin{pmatrix}
 \frac{\int_*u^{p-1}f_+}{(\int_*u^{p-2}f_+^2)^{\frac12}}\\
 -\frac{\int_*u^{p-1}f_-}{(\int_*u^{p-2}f_-^2)^{\frac12}}
 \end{pmatrix}
 \begin{pmatrix}
 \frac{\int_*u^{p-1}f_+}{(\int_*u^{p-2}f_+^2)^{\frac12}}&
 -\frac{\int_*u^{p-1}f_-}{(\int_*u^{p-2}f_-^2)^{\frac12}}
 \end{pmatrix}.
\]
Evaluating both quadratic forms at
\[
 \begin{pmatrix}
 (\int_*u^{p-2}f_+^2)^{\frac12}\\
 (\int_*u^{p-2}f_-^2)^{\frac12}
 \end{pmatrix}
\]
and using \eqref{relaxed-sobolev} and the preceding interpolation
inequality, we obtain
\[
\begin{aligned}
 \alpha\langle f,\mathcal P_2f\rangle
 &=\alpha\sum_\pm\langle f_\pm,\mathcal P_2f_\pm\rangle\ge\alpha\sum_\pm\Big(\int_*f_\pm^p\Big)^{\frac2p}\\
 &\ge\alpha\sum_\pm
 \frac{(\int_*u^{p-2}f_\pm^2)^{1+\frac2Q}}
 {(\int_*u^{p-1}f_\pm)^{\frac4Q}}\ge\int_*u^{p-2}f^2
 -(1-\alpha)\Big(\int_*u^{p-1}f\Big)^2,
\end{aligned}
\]
which proves \eqref{gap}.

Now suppose that $\int_*u^{p-1}f=0$. We normalize $\int_*u^{p-2}f^2$ equal to $1$
and choose $c>0$ so that $c^2=1/\max\{1,Q(1-\alpha^2)-1\}\le1$.
Since $\int_*(1\pm f/u)^2u^p=2$, the $L^{Q/2}$ norm of
$u^{p-2}|1\pm f/u|^{4/Q}$ is $2^{2/Q}=1/\alpha$. Applying
\eqref{relaxed-sobolev} and H\"older's inequality to the positive and
negative parts of $f\pm cu$ and averaging over the two signs, we obtain
\[
 \alpha\langle f,\mathcal P_2f\rangle+c^2\alpha\langle u,\mathcal P_2u\rangle
 \ge\frac{\alpha^2}2\sum_\pm\int_*
 \Big[\Big|1+\frac fu\Big|^{\frac4Q}\Big(\frac fu\pm c\Big)_+^2
 +\Big|1-\frac fu\Big|^{\frac4Q}\Big(\frac fu\pm c\Big)_-^2\Big]u^p.
\]
Summing over the signs inside the integral, we are led to the
pointwise inequality
\begin{equation}\label{pointwise}
 1+c^2+\Big(1+\frac{1+c^2}Q\Big)\Big(\frac{f^2}{u^2}-1\Big)\le \alpha^2
 \begin{cases}
\frac12\sum_\pm\big(c\pm\frac{|f|}u\big)^2\big(1\pm\frac{|f|}u\big)^{\frac4Q},
 &|f|\le cu,\\[3pt]
 \big(c^2+\frac{f^2}{u^2}\big)\big(1+\frac{|f|}u\big)^{\frac4Q},&|f|\ge cu
 \end{cases}.
\end{equation}
As a function of $f^2/u^2$, the left-hand side is the tangent line to
the right-hand side at $1$. On $[c^2,\infty)$ the right-hand side is convex, since its second derivative has the sign of
\[
 \Big(2+\frac4Q\Big)\frac{|f|^3}{u^3}+\frac{3f^2}{u^2}
 -\Big[\Big(2-\frac4Q\Big)\frac{|f|}u+1\Big]c^2>0\qquad(|f|>cu).
\]
On $[0,c^2]$ it is concave. Indeed, since $0<4/Q\le1$, the coefficients
of all even powers of $|f|/u$ of degree at least four in
\[
 \Big(1+\frac{|f|}u\Big)^{2+\frac4Q}
 -2(1-c)\Big(1+\frac{|f|}u\Big)^{1+\frac4Q}
 +(1-c)^2\Big(1+\frac{|f|}u\Big)^{\frac4Q}
\]
are nonpositive. At $f=0$ the right-hand side exceeds the left-hand
side by $[1-c^2(Q(1-\alpha^2)-1)]/Q\ge0$. Since \eqref{pointwise}
already holds at $|f|=cu$, this proves it on $[0,c^2]$ as well.
Integrating against $u^p$ and using
$\alpha\langle u,\mathcal P_2u\rangle=a[1-(1-\alpha)r]$ and $a\le1$,
we obtain
\[
 \alpha\langle f,\mathcal P_2f\rangle\ge1+c^2-c^2a[1-(1-\alpha)r]
 \ge a[1+c^2(1-\alpha)r],
\]
which is \eqref{shift}.
\end{proof}

To estimate $b$, we return to the CR variation introduced in
Section~\ref{sec:intro}. Recall that the infinitesimal CR automorphism
$\HH x+2yT=e-x\xi+yJ\xi$ has divergence
$\Delta_Hx+2Ty=-Qx$ and induces the variation
\begin{equation}\label{conformal}
 Z_e=\HH x\cdot\HH u+2yTu-nxu.
\end{equation}
Since $x-\mathrm i y=\sum_{j=1}^{n+1}\overline e_j\xi_j$, we have
\[
 \HH x=\sum_{j=1}^{n+1}
 (e_jT_j+\overline e_j\overline T_j),\qquad
 (\HH x+2yT)\xi_j=e_j-(x-\mathrm i y)\xi_j.
\]
A direct computation gives
\[
 [T_j,\HH x+2yT]
 =-(x-\mathrm i y)T_j
 +\overline\xi_j\sum_{k=1}^{n+1}e_kT_k.
\]
Using $\sum_{j=1}^{n+1}\xi_jT_j=0$ and
$\sum_{j=1}^{n+1}T_j\xi_j=n$, we obtain
\[
 \Big[\sum_{j=1}^{n+1}T_j\overline T_j,\HH x+2yT\Big]
 =-2x\sum_{j=1}^{n+1}T_j\overline T_j
 +n\sum_{j=1}^{n+1}\overline e_j\overline T_j.
\]
Adding its complex conjugate and using
$[\Delta_H,x]=2\HH x-2nx$, we conclude that
\begin{equation}\label{commutator}
 [\Delta_H,\HH x+2yT]=-2x\Delta_H+2n\HH x,\qquad
 [\mathcal P_2,\HH x+2yT-nx]=-2x\mathcal P_2.
\end{equation}

\begin{lemma}\label{identities}
The Lagrange multiplier $b$ satisfies
\begin{equation}\label{KW}
 Bb=-p(1-\alpha)\int\xi u^2\,d\sigma,
\end{equation}
\begin{equation}\label{mass-grad}
 \beta\int\xi|\HH u|^2\,d\sigma+\alpha\sum_i\xi^{(i)}u_i^2
 =\Big[M+\frac{1+n\beta}{p(1-\alpha)}B\Big]b.
\end{equation}
In particular,
\[
 b\cdot\int\xi u^2\,d\sigma\le0,\qquad |b|\le a(1-r).
\]
\end{lemma}

\begin{proof}
Recall that $\operatorname{div}(\HH x+2yT)=-Qx$. Hence
\[
 (\HH x+2yT-nx)^*=-(\HH x+2yT-nx)+2x.
\]
By \eqref{commutator}, we obtain
\[
 2\int Z_e\mathcal P_2u\,d\sigma
 =\int u\big([\mathcal P_2,\HH x+2yT-nx]
 +2x\mathcal P_2\big)u\,d\sigma=0.
\]
Moreover, integration by parts gives
\[
 \int uZ_e\,d\sigma=\int xu^2\,d\sigma,\qquad
 \int u^{p-1}Z_e\,d\sigma=0.
\]
Testing the equation
$\alpha\mathcal P_2u+(1-\alpha)u=(a+b\cdot\xi)u^{p-1}$
against the CR variation $Z_e$, we obtain
\[
\begin{aligned}
 (1-\alpha)\int xu^2\,d\sigma
 &=\int(b\cdot\xi)u^{p-1}Z_e\,d\sigma=-\frac1p\int(\HH x+2yT)(b\cdot\xi)u^p\,d\sigma\\
 &=-\frac1p\int_*b\cdot(e-x\xi+yJ\xi)u^p=-\frac1p b\cdot(I-M+JMJ^{\mathsf T})e
 =-\frac1p e\cdot Bb,
\end{aligned}
\]
where we have used \eqref{atom} and the fact that
$b\cdot(e-x\xi+yJ\xi)$ vanishes at each $\xi^{(i)}$.
Since $e$ is arbitrary, this proves \eqref{KW}.

Next, testing the equation \eqref{EL} against $\xi u$ and using
$-\Delta_H\xi=2n\xi$, we obtain
\[
 \beta\int\xi|\HH u|^2\,d\sigma
 +(1+n\beta)\int\xi u^2\,d\sigma
 =\int(a+b\cdot\xi)\xi u^p\,d\sigma.
\]
Multiplying \eqref{atom} by $\xi^{(i)}u_i$ and summing over $i$,
we deduce that
\[
 \beta\int\xi|\HH u|^2\,d\sigma+\alpha\sum_i\xi^{(i)}u_i^2
 +(1+n\beta)\int\xi u^2\,d\sigma
 =\int_*(a+b\cdot\xi)\xi u^p=Mb.
\]
Substituting \eqref{KW} gives \eqref{mass-grad}.

Finally, since $B\succeq I-M\succeq0$, it follows from \eqref{KW}
that
\[
 b\cdot\int\xi u^2\,d\sigma
 =-\frac{b^{\mathsf T}Bb}{p(1-\alpha)}\le0.
\]
Moreover, $(n+1)(1-\alpha)\le\log2$ implies that
\[
 \frac{1+n\beta}{p(1-\alpha)}
 =\frac{n+\alpha}{2(n+1)(1-\alpha)}\ge1.
\]
Thus $M+\frac{1+n\beta}{p(1-\alpha)}B\succeq M+B\succeq I$.
Combining \eqref{mass-grad} with \eqref{mass-eq}, we conclude that
\[
 |b|\le\left|\Big[M+\frac{1+n\beta}{p(1-\alpha)}B\Big]b\right|
 \le\beta\int|\HH u|^2\,d\sigma+\alpha\sum_i u_i^2
 =a(1-r).
 \qedhere
\]
\end{proof}

Let $\phi$ be a Lipschitz function on $\SSS$ with arbitrary values
at the atoms. Testing \eqref{EL} against $u\phi^2$ and using
\eqref{atom}, we obtain the localization formula
\begin{equation}\label{loc}
 \frac\alpha a\langle u\phi,\mathcal P_2(u\phi)\rangle
 =\int_*\Big(1+\frac{b\cdot\xi}a\Big)\phi^2u^p
 +\frac1a\int u^2\big(\beta|\HH\phi|^2-(1-\alpha)\phi^2\big)\,d\sigma.
\end{equation}
Combining \eqref{loc} with \eqref{gap} yields the following estimates
for $b$.

\begin{lemma}\label{source}
Suppose that $r<1$ and $b\ne0$. Then for $e=b/|b|$ we have
\begin{equation}\label{source2}
 \frac{|b|^2}{a^2p^2(1-\alpha)}
 \Big[\frac{(1-\alpha+\beta)(e^{\mathsf T}Be)^2}{(1-\alpha)r}
 +\frac{(pe^{\mathsf T}Me+e^{\mathsf T}Be)^2}{1-r}\Big]
 \le\beta r+\frac{|b|}ae^{\mathsf T}Me(1-e^{\mathsf T}Me),
\end{equation}
\begin{equation}\label{source3}
 \frac{|b|^2}{a^2(1-\alpha)^2r(1-r)}
 \le\frac{p^2}{(pe^{\mathsf T}Me+e^{\mathsf T}Be)^2}
 \Big[\frac\beta{1-\alpha}
 +\frac{p^2(1-\alpha)(e^{\mathsf T}Me)^2(1-e^{\mathsf T}Me)^2}
 {4(1-\alpha+\beta)(e^{\mathsf T}Be)^2}\Big].
\end{equation}
\end{lemma}

\begin{proof}
Applying \eqref{gap} to $(c+x)u$ for $c\in\mathbb R$ and using
\eqref{loc}, \eqref{KW}, $a\le1$ and $|\HH x|^2=1-x^2-y^2$, we obtain
\[
 0\le(1-\alpha)(1-r)c^2
 +\frac{2c|b|}a\Big(e^{\mathsf T}Me+\frac{e^{\mathsf T}Be}p\Big)+\beta r
 +\frac{|b|}a\int_*x^3u^p-\frac{1-\alpha+\beta}a\int x^2u^2\,d\sigma.
\]
Since $\int_*xu^p=0$, we have
\[
 0\le\int_*(1-x)(x+e^{\mathsf T}Me)^2u^p
 =e^{\mathsf T}Me(1-e^{\mathsf T}Me)-\int_*x^3u^p.
\]
Moreover, by Cauchy--Schwarz and \eqref{KW},
\[
 \frac1a\int x^2u^2\,d\sigma
 \ge\frac1{a^2r}\Big(\int xu^2\,d\sigma\Big)^2
 =\frac{|b|^2(e^{\mathsf T}Be)^2}{a^2p^2(1-\alpha)^2r}.
\]
Substituting these estimates and minimizing over $c\in\mathbb R$
gives \eqref{source2}. Completing the square in $|b|/a$ in
\eqref{source2} then yields \eqref{source3}.
\end{proof}

In CR dimensions two and three, we shall need the following
estimate relating $r$ to $m$. For $n=2$, the assumption on $m$
follows from \eqref{src-d-lower} whenever $r\ge9/16$. For $n=3$,
it follows from the first stability estimate in
Lemma~\ref{three-principal}.

\begin{proposition}\label{mass-both}
Suppose that $0<r<1$. If $n=2$ and $m\le3/5$, then $r<9/16$.
If $n=3$ and $m\le2/5$, then $r<11/18$.
\end{proposition}

The proof of Proposition~\ref{mass-both} relies on the spherical
harmonic expansion of $u$. Recall that the eigenvalue of $-\Delta_H$
on the space $\mathcal H_{j,k}$ of spherical harmonics of bidegree
$(j,k)$ is $\lambda_{jk}=4jk+2n(j+k)$. Among the quadratic harmonics,
those in $\mathcal H_{2,0}\oplus\mathcal H_{0,2}$ have the lowest
eigenvalue and change sign under $\xi\mapsto J\xi$. We shall exploit
this symmetry to estimate the corresponding component of $u$.
To estimate the first moment of $|\HH u|^2$, we also use the fact
that multiplication by a coordinate function couples only harmonics
whose total degrees differ by one.

\begin{lemma}\label{harmonics}
Suppose that $n=2,3$ and $0<r<1$. Let $Y$ be the orthogonal
projection of $u/\sqrt a$ onto
$\mathcal H_{2,0}\oplus\mathcal H_{0,2}$. Then
\begin{equation}\label{mass-remainder}
\begin{aligned}
 S&=1-r-4n\beta\Big[r-\frac1a\Big(\int u\,d\sigma\Big)^2\Big]
 +\frac{2n\beta Q}a\Big|\int\xi u\,d\sigma\Big|^2\\
 &\ge4\beta\Big[r-\frac1a\Big(\int u\,d\sigma\Big)^2
 -\frac Qa\Big|\int\xi u\,d\sigma\Big|^2-\|Y\|_2^2\Big]\ge0,
\end{aligned}
\end{equation}
\begin{equation}\label{mass-quadratic}
 \|Y\|_2^2\le\frac{2^{-\frac2p}}{(1+4n\beta)^2}
 \Big(\frac{9(n+1)(n+2)}{(n+3)(n+4)}\Big)^{\frac1{n+1}}
 <\begin{cases}
  3/20,&n=2,\\
  4/21,&n=3,
 \end{cases}
\end{equation}
\begin{equation}\label{mass-adj}
\begin{aligned}
 &\frac1{a^2}\Big|\beta\int\xi\Big[|\HH u|^2
 -2n\Big(u-\int u\,d\sigma\Big)^2\Big]\,d\sigma
 +\alpha\sum_i\xi^{(i)}u_i^2\Big|^2\\
 &\quad\le\frac{(n+1)^2}{n(n+2)}
 \Big[1-r-(2n-1)\beta\Big(r-\frac1a\Big(\int u\,d\sigma\Big)^2\Big)\Big]S.
\end{aligned}
\end{equation}
\end{lemma}

\begin{proof}
The eigenvalues of $-\Delta_H$ on
$\mathcal H_{1,0}\oplus\mathcal H_{0,1}$ and
$\mathcal H_{2,0}\oplus\mathcal H_{0,2}$ are $2n$ and $4n$,
respectively, and all remaining nonconstant harmonics have
eigenvalues at least $4n+4$. Since the squared $L^2$ norm of the
projection of $u/\sqrt a$ onto the linear harmonics is
$(Q/a)|\int\xi u\,d\sigma|^2$, \eqref{mass-remainder} follows
from \eqref{mass-eq} and Bessel's inequality.

To prove \eqref{mass-quadratic}, we test \eqref{EL} against $Y$.
Since $|b|<a\le1$ by Lemma~\ref{identities}, H\"older's inequality
gives
\begin{align*}
 (1+4n\beta)\|Y\|_2^2
 &=\sqrt a\int\Big(1+\frac{b\cdot\xi}a\Big)u^{p-1}Y\,d\sigma\\
 &\le\Big[\int_*\Big(1+\frac{b\cdot\xi}a\Big)u^p\Big]^{1-\frac1p}
\Big[\int\Big(1+\frac{b\cdot\xi}a\Big)Y_+^p\,d\sigma\Big]^{\frac1p}=2^{-\frac1p}\|Y\|_p,
\end{align*}
where the last equality follows from \eqref{relaxed-energy} and
the symmetries $Y(-\xi)=Y(\xi)$ and $Y(J\xi)=-Y(\xi)$.

By the Takagi factorization, after a unitary change of coordinates,
$Y$ is the real part of a diagonal holomorphic quadratic form with
nonnegative coefficients. Integrating first in the angular variables,
we find that $(n+1)(n+2)\int Y^2\,d\sigma$ is the sum of the squares
of these coefficients and that
\[
 \int Y^4\,d\sigma\le\frac{9(n+1)(n+2)}{(n+3)(n+4)}
 \Big(\int Y^2\,d\sigma\Big)^2,
\]
with equality when only one coefficient is nonzero. Combining this
with the interpolation inequality
\[
 \|Y\|_p\le\|Y\|_2^{1-\frac2{n+1}}\|Y\|_4^{\frac2{n+1}}
\]
gives \eqref{mass-quadratic}.

It remains to prove \eqref{mass-adj}. Fix a unit vector $e$.
For a spherical harmonic $f$ of total degree $h$, the Gegenbauer
recurrence in polar coordinates with pole $e$ shows that the
component of $xf$ of degree $h+1$ has $L^2$ norm at most
\[
 \Big(\frac{(h+1)(h+2n)}{4(h+n)(h+n+1)}\Big)^{\frac12}\|f\|_2
 \le\frac12\|f\|_2.
\]
This component is the sum of the images of $f$ under the maps
\[
 \mathcal H_{j,k}\to\mathcal H_{j+1,k},\qquad
 \mathcal H_{j,k}\to\mathcal H_{j,k+1},\qquad j+k=h.
\]
Observe that each of these maps connects two consecutive spaces
in the sequence
\[
 \mathcal H_{h+1,0},\ \mathcal H_{h,0},\
 \mathcal H_{h,1},\ \mathcal H_{h-1,1},\
 \dots,\ \mathcal H_{0,h},\ \mathcal H_{0,h+1}.
\]
Thus any choice of signs for the maps can be realized by
successively assigning signs to the spaces themselves, leaving
the operator norm unchanged. By convexity, the bound $1/2$
continues to hold when each map is multiplied by an arbitrary
number in $[-1,1]$.

For $j+k\ge1$, recall that
$\lambda_{j+1,k}=\lambda_{jk}+4k+2n$. Integrating by parts and
using $-\Delta_Hx=2nx$, we see that in the quadratic form
\[
 \int x\Big[|\HH u|^2-2n\Big(u-\int u\,d\sigma\Big)^2\Big]\,d\sigma
\]
the coefficient of the pairing between the components in
$\mathcal H_{j,k}$ and $\mathcal H_{j+1,k}$ under multiplication
by $x$ is
\[
 \frac{\lambda_{jk}+\lambda_{j+1,k}-2n}2-2n
 =\lambda_{jk}+2k-2n.
\]
We claim that
\[
 (\lambda_{jk}+2k-2n)^2
 \le\frac{(n+1)^2}{n(n+2)}
 (\lambda_{jk}-2n+1)(\lambda_{j+1,k}-4n).
\]
Indeed, multiplying the difference between the right- and left-hand
sides by $n(n+2)$, we obtain
\[
 (\lambda_{jk}-2nk)
 \big[\lambda_{jk}+2(n+2)k+(n-1)^2\big]
 +2n(n^2+1)(k-1)+4k.
\]
For $k\ge1$, this is nonnegative since $\lambda_{jk}\ge2nk$.
For $k=0$, it reduces to
$(\lambda_{j0}-2n)(\lambda_{j0}+n^2+1)\ge0$.
The same estimate holds with $j$ and $k$ interchanged.

We now apply the preceding operator norm bound with weights
\[
 \frac{\sqrt{n(n+2)}(\lambda_{jk}+2k-2n)}
 {(n+1)\sqrt{(\lambda_{jk}-2n+1)(\lambda_{j+1,k}-4n)}}
\]
and the corresponding weights with $j$ and $k$ interchanged,
where the weight is taken to be zero whenever the denominator
vanishes. Since each pairing occurs twice in the quadratic form,
the factor $2$ cancels the factor $1/2$ in the operator norm bound.
By Cauchy--Schwarz, we obtain
\begin{align*}
 &\Big(\frac\beta a\int x\Big[|\HH u|^2
 -2n\Big(u-\int u\,d\sigma\Big)^2\Big]\,d\sigma\Big)^2\\
 &\quad\le\frac{(n+1)^2}{n(n+2)}\cdot\frac\beta a
 \int\Big[|\HH u|^2
 -(2n-1)\Big(u-\int u\,d\sigma\Big)^2\Big]\,d\sigma\\
 &\qquad\times\Big\{\frac\beta a\int\Big[|\HH u|^2
 -4n\Big(u-\int u\,d\sigma\Big)^2\Big]\,d\sigma
 +\frac{2n\beta Q}a\Big|\int\xi u\,d\sigma\Big|^2\Big\}.
\end{align*}
Finally, since
\[
 \frac\alpha a\Big|\sum_i(e\cdot\xi^{(i)})u_i^2\Big|
 \le\frac\alpha a\sum_i u_i^2,
\]
another application of Cauchy--Schwarz allows us to include the
atomic contribution by adding $(\alpha/a)\sum_i u_i^2$ to each
of the two factors on the right-hand side. Taking the supremum
over all unit vectors $e$ and using \eqref{mass-eq}, we obtain
\eqref{mass-adj}.
\end{proof}

\begin{proof}[Proof of Proposition~\ref{mass-both}]
Suppose to the contrary that $m\le3/5$ and $r\ge9/16$ for $n=2$,
or that $m\le2/5$ and $r\ge11/18$ for $n=3$. By H\"older's
inequality,
\[
 \Big\|\int\xi\xi^{\mathsf T}u^{p-1}\,d\sigma\Big\|_{\rm op}
 \le Q^{-\frac1p}m^{1-\frac1p}.
\]
Combining this with $a[1-(1-\alpha)r]\ge\alpha$ and
$B\succeq(1-m)I$, we obtain, for $n=2$,
\begin{equation}\label{prelim2}
 a^{\frac32}>\frac56,\qquad
 \frac B{3(1-\alpha)}\succeq\frac35I,\qquad
 \frac1a\Big\|\int\xi\xi^{\mathsf T}u^2\,d\sigma\Big\|_{\rm op}
 <\frac49,
\end{equation}
and, for $n=3$,
\begin{equation}\label{prelim3}
 a^{\frac43}>\frac9{10},\qquad
 \frac{3B}{8(1-\alpha)}\succeq\frac75I,\qquad
 a^{-\frac56}\Big\|\int\xi\xi^{\mathsf T}u^{\frac53}\,d\sigma
 \Big\|_{\rm op}<\frac27.
\end{equation}

We first derive an estimate for the first moment of $u$ in terms
of $S$. By \eqref{mass-grad} and \eqref{KW}, the vector on the
left-hand side of \eqref{mass-adj} can be written as
\begin{equation}\label{mass-first}
\begin{aligned}
 &\beta\int\xi\Big[|\HH u|^2
 -2n\Big(u-\int u\,d\sigma\Big)^2\Big]\,d\sigma
 +\alpha\sum_i\xi^{(i)}u_i^2\\
 &\quad=\Big(M+\frac{1+3n\beta}{p(1-\alpha)}B\Big)b
 +4n\beta\int u\,d\sigma\int\xi u\,d\sigma.
\end{aligned}
\end{equation}
Since $B\succeq I-M$, the assumption on $m$ together with
\eqref{prelim2} and \eqref{prelim3} gives
\[
 M+\frac{1+3n\beta}{p(1-\alpha)}B\succeq nI,\qquad
 0\preceq M+\frac{1+3n\beta}{(p-2)a^{\frac{p-1}2}}
 \int\xi\xi^{\mathsf T}u^{p-1}\,d\sigma
 \preceq\frac{24}{5(n+1)}I.
\]
To estimate the difference of these two matrices, we subtract
$\frac{12}{5(n+1)}I$ from each. Recalling that $p=(n+1)(p-2)$
and using the triangle inequality, we obtain
\begin{align*}
 &\frac{1+3n\beta}{p-2}
 \Big|\frac{Bb}{(n+1)(1-\alpha)}
 -a^{-\frac{p-1}2}\int\xi(b\cdot\xi)u^{p-1}\,d\sigma\Big|\\
 &\quad\le
 \Big|\Big(M+\frac{1+3n\beta}{p(1-\alpha)}B
 -\frac{12}{5(n+1)}I\Big)b\Big|
 +\frac{12}{5(n+1)}|b|\\
 &\quad\le
 \Big[\Big|\Big(M+\frac{1+3n\beta}{p(1-\alpha)}B\Big)b\Big|^2
 -\frac{24}{5(n+1)}
 \Big(n-\frac6{5(n+1)}\Big)|b|^2\Big]^{\frac12}
 +\frac{12}{5(n+1)}|b|.
\end{align*}
It follows from Cauchy--Schwarz that
\begin{equation}\label{mass-vector}
 \Big|\frac{Bb}{(n+1)(1-\alpha)}
 -a^{-\frac{p-1}2}\int\xi(b\cdot\xi)u^{p-1}\,d\sigma\Big|
 \le\frac{p-2}{1+3n\beta}
 \Big(1-\frac6{5n(n+1)}\Big)^{-\frac12}
 \Big|\Big(M+\frac{1+3n\beta}{p(1-\alpha)}B\Big)b\Big|.
\end{equation}

\smallskip
\noindent\emph{The case $n=2$.}
In this case $p=3$ and $\beta=\alpha/4$. Testing \eqref{EL}
against $1$ and $\xi$ and using \eqref{KW}, we obtain
\[
 \frac1{\sqrt a}\int u\,d\sigma
 =a^{\frac32}\Big(r-\frac{b^{\mathsf T}Bb}{3a^2(1-\alpha)}\Big)
 \le r,\qquad
 \frac{1+\alpha}{\sqrt a}\int\xi u\,d\sigma
 =\sqrt a\Big[\frac1a\int\xi(b\cdot\xi)u^2\,d\sigma
 -\frac{Bb}{3(1-\alpha)}\Big].
\]
The first identity gives
\[
 r-\frac1a\Big(\int u\,d\sigma\Big)^2\ge r(1-r).
\]
Applying \eqref{mass-vector} to the second identity and using
\eqref{mass-first}, \eqref{mass-adj} and $a\le1$, we obtain, since
$(1+\alpha)(1+6\beta)\sqrt{4/5}\ge7/2$,
\begin{equation}\label{mass-upper2}
 \Big(\frac72-2\alpha r\Big)
 \frac1{\sqrt a}\Big|\int\xi u\,d\sigma\Big|
 \le\Big[\frac98(1-r)\Big(1-\frac{3\alpha r}4\Big)S\Big]^{\frac12}.
\end{equation}
Observe that
\[
 \frac3{10}\Big(\frac72-2\alpha r\Big)^2
 -\frac{27}4(1-r)\Big(1-\frac{3\alpha r}4\Big)
\]
is concave in $r$ and positive at both endpoints of $[9/16,1]$.
Hence \eqref{mass-upper2} implies that
\[
 \frac6a\Big|\int\xi u\,d\sigma\Big|^2\le\frac3{10}S.
\]
Substituting this estimate into \eqref{mass-remainder} and using
\eqref{mass-quadratic}, we obtain
\[
 \Big(1-\frac{3\alpha}{10}\Big)S\le(1-r)(1-2\alpha r),\qquad
 \Big(1+\frac{3\alpha}{10}\Big)S
 \ge\alpha\Big[r(1-r)-\frac3{20}\Big].
\]
Since $S\ge0$ and $r<1$, the first inequality gives
$r\le1/(2\alpha)$. However, the two inequalities are incompatible
on $[9/16,1/(2\alpha)]$, since
\[
 \alpha\Big(1-\frac{3\alpha}{10}\Big)
 \Big[r(1-r)-\frac3{20}\Big]
 -\Big(1+\frac{3\alpha}{10}\Big)(1-r)(1-2\alpha r)
\]
is concave in $r$ and positive at both endpoints.
This proves the proposition for $n=2$.

\smallskip
\noindent\emph{The case $n=3$.}
In this case $p=8/3$ and $\beta=\alpha/9$. The main difference
from the preceding case is that testing \eqref{EL} against $\xi$
now involves the first moment of $u^{5/3}$. To relate this moment
to those of $u$ and $u^2$, we use the identity
\begin{equation}\label{mass-function}
 a^{\frac13}u\Big(\frac{\sqrt a+2u}3-a^{\frac16}u^{\frac23}\Big)
 =\frac{a^{\frac13}u}3\big(a^{\frac16}-u^{\frac13}\big)^2
 \big(a^{\frac16}+2u^{\frac13}\big).
\end{equation}
The right-hand side is nonnegative and bounded above by
$a^{4/3}/38$ for $u\le\sqrt a$ and by $u^{8/3}/19$ for
$u\ge\sqrt a$. Testing \eqref{EL} against $\xi$ and $1$ and
using \eqref{KW}, we obtain
\begin{equation}\label{mass-vec}
\begin{aligned}
 \Big(1+6\beta-\frac{a^{\frac43}}3\Big)
 \frac1{\sqrt a}\int\xi u\,d\sigma
 =&a^{\frac13}\Big[a^{-\frac56}
 \int\xi(b\cdot\xi)u^{\frac53}\,d\sigma
 -\frac{Bb}{4(1-\alpha)}\Big]-a^{\frac13}\int\xi u
 \Big(\frac{\sqrt a+2u}3-a^{\frac16}u^{\frac23}\Big)\,d\sigma,
\end{aligned}
\end{equation}
\begin{multline}\label{mass-scalar}
 \Big(1+6\beta-\frac{a^{\frac43}}3\Big)
 \Big(\sqrt a\int u^{\frac53}\,d\sigma
 -\frac1{\sqrt a}\int u\,d\sigma\Big)
 =a^{-\frac23}\Big[\frac{1+6\beta}{4(1-\alpha)}b^{\mathsf T}Bb
 -\frac{\sqrt a}3\int(b\cdot\xi)^2u^{\frac53}\,d\sigma\Big]\\
 +(1+6\beta)a^{-\frac23}\int(b\cdot\xi)u
 \Big(\frac{\sqrt a+2u}3-a^{\frac16}u^{\frac23}\Big)\,d\sigma.
\end{multline}
We claim that
\begin{equation}\label{mass-b1}
\begin{gathered}
 \frac1{\sqrt a}\int u\,d\sigma\le r,\qquad
 \frac1{a^{\frac53}}\Big(\int u^{\frac53}\,d\sigma\Big)^2
 \ge\frac1a\Big(\int u\,d\sigma\Big)^2
 -a^{\frac23}\Big|\int\xi u
 \Big(\frac{\sqrt a+2u}3-a^{\frac16}u^{\frac23}\Big)\,d\sigma\Big|^2,\\
 a^{\frac13}\Big|\int\xi u
 \Big(\frac{\sqrt a+2u}3-a^{\frac16}u^{\frac23}\Big)\,d\sigma\Big|
 \le\min\Big\{\frac1{48},
 \frac7{10}\Big(r-\frac1{\sqrt a}\int u\,d\sigma\Big)\Big\}.
\end{gathered}
\end{equation}

We first establish the bound $1/48$ in \eqref{mass-b1}.
Extend the function in \eqref{mass-function} by zero at the atoms.
Since $\int x\,d\sigma=0$ and $\int_*xu^{8/3}=0$, its first
moment remains unchanged upon subtracting
$a^{4/3}/76+u^{8/3}/38$ on $\SSS$ and $u_i^{8/3}/38$ at each
atom. Thus, by the pointwise bounds following \eqref{mass-function}
and the assumption $m\le2/5$,
\[
\begin{aligned}
 a^{\frac13}\Big|\int xu
 \Big(\frac{\sqrt a+2u}3-a^{\frac16}u^{\frac23}\Big)\,d\sigma\Big|
 &\le\frac{a^{\frac43}}{76}\int|x|\,d\sigma
 +\frac1{38}\int_*|x|u^{\frac83}\le\frac1{38}\Big(\frac{16}{35\pi}+\sqrt{\frac25}\Big) <\frac1{48}.
\end{aligned}
\]
Taking the supremum over all unit vectors $e$ gives the desired bound.

By \eqref{prelim3}, the sum of the terms quadratic in $b$ on the
right-hand side of \eqref{mass-scalar} is bounded below by
$6|b|^2/(5a^2)$. Minimizing over $|b|/a$, we obtain
\[
 \sqrt a\int u^{\frac53}\,d\sigma
 -\frac1{\sqrt a}\int u\,d\sigma
 \ge-\frac{a^{\frac23}}2\Big|\int\xi u
 \Big(\frac{\sqrt a+2u}3-a^{\frac16}u^{\frac23}\Big)\,d\sigma\Big|^2.
\]
Together with the nonnegativity of \eqref{mass-function} and
$a\le1$, this gives
\begin{align*}
 a^{\frac13}\Big|\int\xi u
 \Big(\frac{\sqrt a+2u}3-a^{\frac16}u^{\frac23}\Big)\,d\sigma\Big|
 &\le a^{\frac13}\int u
 \Big(\frac{\sqrt a+2u}3-a^{\frac16}u^{\frac23}\Big)\,d\sigma\\
 &\le\frac23\Big(r-\frac1{\sqrt a}\int u\,d\sigma\Big)
 +\frac{a^{\frac23}}2\Big|\int\xi u
 \Big(\frac{\sqrt a+2u}3-a^{\frac16}u^{\frac23}\Big)\,d\sigma\Big|^2.
\end{align*}
By the bound $1/48$ established above, the last term is at most
$1/96$ times the left-hand side. Absorbing this term gives the
first and third inequalities in \eqref{mass-b1}. The second follows
from the preceding lower bound for $\sqrt a\int u^{5/3}\,d\sigma$
and $a^{-1/2}\int u\,d\sigma\le r\le1$.

We now argue as in the case $n=2$. Applying \eqref{mass-vector}
to \eqref{mass-vec} and using \eqref{mass-first}, \eqref{mass-adj}
and \eqref{mass-b1}, together with
\[
 (1+9\beta)^2\sqrt{\frac9{10}}\ge\frac{16}5,\qquad
 3(1+9\beta)\sqrt{\frac9{10}}\le\frac{16}3,
\]
we obtain
\begin{equation}\label{mass-upper}
 \Big(\frac{16}5-12\beta r\Big)
 \frac1{\sqrt a}\Big|\int\xi u\,d\sigma\Big|
 \le\Big[\frac{16}{15}(1-r)(1-5\beta r)S\Big]^{\frac12}
 +\frac83a^{\frac13}\Big|\int\xi u
 \Big(\frac{\sqrt a+2u}3-a^{\frac16}u^{\frac23}\Big)\,d\sigma\Big|.
\end{equation}

To complement the lower bound for $\int u^{5/3}\,d\sigma$ in
\eqref{mass-b1}, we test \eqref{EL} against $u^{1/3}$.
By \eqref{KW},
\[
 a^{-\frac23}\Big[\int u^{\frac43}\,d\sigma
 +\frac{3\beta}4\int|\HH u^{\frac23}|^2\,d\sigma\Big]
 =a^{\frac43}\Big(r-\frac{3b^{\mathsf T}Bb}{8a^2(1-\alpha)}\Big)
 \le r.
\]
Expanding $u/\sqrt a$ and $u^{2/3}/a^{1/3}$ in spherical harmonics,
we apply Cauchy--Schwarz to
\[
 a^{-\frac56}\int u^{\frac53}\,d\sigma
 =\int\frac u{\sqrt a}\frac{u^{\frac23}}{a^{\frac13}}\,d\sigma
\]
with weights $(1+3\beta\lambda_{jk}/4)^{-1}$ and
$1+3\beta\lambda_{jk}/4$ on $\mathcal H_{j,k}$, respectively.
The preceding estimate bounds the second quadratic form by $r$.
Since all eigenvalues other than $0$, $6$ and $12$ are at least
$16$, combining the resulting upper bound with \eqref{mass-b1}
gives
\begin{multline}\label{mass-moment}
 \Big(1-r+\frac r{1+12\beta}\Big)
 \Big[r-\frac1a\Big(\int u\,d\sigma\Big)^2\Big]
 \ge r(1-r)-a^{\frac23}\Big|\int\xi u
 \Big(\frac{\sqrt a+2u}3-a^{\frac16}u^{\frac23}\Big)\,d\sigma\Big|^2\\
 -\Big(\frac r{1+\frac92\beta}-\frac r{1+12\beta}\Big)
 \frac8a\Big|\int\xi u\,d\sigma\Big|^2
 -\Big(\frac r{1+9\beta}-\frac r{1+12\beta}\Big)\|Y\|_2^2.
\end{multline}
Using instead that all eigenvalues other than $0$ and $6$ are at
least $12$, we obtain \eqref{mass-moment} with $12\beta$ replaced
by $9\beta$.

Suppose first that $11/18\le r\le3/4$. We claim that
\begin{equation}\label{mass-claim}
 \frac8a\Big|\int\xi u\,d\sigma\Big|^2>\frac1{30},\qquad
 S\le\frac9a\Big|\int\xi u\,d\sigma\Big|^2.
\end{equation}
By \eqref{mass-remainder} and \eqref{mass-quadratic},
\[
 r-\frac1a\Big(\int u\,d\sigma\Big)^2
 \le\frac{1-r}{16\beta}
 +\frac5a\Big|\int\xi u\,d\sigma\Big|^2+\frac1{21}.
\]
If the first inequality in \eqref{mass-claim} fails, substituting
this estimate into \eqref{mass-moment} and using \eqref{mass-b1}
and \eqref{mass-quadratic}, we obtain
\begin{align*}
 &r(1-r)-\frac1{48^2}
 -\frac1{30}\Big(\frac r{1+\frac92\beta}-\frac r{1+12\beta}\Big)
 -\frac4{21}\Big(\frac r{1+9\beta}-\frac r{1+12\beta}\Big)\\
 &\quad\le\Big(1-r+\frac r{1+12\beta}\Big)
 \Big(\frac{1-r}{16\beta}+\frac1{48}+\frac1{21}\Big).
\end{align*}
This is impossible, since the left-hand side minus the right-hand
side is concave in $r$ and positive at both endpoints of
$[11/18,3/4]$.

To prove the second inequality in \eqref{mass-claim}, we substitute
\eqref{mass-moment} into the definition of $S$ and use
\eqref{mass-b1} and \eqref{mass-quadratic} again. The resulting
upper bound for $S$ is affine in $(8/a)|\int\xi u\,d\sigma|^2$
with coefficient
\[
 6\beta+\frac{12\beta}{1-r+\frac r{1+12\beta}}
 \Big(\frac r{1+\frac92\beta}-\frac r{1+12\beta}\Big)<\frac98.
\]
By the first inequality in \eqref{mass-claim}, it suffices to
verify that this upper bound is less than $9/(8\cdot30)$ when
$(8/a)|\int\xi u\,d\sigma|^2$ is replaced by $1/30$.
Subtracting the resulting upper bound from $9/(8\cdot30)$ and
multiplying by $1-r+r/(1+12\beta)$, we again obtain a concave
function of $r$ which is positive at both endpoints.
This proves \eqref{mass-claim}.

Squaring \eqref{mass-upper} and applying Cauchy--Schwarz with
weights $3/2$ and $3$, we deduce from \eqref{mass-b1} and
\eqref{mass-claim} that
\[
 \frac18\Big(\frac{16}5-12\beta r\Big)^2
 \le\frac95(1-r)(1-5\beta r)+\frac5{18}.
\]
This is again a contradiction, since the left-hand side minus
the right-hand side is concave in $r$ and positive at both
endpoints.

It remains to exclude $3/4\le r<1$. Since the first positive
eigenvalue of $-\Delta_H$ is $6$, it follows from \eqref{mass-eq}
that
\[
 \frac1a\Big(\int u\,d\sigma\Big)^2
 \ge r-\frac{1-r}{6\beta}>\frac14.
\]
Hence, by \eqref{mass-b1},
\[
\begin{aligned}
 a^{\frac13}\Big|\int\xi u
 \Big(\frac{\sqrt a+2u}3-a^{\frac16}u^{\frac23}\Big)\,d\sigma\Big|
 \le\frac7{10}\Big(r-\frac1{\sqrt a}\int u\,d\sigma\Big)\le\frac{7(1-r)}{10}
 \frac{\frac1{6\beta}-r}{r+\frac1{\sqrt a}\int u\,d\sigma}
 <\frac35(1-r).
\end{aligned}
\]
Combining this with the bound $1/48$ in \eqref{mass-b1}, we see
that the square of the left-hand side is at most $(1-r)/80$.
Substituting \eqref{mass-moment} with $9\beta$ in place of
$12\beta$ into the definition of $S$, we obtain
\begin{align*}
 S&\le\Big(1-\frac{12\beta(r-\frac1{80})}
 {1-r+\frac r{1+9\beta}}\Big)(1-r)
 +\Big[6\beta+\frac{12\beta}{1-r+\frac r{1+9\beta}}
 \Big(\frac r{1+\frac92\beta}-\frac r{1+9\beta}\Big)\Big]
 \frac8a\Big|\int\xi u\,d\sigma\Big|^2\\
 &<-\frac{1-r}4+\frac8a\Big|\int\xi u\,d\sigma\Big|^2,
\end{align*}
where the last inequality follows from the monotonicity of the
two coefficients in $r$. In particular, $\int\xi u\,d\sigma\ne0$.
On the other hand, \eqref{mass-upper} and Cauchy--Schwarz yield
\[
 \frac18\Big(\frac{16}5-12\beta\Big)^2
 \frac8a\Big|\int\xi u\,d\sigma\Big|^2
 \le\Big[\frac4{15}\Big(1-\frac{15\beta}4\Big)+\frac{16}{45}\Big]
 \Big(S+\frac{1-r}4\Big).
\]
Since $S+(1-r)/4<(8/a)|\int\xi u\,d\sigma|^2$, this contradicts
\[
 \frac18\Big(\frac{16}5-12\beta\Big)^2
 >\frac{28}{45}-\beta
 =\frac4{15}\Big(1-\frac{15\beta}4\Big)+\frac{16}{45}.
 \qedhere
\]
\end{proof}

\section{Instability in CR dimensions three and higher}\label{sec:stab}

For $n\ge3$ we prove that the only stable solution of the relaxed
problem is $u\equiv1$ with no atoms. By \eqref{mass-eq} it suffices
to exclude $0<r<1$. As in \cite{WYY}, we use stability in one
direction to limit the concentration of the critical measure and
then show that the sum of the second variations is negative.

\subsection{The constrained second variation}

Let $u$ be a solution of the relaxed problem with $0<r<1$.
Denote by $\mathcal Q$ the Hessian
at $u$ of the Lagrangian
\[
 \frac12\int(\beta|\HH u|^2+u^2)\,d\sigma+\frac\alpha2\sum_iu_i^2
 -\frac1p\int_*(a+b\cdot\xi)u^p.
\]
We say that $u$ is stable if $\mathcal Q$ is nonnegative on the
tangent space to the constraints in \eqref{relaxed-energy}.
For a variation $\phi$ of the regular part alone, we have
\[
 \mathcal Q(\phi,\phi)=\int\big[\beta|\HH\phi|^2+\phi^2
 -(p-1)(a+b\cdot\xi)u^{p-2}\phi^2\big]\,d\sigma.
\]
We include the atomic terms in $\mathcal Q$ whenever the values
or positions of the atoms vary.

For $e\in\mathbb R^Q$, write $x=e\cdot\xi$ and $y=e\cdot J\xi$.
We extend $xu$ and the CR variation $Z_e$ in \eqref{conformal}
to the atoms as follows. At the $i$-th atom, $xu$ varies $u_i$
with velocity $(e\cdot\xi^{(i)})u_i$ and fixes the position, while
$Z_e$ fixes $u_i$ and moves the atom with velocity
$-(\HH x+2yT)|_{\xi^{(i)}}$. Both variations preserve $\int_*u^p$
to first order. The derivative of the barycenter along $xu$ is
$p\int_*\xi xu^p=pMe$, and along $Z_e$ it is
\[
 p\int\xi u^{p-1}Z_e\,d\sigma
 -\sum_i u_i^p\big[(\HH x+2yT)\xi\big]_{\xi=\xi^{(i)}}
 =-\int_*(e-x\xi+yJ\xi)u^p=-Be.
\]
Since $u>0$ on $\SSS$, both $M$ and $B$ are positive definite.
Thus adding $((M^{-1}Be)\cdot\xi)u/p$ to $Z_e$ cancels the derivative
of the barycenter. For a stable solution we obtain
\begin{equation}\label{stab-tangent}
 \Phi_e=Z_e+\frac{(M^{-1}Be)\cdot\xi}p u,\qquad
 \mathcal Q(\Phi_e,\Phi_e)\ge0,\qquad
 \Phi_{pB^{-1}Me}=xu+Z_{pB^{-1}Me}.
\end{equation}

Extending the real inner product bilinearly, we have for every real linear function $f$ of $\xi$
\begin{equation}\label{stab-blocks}
\begin{aligned}
 \mathcal Q(xu,xu)&=\beta\int(|e|^2-x^2-y^2)u^2\,d\sigma
 -(p-2)\int_*(a+b\cdot\xi)x^2u^p,\\
 \mathcal Q(fu,Z_e)&=2(1-\alpha)\int fxu^2\,d\sigma
 -\Re\int_*f\big(b\cdot(\xi+\mathrm iJ\xi)\big)(x+\mathrm iy)u^p,\\
 \mathcal Q(Z_e,Z_e)&=(1-\alpha)\int(-|e|^2+3x^2-y^2)u^2\,d\sigma
 -\frac2p\Re\int_*\big(b\cdot(\xi+\mathrm iJ\xi)\big)(x+\mathrm iy)^2u^p.
\end{aligned}
\end{equation}
The first identity follows from \eqref{loc} and
$|\HH x|^2=|e|^2-x^2-y^2$. By \eqref{commutator} and \eqref{EL},
\[
 \big[\alpha\mathcal P_2+(1-\alpha)-(p-1)(a+b\cdot\xi)u^{p-2}\big]Z_e
 =(\HH x+2yT)(b\cdot\xi)u^{p-1}+2(1-\alpha)xu.
\]
Since $(\HH x+2yT)x=|e|^2-x^2+y^2$ and
$\operatorname{div}(\HH x+2yT)=-Qx$, integration by parts gives
\[
 2\int xuZ_e\,d\sigma
 =\int(3x^2-y^2-|e|^2)u^2\,d\sigma.
\]
By \eqref{atom}, the contributions of the $i$-th atom to
$\mathcal Q(fu,Z_e)$ and $\mathcal Q(Z_e,Z_e)$ are, respectively,
\[
 u_i^p\big[f(\HH x+2yT)(b\cdot\xi)\big]_{\xi=\xi^{(i)}},
 \qquad
 -\frac{u_i^p}p\big[(\HH x+2yT)^2(b\cdot\xi)\big]_{\xi=\xi^{(i)}}.
\]
After integration by parts these terms complete the integrals involving $b$. Using
\[
 (\HH x+2yT)(\xi+\mathrm iJ\xi)
 =e+\mathrm iJe-(x+\mathrm iy)(\xi+\mathrm iJ\xi)
\]
and $\int_*\xi u^p=0$, we obtain the last two identities
in \eqref{stab-blocks}.

For any orthonormal basis $\{e_i\}_{i=1}^Q$, we sum the second
variations along $\Phi_{pB^{-1}Me_i}$ so that the squares of the
corrections sum to $\sum_i(e_i\cdot\xi)^2u^2=u^2$.
If $M=I/Q$, then $B=I$ and
$pB^{-1}M=I/n$. On the regular part,
$\Phi_{e/n}=xu+Z_e/n=(\HH x\cdot\HH u+2yTu)/n$.
Since $(\xi+\mathrm iJ\xi)\cdot\xi=1$,
$(\xi+\mathrm iJ\xi)\cdot(\xi+\mathrm iJ\xi)=0$ and
$\int_*\xi u^p=0$, the terms involving $b$ cancel and \eqref{stab-blocks} gives
\[
 \frac1a\sum_i\mathcal Q(\Phi_{e_i/n},\Phi_{e_i/n})
 =2n\beta r-(p-2)+\frac4n(1-\alpha)r-\frac2n(1-\alpha)r
 =-(p-2)(1-r).
\]
For general $M$, expanding about $pB^{-1}M=I/n$ isolates the same negative term and gives
\begin{equation}\label{stab-trace}
\begin{aligned}
 0\le{}&\frac1{a(1-\alpha)}\sum_{i=1}^Q
 \mathcal Q(\Phi_{pB^{-1}Me_i},\Phi_{pB^{-1}Me_i})\\
 ={}&-\frac{p-2}{1-\alpha}(1-r)\\
 &+\frac1a\int u^2\tr\Big[\Big(\Big(4+\frac6n\Big)\xi\xi^{\mathsf T}
 -\frac2n(J\xi)(J\xi)^{\mathsf T}-\frac2nI\Big)
 \Big(pB^{-1}M-\frac1nI\Big)\Big]\,d\sigma\\
 &+\frac1a\int u^2\tr\Big[\big(-I+3\xi\xi^{\mathsf T}
 -(J\xi)(J\xi)^{\mathsf T}\big)\Big(pB^{-1}M-\frac1nI\Big)
 \Big(pMB^{-1}-\frac1nI\Big)\Big]\,d\sigma\\
 &-\frac2{a(1-\alpha)}\Re\int_*\big(b\cdot(\xi+\mathrm iJ\xi)\big)
 (\xi+\mathrm iJ\xi)^{\mathsf T}\Big(pB^{-1}M-\frac1nI\Big)\\
 &\qquad\times\Big[\xi+\frac1{n+1}(\xi+\mathrm iJ\xi)
 +\frac1p\Big(pMB^{-1}-\frac1nI\Big)(\xi+\mathrm iJ\xi)\Big]u^p.
\end{aligned}
\end{equation}

As the critical measure concentrates at antipodal points, $B$ tends
to a singular matrix. To control $pB^{-1}M$ in \eqref{stab-trace},
we first bound the largest eigenvalue of $B^{-1}M$,
\[
 \rho=\max_{|e|=1}\frac{e^{\mathsf T}Me}{e^{\mathsf T}Be}
 =\max_{|e|=1}\frac{e^{\mathsf T}Me}
 {1-e^{\mathsf T}Me+(Je)^{\mathsf T}MJe}.
\]
Thus $M\preceq\rho B$. For a maximizing vector $e$, we have
$Me=\rho Be$ and can test stability along $\Phi_e=Z_e+xu/(p\rho)$. Moreover,
\begin{equation}\label{stab-rel}
 \frac1{e^{\mathsf T}Me}=1+\frac1\rho
 -\frac{(Je)^{\mathsf T}MJe}{e^{\mathsf T}Me},\quad
 0\le\frac{(Je)^{\mathsf T}MJe}{e^{\mathsf T}Me}
 \le\min\Big\{1,\frac1{2\rho}\Big\},\quad m\le\rho.
\end{equation}
Indeed, the first identity follows from $Me=\rho Be$. Comparing
the quotients at $e$ and $Je$ gives $(Je)^{\mathsf T}MJe\le e^{\mathsf T}Me$,
while $e^{\mathsf T}Me+(Je)^{\mathsf T}MJe\le1$ gives
$2(Je)^{\mathsf T}MJe\le e^{\mathsf T}Be$. Evaluating the quotient
at a principal eigenvector of $M$ gives $m\le\rho$.

To estimate $b$ in \eqref{KW}, we compare the barycenters of $u^2\,d\sigma/(ar)$ and the critical measure.

\begin{lemma}\label{multiplier}
For $0<r<1$ we have
\begin{equation}\label{stab-variance}
 \int\Big(\frac{u^{2-p}}{ar}-1\Big)^2u^p\,d\sigma+\sum_iu_i^p\le\frac{1-r}r.
\end{equation}
If $b\ne0$ and $e=b/|b|$, then
\begin{equation}\label{stab-min}
 \frac{|b|^2}{a^2(1-\alpha)^2r(1-r)}
 \le\min\Big\{\frac{p^2e^{\mathsf T}Me}{(1-e^{\mathsf T}Me)^2},
 \frac{p^2}{[1+(p-1)e^{\mathsf T}Me]^2}
 \Big[\frac\beta{1-\alpha}+
 \frac{p^2(1-\alpha)(e^{\mathsf T}Me)^2}{4(1-\alpha+\beta)}\Big]\Big\}.
\end{equation}
\end{lemma}

\begin{proof}
Testing \eqref{EL} against $u^{3-p}$ and using
Lemma~\ref{identities}, we obtain
\[
 \int u^{4-p}\,d\sigma+\beta(3-p)\int u^{2-p}|\HH u|^2\,d\sigma
 =a^2r+b\cdot\int\xi u^2\,d\sigma\le a^2r.
\]
Since $p\le3$, the left-hand side of \eqref{stab-variance} equals
$(ar)^{-2}\int u^{4-p}\,d\sigma-1\le(1-r)/r$.
Suppose now that $b\ne0$ and take $e=b/|b|$. By \eqref{KW} and
$\int_*xu^p=0$,
\[
 -\frac{|b|e^{\mathsf T}Be}{ap(1-\alpha)r}=\frac1{ar}\int xu^2\,d\sigma
 =\int x\Big(\frac{u^{2-p}}{ar}-1\Big)u^p\,d\sigma
 -\sum_i(e\cdot\xi^{(i)})u_i^p.
\]
By Cauchy--Schwarz and \eqref{stab-variance},
\[
 \frac{|b|^2(e^{\mathsf T}Be)^2}{a^2p^2(1-\alpha)^2r^2}
 \le e^{\mathsf T}Me\,\frac{1-r}r.
\]
Using $e^{\mathsf T}Be\ge1-e^{\mathsf T}Me$ here and in
\eqref{source3} gives the two bounds in \eqref{stab-min},
respectively.
\end{proof}

We next bound $\int x^2u^2\,d\sigma$ in two ways. For every unit vector $e$,
\begin{align}
 \frac{1+(2n+1)\beta}a\int x^2u^2\,d\sigma
 &\le e^{\mathsf T}Me+\beta r+\frac1a\int_*(b\cdot\xi)x^2u^p,
 \label{stab-pde}\\
 \frac{1-\alpha+\beta}a\int x^2u^2\,d\sigma
 &\le\Big(\beta-\frac{(1-\alpha)e^{\mathsf T}Me}{Q(1-\alpha^2)-1}\Big)r
 +\frac1a\int_*(b\cdot\xi)x^2u^p. \label{stab-shift}
\end{align}
Testing \eqref{EL} against $x^2u$ and using
$\Delta_Hx^2=2-2(2n+1)x^2-2y^2$ and
$(a+b\cdot\xi^{(i)})u_i^p=\alpha u_i^2\ge0$ gives \eqref{stab-pde}.
As $\int_*xu^p=0$ and $Q(1-\alpha^2)-1\ge1$, \eqref{shift} for
$f=xu$ and \eqref{loc} for $\phi=x$ give \eqref{stab-shift}.

For a maximizing direction $e$ in \eqref{stab-rel}, we have
$xu+p\rho Z_e=p\rho\Phi_e$. Dividing
$\mathcal Q(xu+p\rho Z_e,xu+p\rho Z_e)\ge0$ by $a(1-\alpha)p$
and dropping a nonpositive multiple of $\int y^2u^2\,d\sigma$,
we obtain from \eqref{stab-blocks}
\begin{align*}
 0\le{}&r\Big(\frac\beta{p(1-\alpha)}-p\rho^2\Big)
 +\Big(4\rho+3p\rho^2-\frac\beta{p(1-\alpha)}\Big)
 \frac1a\int x^2u^2\,d\sigma-\frac{e^{\mathsf T}Me}{(n+1)(1-\alpha)}\\
 &+\frac b{a(1-\alpha)}\cdot\int_*\Big[
 -\Big(\frac1{n+1}+2\rho+2\rho^2\Big)x^2\xi+2\rho^2y^2\xi
 +(2\rho+4\rho^2)xyJ\xi\Big]u^p.
\end{align*}
Suppose that the coefficient of $\int x^2u^2\,d\sigma$ is positive,
that is,
\begin{equation}\label{stab-positive}
 4\rho+3p\rho^2>\frac\beta{p(1-\alpha)}.
\end{equation}
Substituting \eqref{stab-pde} and dividing by $r e^{\mathsf T}Me$,
we obtain
\begin{equation}\label{stab-first}
\begin{aligned}
 &\frac1r\Big[\frac1{(n+1)(1-\alpha)}
 -\frac{4\rho+3p\rho^2-\frac\beta{p(1-\alpha)}}{1+(2n+1)\beta}\Big]\\
 &\quad-\frac1{e^{\mathsf T}Me}\Big[\frac\beta{p(1-\alpha)}-p\rho^2
 +\frac{\beta(4\rho+3p\rho^2-\frac\beta{p(1-\alpha)})}{1+(2n+1)\beta}\Big]\\
 &\quad\le\frac{|b|}{a(1-\alpha)re^{\mathsf T}Me}\Big|\int_*\Big[
 \Big(\frac{(1-\alpha)(4\rho+3p\rho^2)-\frac\beta p}{1+(2n+1)\beta}
 -\frac1{n+1}-2\rho-2\rho^2\Big)x^2\xi\\
 &\qquad+2\rho^2y^2\xi+(2\rho+4\rho^2)xyJ\xi\Big]u^p\Big|.
\end{aligned}
\end{equation}
Using \eqref{stab-shift} in place of \eqref{stab-pde} gives
\begin{equation}\label{stab-second}
\begin{aligned}
 &\frac1{(n+1)(1-\alpha)r}
 +\frac{(1-\alpha)(4\rho+3p\rho^2)-\frac\beta p}
 {(1-\alpha+\beta)[Q(1-\alpha^2)-1]}
 -\frac1{e^{\mathsf T}Me}\Big[
 \frac{\beta(\frac1p+4\rho+3p\rho^2)}{1-\alpha+\beta}-p\rho^2\Big]\\
 &\quad\le\frac{|b|}{a(1-\alpha)re^{\mathsf T}Me}\Big|\int_*\Big[
 \Big(\frac{(1-\alpha)(4\rho+3p\rho^2)-\frac\beta p}{1-\alpha+\beta}
 -\frac1{n+1}-2\rho-2\rho^2\Big)x^2\xi\\
 &\qquad+2\rho^2y^2\xi+(2\rho+4\rho^2)xyJ\xi\Big]u^p\Big|.
\end{aligned}
\end{equation}
By \eqref{stab-positive}, both coefficients of $x^2\xi$ in
\eqref{stab-first} and \eqref{stab-second} satisfy the hypothesis
below. The second bound exploits the cancellation of odd moments
for two equal antipodal masses.

\begin{lemma}\label{cubic}
Let $e$ be as in \eqref{stab-rel} and suppose that
$c\ge-1/(n+1)-2\rho-2\rho^2$. Then
\[
 \frac1{(e^{\mathsf T}Me)^2}\Big|\int_*
 \big[(cx^2+2\rho^2y^2)\xi+(2\rho+4\rho^2)xyJ\xi\big]u^p\Big|^2
\]
is bounded above by both
\begin{equation}\label{stab-Y1}
 \Big(c+2\rho^2\frac{(Je)^{\mathsf T}MJe}{e^{\mathsf T}Me}\Big)^2
 +(2\rho+4\rho^2)^2\frac{(Je)^{\mathsf T}MJe}{e^{\mathsf T}Me},
\end{equation}
and
\begin{equation}\label{stab-Y2}
\begin{aligned}
 &\Big[c\Big(\frac1\rho-\frac{(Je)^{\mathsf T}MJe}{e^{\mathsf T}Me}\Big)
 -(2\rho+6\rho^2)\frac{(Je)^{\mathsf T}MJe}{e^{\mathsf T}Me}\Big]^2\\
 &\quad+\max\big\{(2\rho+4\rho^2)^2,4c(2\rho+6\rho^2-c)\big\}
 \Big(\frac1\rho-\frac{2(Je)^{\mathsf T}MJe}{e^{\mathsf T}Me}\Big)
 \frac{(Je)^{\mathsf T}MJe}{e^{\mathsf T}Me}.
\end{aligned}
\end{equation}
\end{lemma}

\begin{proof}
Since $\xi$ and $J\xi$ are orthonormal, the squared norm of the vector is
$(cx^2+2\rho^2y^2)^2+(2\rho+4\rho^2)^2x^2y^2$.
The discriminant of this quadratic form in $x^2,y^2$ has the sign of
\[
 (2\rho+4\rho^2)^2+8\rho^2c\ge(2\rho+4\rho^2)^2
 -8\rho^2\Big(\frac1{n+1}+2\rho+2\rho^2\Big)
 =4\rho^2\Big(1-\frac2{n+1}\Big)\ge0.
\]
Hence its square root is concave on the nonnegative quadrant
and homogeneous of degree one. The triangle inequality followed
by Jensen's inequality gives \eqref{stab-Y1}.

For the second bound, we use $\int_*\xi u^p=0$ and $\int_*yu^p=0$ to replace the vector by
\[
 c(x^2-1)\xi+(2\rho+6\rho^2)y^2\xi
 +(2\rho+4\rho^2)y(xJ\xi-Je-y\xi).
\]
Since $xJ\xi-Je-y\xi$ is orthogonal to $\xi$ and has squared
norm $1-x^2-y^2$, the new vector has squared norm
\[
 \big[(2\rho+6\rho^2-c)y^2-c(1-x^2-y^2)\big]^2
 +(2\rho+4\rho^2)^2y^2(1-x^2-y^2).
\]
Replacing $(2\rho+4\rho^2)^2$ by the maximum in \eqref{stab-Y2}
gives an upper bound which, as a quadratic form in $y^2$ and
$1-x^2-y^2$, has nonnegative discriminant. By \eqref{stab-rel},
\[
 \frac1{e^{\mathsf T}Me}\int_*y^2u^p
 =\frac{(Je)^{\mathsf T}MJe}{e^{\mathsf T}Me},\qquad
 \frac1{e^{\mathsf T}Me}\int_*(1-x^2-y^2)u^p
 =\frac1\rho-\frac{2(Je)^{\mathsf T}MJe}{e^{\mathsf T}Me},
\]
so the same argument gives \eqref{stab-Y2}.
\end{proof}

\subsection{The case \texorpdfstring{$n=3$}{n = 3}}\label{sec:three}

Here $p=8/3$, $Q=8$ and $\beta=\alpha/9$. We use \eqref{stab-second}
twice. Once $m\le\rho<2/5$, Proposition~\ref{mass-both} gives
$r<11/18$. We can then use $(1-r)/r>7/11$ in the same inequality
to improve the bound on $\rho$.

\begin{lemma}\label{three-principal}
Let $n=3$ and suppose that $u$ is stable with $0<r<1$. Then
$\rho<2/5$. If in addition $r\le11/18$, then $\rho<9/40$.
\end{lemma}

\begin{proof}
We may assume that $\rho\ge9/40$. Then \eqref{stab-positive}
holds and the coefficient of $x^2\xi$ in \eqref{stab-second} is
\[
 c=\frac{(1-\alpha)(4\rho+8\rho^2)-\frac38\beta}{1-\alpha+\beta}
 -\frac14-2\rho-2\rho^2
 =2\rho+6\rho^2-\frac14
 -\frac{\beta(\frac38+4\rho+8\rho^2)}{1-\alpha+\beta}.
\]
We first show that
\begin{equation}\label{three-mult}
 \frac{|b|}{ar(1-\alpha)}\le\frac{11}7\sqrt{\frac{1-r}r},\qquad
 \frac{|b|^2}{a^2r^2(1-\alpha)^2}\le\frac95\cdot\frac{1-r}r+\frac13.
\end{equation}
Suppose $b\ne0$ and take $e=b/|b|$. For $e^{\mathsf T}Me\le3/14$,
the first bound in \eqref{stab-min} is less than $(11/7)^2$. On
$[3/14,1]$ the square root of the second is a convex function of
$e^{\mathsf T}Me$ divided by a positive affine function. Its maximum
is attained at an endpoint, and both endpoint values are less than $11/7$.

For the second inequality, we use
$e^{\mathsf T}Be\ge1-e^{\mathsf T}Me$ in \eqref{source2} and
divide by $(1-\alpha)r$ to obtain
\begin{align*}
 &\Big[1-\frac{p-1}p(1-e^{\mathsf T}Me)\Big]^2
 \frac{|b|^2}{a^2(1-\alpha)^2r(1-r)}
 +\frac{(1-\alpha+\beta)|b|^2(1-e^{\mathsf T}Me)^2}{p^2(1-\alpha)^3a^2r^2}\\
 &\quad\le\frac\beta{1-\alpha}
 +\frac{|b|}{ar(1-\alpha)}e^{\mathsf T}Me(1-e^{\mathsf T}Me).
\end{align*}
The left-hand side minus the right-hand side is a quadratic
polynomial in $1-e^{\mathsf T}Me$ with positive leading coefficient.
Its discriminant is therefore nonnegative, which gives
\begin{align*}
 &\Big[\frac{1-\alpha+\beta}{p^2(1-\alpha)}
 \frac{|b|^2}{a^2r^2(1-\alpha)^2}+\frac{|b|}{par(1-\alpha)}
 -\frac\beta{1-\alpha}\Big(\frac{p-1}p\Big)^2\Big]
 \frac{|b|^2}{a^2(1-\alpha)^2r(1-r)}\\
 &\quad\le\Big[\frac{\beta(1-\alpha+\beta)}{p^2(1-\alpha)^2}+\frac14\Big]
 \frac{|b|^2}{a^2r^2(1-\alpha)^2}+\frac{\beta|b|}{ar(1-\alpha)^2}.
\end{align*}
If the second inequality in \eqref{three-mult} fails, then
\[
 \frac{1-r}r<\frac59\Big(\frac{|b|^2}{a^2r^2(1-\alpha)^2}-\frac13\Big).
\]
Multiplying the discriminant inequality by $(1-r)/r$, using this
bound on the right, dividing by $5|b|/[9ar(1-\alpha)]$ and
estimating the coefficients from below gives
\[
 \frac1{50}\Big(\frac{|b|}{ar(1-\alpha)}\Big)^3
 +\frac7{80}\Big(\frac{|b|}{ar(1-\alpha)}\Big)^2
 -\frac7{24}\cdot\frac{|b|}{ar(1-\alpha)}+\frac7{36}<0.
\]
Using
$\big(|b|/[ar(1-\alpha)]\big)^3\ge3|b|/[ar(1-\alpha)]-2$,
we bound the left-hand side below by a quadratic with positive
leading coefficient and negative discriminant, proving \eqref{three-mult}.

We return to the maximizing direction $e$ in \eqref{stab-rel}.
Suppose first that $\rho\ge1$. Expanding
$4c(2\rho+6\rho^2-c)-(2\rho+4\rho^2)^2$ in powers of $\rho-1$,
we find that all its coefficients are positive. Thus the maximum
in \eqref{stab-Y2} is attained by $4c(2\rho+6\rho^2-c)$, and
\eqref{stab-Y2} reduces to
\begin{equation}\label{three-square}
 \Big[\frac c\rho+(2\rho+6\rho^2-3c)
 \frac{(Je)^{\mathsf T}MJe}{e^{\mathsf T}Me}\Big]^2.
\end{equation}
In \eqref{stab-second} we write $1/r=1+(1-r)/r$ and use the
second inequality in \eqref{three-mult} to bound $(1-r)/r$ from
below. Applying \eqref{three-square} and completing the square
in $|b|/[ar(1-\alpha)]$, we obtain
\begin{equation}\label{three-large}
\begin{aligned}
 &\frac1{4(1-\alpha)}
 +\frac{(1-\alpha)(4\rho+8\rho^2)-\frac38\beta}
 {(1-\alpha+\beta)[8(1-\alpha^2)-1]}
 -\frac1{e^{\mathsf T}Me}\Big[
 \frac{\beta(\frac38+4\rho+8\rho^2)}{1-\alpha+\beta}
 -\frac83\rho^2\Big]\\
 &\quad\le\frac5{108(1-\alpha)}+\frac{9(1-\alpha)}5
 \Big[\frac c\rho+(2\rho+6\rho^2-3c)
 \frac{(Je)^{\mathsf T}MJe}{e^{\mathsf T}Me}\Big]^2.
\end{aligned}
\end{equation}
By \eqref{stab-rel}, the left-hand side of \eqref{three-large}
is affine and the right-hand side is convex in
$(Je)^{\mathsf T}MJe/e^{\mathsf T}Me$. At the endpoints $0$ and
$1/(2\rho)$, \eqref{three-square} equals $c^2/\rho^2$ and
$(2\rho+6\rho^2-c)^2/(4\rho^2)$, respectively. In either case,
subtracting the right-hand side of \eqref{three-large} from the
left and multiplying by $\rho^2$ gives a quartic polynomial in
$\rho-1$ with positive coefficients. This contradicts
\eqref{three-large}.

For $9/40\le\rho\le1$ we improve \eqref{stab-Y1} using the
zero-barycenter condition. Since $\int_*xu^p=\int_*yu^p=0$,
subtracting $(c+2\rho+2\rho^2)(xe+yJe)/6$ from the vector in
square brackets in \eqref{stab-second} leaves the integral
unchanged. We claim that the quantity in Lemma~\ref{cubic} is
bounded above by
\begin{equation}\label{three-centered}
\begin{aligned}
 &\Big(c+2\rho^2\frac{(Je)^{\mathsf T}MJe}{e^{\mathsf T}Me}\Big)^2
 +(2\rho+4\rho^2)^2\frac{(Je)^{\mathsf T}MJe}{e^{\mathsf T}Me}\\
 &\quad-\frac{c+2\rho+2\rho^2}3\Big[
 \Big(c+2\rho^2\frac{(Je)^{\mathsf T}MJe}{e^{\mathsf T}Me}\Big)
 \Big(1-\frac{(Je)^{\mathsf T}MJe}{e^{\mathsf T}Me}\Big)
 +2(2\rho+4\rho^2)\frac{(Je)^{\mathsf T}MJe}{e^{\mathsf T}Me}\Big]\\
 &\quad+\frac{(c+2\rho+2\rho^2)^2}{36e^{\mathsf T}Me}
 \Big(1+\frac{(Je)^{\mathsf T}MJe}{e^{\mathsf T}Me}\Big).
\end{aligned}
\end{equation}
Indeed, the squared norm of the resulting vector is
\begin{align*}
 &(cx^2+2\rho^2y^2)^2+(2\rho+4\rho^2)^2x^2y^2
 +\frac{(c+2\rho+2\rho^2)^2}{36}(x^2+y^2)\\
 &\quad-\frac{c+2\rho+2\rho^2}3
 \big[(cx^2+2\rho^2y^2)(x^2-y^2)+2(2\rho+4\rho^2)x^2y^2\big].
\end{align*}
Setting $y^2=1-x^2$ in the quartic part gives the coefficient of $x^4$ as
\[
 -\frac13(2\rho+6\rho^2-c)(c+2\rho+2\rho^2)\le0.
\]
Thus dividing the quartic part by $x^2+y^2$ gives a concave
function of $x^2$ and $y^2$, homogeneous of degree one, which we
extend by zero at the origin. Applying Cauchy--Schwarz with weight
$x^2+y^2$ and then Jensen's inequality gives \eqref{three-centered}.

If we subtract $(c+2\rho+2\rho^2)(xe+yJe)/4$ instead, the
coefficient of $x^4$ vanishes. The same argument then gives
\eqref{three-centered} with $1/3$ and $1/36$ replaced by $1/2$
and $1/16$, respectively. We use the first bound for $\rho\le1/2$
and the second for $\rho\ge1/2$. By \eqref{stab-rel} and
$0\le c+2\rho+2\rho^2\le16\rho^2$, both bounds are convex in
$(Je)^{\mathsf T}MJe/e^{\mathsf T}Me$. Indeed, the coefficients
of the quadratic terms are, respectively,
\[
 4\rho^4+\frac{c+2\rho+2\rho^2}6
 \Big(4\rho^2-\frac{c+2\rho+2\rho^2}6\Big)>0\quad\text{and}\quad
 4\rho^4+\frac{c+2\rho+2\rho^2}4
 \Big(4\rho^2-\frac{c+2\rho+2\rho^2}4\Big)>0.
\]

We now substitute these estimates into \eqref{stab-second} and
complete the square as above. For $1/2\le\rho\le1$, we use the
second inequality in \eqref{three-mult}. The left-hand side of
\eqref{three-large} is then bounded above by $5/[108(1-\alpha)]$
plus $9(1-\alpha)/5$ times the bound obtained with the factor $1/4$. For
$2/5\le\rho\le1/2$, the first inequality in \eqref{three-mult}
gives the upper bound $(11/7)^2(1-\alpha)$ times
\eqref{three-centered}.

For $9/40\le\rho\le2/5$, the additional assumption $r\le11/18$
gives
\[
 \frac{1-r}{4(1-\alpha)r}
 =\frac{1-r}r+\frac{4\alpha-3}{4(1-\alpha)}\frac{1-r}r
 \ge\frac7{11}+\frac{4\alpha-3}{4(1-\alpha)}\frac{1-r}r.
\]
Completing the square with the last term gives the upper bound
$(11/7)^2(1-\alpha)/(4\alpha-3)$ times \eqref{three-centered}
minus $7/11$.

In each case the left-hand side of \eqref{three-large} minus its
upper bound is concave in $(Je)^{\mathsf T}MJe/e^{\mathsf T}Me$.
By \eqref{stab-rel} we need only consider the endpoints $0$ and
$\min\{1,1/(2\rho)\}$. Multiplying the difference by $\rho$ at
$0$ or $1$ and by $\rho^2$ at $1/(2\rho)$, we obtain polynomials
in $\rho$ which are positive at both endpoints of the respective
intervals. In each polynomial the constant term and the leading
coefficient are negative, and the coefficients have exactly two
sign changes. Thus each polynomial has a positive root on each side
of its interval. By Descartes' rule of signs these are the only
positive roots. Thus each polynomial is positive throughout the
corresponding interval, contradicting the upper bounds.
\end{proof}

We use $r\le11/18$ again in \eqref{stab-trace}. It gives
$\sqrt{r(1-r)}\le\sqrt{11/7}(1-r)$, so we can compare the linear
term and the term involving $b$ with the negative multiple of $1-r$.

\begin{lemma}\label{trace-d3}
Let $n=3$. If $M\preceq9B/40$ and $0<r\le11/18$, then
\eqref{stab-trace} cannot hold.
\end{lemma}

\begin{proof}
Since $B\succeq I-M\succeq I-9B/40$ and $B+JBJ^{\mathsf T}=2I$,
\[
 \frac{40}{49}I\preceq B\preceq\frac{58}{49}I.
\]
The symmetric matrix $pB^{-1/2}MB^{-1/2}$ has spectrum in $[0,3/5]$,
so its distance from $3I/10$ in operator norm is at most $3/10$.
Conjugating by $B^{1/2}$ and using the bounds on $B$ gives
\begin{equation}\label{three-op}
 \Big\|pB^{-1}M-\frac3{10}I\Big\|_{\rm op}\le\frac3{10}\sqrt{\frac{29}{20}},
 \qquad\Big\|pB^{-1}M-\frac13I\Big\|_{\rm op}<\frac25.
\end{equation}
For every unit vector $e$ we also have
\[
 \Big|e^{\mathsf T}\Big(pB^{-1}M-\frac3{10}I\Big)e\Big|\le\frac3{10}
 \sqrt{(e^{\mathsf T}Be)(e^{\mathsf T}B^{-1}e)},\qquad
 B+\frac{40\cdot58}{49^2}B^{-1}\preceq2I.
\]
The arithmetic--geometric mean inequality gives a sharper bound for the symmetric part,
\begin{equation}\label{three-sym}
 \Big\|\frac p2(B^{-1}M+MB^{-1})-\frac3{10}I\Big\|_{\rm op}
 \le\frac3{10}\cdot\frac{49}{\sqrt{40\cdot58}}.
\end{equation}

To estimate the last term of \eqref{stab-trace}, we use \eqref{KW},
$\int_*\xi u^p=0$ and \eqref{stab-variance} as in Lemma~\ref{multiplier} to obtain
\[
 \frac{|b|}{a(1-\alpha)}
 =\frac pa\Big|B^{-1}\int\xi u^2\,d\sigma\Big|
 \le p\big\|B^{-1}MB^{-1}\big\|_{\rm op}^{\frac12}\sqrt{r(1-r)}
 \le p\sqrt{\frac9{40}\cdot\frac{49}{40}}\sqrt{r(1-r)}
 =\frac75\sqrt{r(1-r)}.
\]
Since $(\xi+\mathrm iJ\xi)\cdot(\xi+\mathrm iJ\xi)=0$ and
$\int_*\xi u^p=0$, we may replace $I/3$ by $3I/10$ in both
matrix factors in the last term of \eqref{stab-trace}, provided
we also replace $1/4$ by $1/4-2/(30p)=9/40$. By \eqref{three-op}
and the orthonormality of $\xi$ and $J\xi$,
\begin{gather*}
 \Big|(\xi+\mathrm iJ\xi)^{\mathsf T}\Big(pB^{-1}M-\frac3{10}I\Big)\xi\Big|
 \le\frac3{10}\sqrt{\frac{29}{20}},\quad
 \Big|(\xi+\mathrm iJ\xi)^{\mathsf T}\Big(pB^{-1}M-\frac3{10}I\Big)
 (\xi+\mathrm iJ\xi)\Big|\le\frac35\sqrt{\frac{29}{20}},\\
 \Big|(\xi+\mathrm iJ\xi)^{\mathsf T}\Big(pB^{-1}M-\frac3{10}I\Big)
 \Big(pMB^{-1}-\frac3{10}I\Big)(\xi+\mathrm iJ\xi)\Big|
 \le\frac9{100}\cdot\frac{29}{20}.
\end{gather*}
In the last inequality, the modulus equals the difference of the
two eigenvalues of the positive semidefinite matrix compressed
to the plane spanned by $\xi$ and $J\xi$. Moreover,
\[
 \int_*|b\cdot(\xi+\mathrm iJ\xi)|^2u^p
 =b^{\mathsf T}(M+JMJ^{\mathsf T})b
 \le\frac9{40}b^{\mathsf T}(B+JBJ^{\mathsf T})b
 =\frac9{20}|b|^2.
\]
Hence the absolute value of the last term in \eqref{stab-trace}
is at most
\begin{equation}\label{three-cubic}
 2\sqrt{\frac9{20}}\frac{|b|}{a(1-\alpha)}\Big[
 \Big(1+\frac9{20}\Big)\frac3{10}\sqrt{\frac{29}{20}}
 +\frac9{100p}\cdot\frac{29}{20}\Big]
 \le\frac{13}{12}\sqrt{r(1-r)}.
\end{equation}

We next estimate the term linear in $pB^{-1}M-I/3$.
The quadratic forms associated with trace-free symmetric matrices
commuting or anticommuting with $J$ are eigenfunctions of $-\Delta_H$
with eigenvalues $16$ and $12$, respectively. It follows that
\begin{align*}
 &-\frac{\Delta_H}{12}\Big[
 \frac{16}3\xi^{\mathsf T}\Big(pB^{-1}M-\frac13I\Big)\xi
 -\frac43(J\xi)^{\mathsf T}\Big(pB^{-1}M-\frac13I\Big)J\xi\Big]\\
 &\quad=\tr\Big[\Big(6\xi\xi^{\mathsf T}
 -\frac23(J\xi)(J\xi)^{\mathsf T}-\frac23I\Big)
 \Big(pB^{-1}M-\frac13I\Big)\Big].
\end{align*}
Replacing $I/3$ by $3I/10$ changes the expression in square
brackets on the left by a constant. By \eqref{three-sym}, the
resulting quadratic form has symmetric matrix of operator norm
at most $98/\sqrt{40\cdot58}$. Hence its horizontal gradient has
norm at most $196/\sqrt{40\cdot58}$. Integrating by parts against
$u^2/a$ and using \eqref{mass-eq} and $\beta=\alpha/9$, we obtain
\begin{equation}\label{three-linear}
\begin{aligned}
 &\frac1a\int u^2\tr\Big[\Big(6\xi\xi^{\mathsf T}
 -\frac23(J\xi)(J\xi)^{\mathsf T}-\frac23I\Big)
 \Big(pB^{-1}M-\frac13I\Big)\Big]\,d\sigma\\
 &\quad\le\frac1{6a}\cdot\frac{196}{\sqrt{40\cdot58}}
 \int u|\HH u|\,d\sigma
 \le\frac{98}{\sqrt{40\cdot58}}\sqrt{\frac{r(1-r)}\alpha}.
\end{aligned}
\end{equation}

For $r\le11/20$, the quadratic term is at most $2r(2/5)^2$ by
\eqref{three-op} and
$-I+3\xi\xi^{\mathsf T}-(J\xi)(J\xi)^{\mathsf T}\preceq2\xi\xi^{\mathsf T}$.
Thus \eqref{stab-trace}, \eqref{three-cubic}, \eqref{three-linear}
and $\alpha>21/25$ give
\[
 \frac{15}8<\frac{p-2}{1-\alpha}(1-r)
 \le\frac{49}{\sqrt{40\cdot58\cdot\frac{21}{25}}}
 +2\cdot\frac{11}{20}\Big(\frac25\Big)^2+\frac{13}{24}<\frac{15}8,
\]
a contradiction.

Suppose now that $11/20\le r\le11/18$. Applying \eqref{stab-pde}
to a principal eigenvector of $\int\xi\xi^{\mathsf T}u^2\,d\sigma$
and using $m\le\rho\le9/40$ and $|b|/a\le7(1-\alpha)/10$, we get
\[
 \frac{1+7\beta}a\Big\|\int\xi\xi^{\mathsf T}u^2\,d\sigma\Big\|_{\rm op}
 \le\Big(1+\frac{|b|}a\Big)\frac9{40}+\beta r
 <\frac{1+4\beta}3r+\beta r.
\]
Thus $\|\int\xi\xi^{\mathsf T}u^2\,d\sigma\|_{\rm op}<ar/3$.
It follows that
\[
 \int\big[-I+3\xi\xi^{\mathsf T}-(J\xi)(J\xi)^{\mathsf T}\big]
 u^2\,d\sigma\preceq0,
\]
so the quadratic term in \eqref{stab-trace} is nonpositive.
Dividing \eqref{stab-trace} by $1-r$ and using \eqref{three-cubic},
\eqref{three-linear} and $r/(1-r)\le11/7$, we obtain
\[
 \frac{25}6<\frac{p-2}{1-\alpha}
 \le\Big(\frac{98}{\sqrt{40\cdot58\cdot\frac{21}{25}}}+\frac{13}{12}\Big)
 \sqrt{\frac{11}7}<\frac{25}6,
\]
which is again a contradiction.
\end{proof}

\begin{proposition}\label{three-main}
For $n=3$, the only stable solution of the relaxed problem is
$u\equiv1$ with no atoms.
\end{proposition}

\begin{proof}
Suppose that $r<1$. By \eqref{stab-rel} and
Lemma~\ref{three-principal}, $m\le\rho<2/5$. Proposition~\ref{mass-both}
then gives $r<11/18$. Applying Lemma~\ref{three-principal} once more,
we obtain $\rho<9/40$ and hence $M\preceq9B/40$. This contradicts
\eqref{stab-trace} by Lemma~\ref{trace-d3}. Thus $r=1$, and the
conclusion follows from \eqref{mass-eq}.
\end{proof}

\subsection{The case \texorpdfstring{$n\ge4$}{n at least 4}}

For $n\ge4$ we bound $\rho$ by a single application of stability
along $\Phi_e$. Since we have no upper bound for $r$ strictly below
one, we must compare the remaining terms in \eqref{stab-trace}
with $1-r$ even as $r\to1$.

\begin{lemma}\label{four-principal}
Let $n\ge4$ and suppose that $u$ is stable with $0<r<1$. Then
\begin{equation}\label{stab-t}
 \rho<\frac17.
\end{equation}
\end{lemma}

\begin{proof}
We first show that
\begin{equation}\label{stab-source}
 \frac{|b|^2}{a^2(1-\alpha)^2}\le\min\Big\{10\rho,\frac{15}8\Big\}r(1-r).
\end{equation}
Suppose $b\ne0$ and take $e=b/|b|$ in \eqref{stab-min}. Since
$p\le5/2$ and $m\le\rho$, the first bound is at most
$10e^{\mathsf T}Me\le10\rho$ for $e^{\mathsf T}Me\le3/16$.
For $e^{\mathsf T}Me\ge3/16$, we use the second bound. It is
increasing in $p$ and convex in $\beta/(1-\alpha)$. As in the
proof of \eqref{three-mult}, its maximum in $e^{\mathsf T}Me$ is
attained at an endpoint. Taking $p=5/2$ and evaluating at the
endpoints of $[0,3/7]$ for $\beta/(1-\alpha)$ and of $[3/16,1]$
for $e^{\mathsf T}Me$ gives the bound $15/8$. This proves
\eqref{stab-source}.

Suppose $\rho\ge1/7$, so that \eqref{stab-positive} holds. By
\eqref{stab-source}, $|b|/[ar(1-\alpha)]$ is bounded by a multiple
of $\sqrt{(1-r)/r}$. Writing $1/r=1+(1-r)/r$, we can therefore
eliminate $r$ by completing the square.

For $n=4,5$ and $1/7\le\rho\le3/14$, the coefficient of $1/r$
in \eqref{stab-first} is positive. Using \eqref{stab-source}
with $10\rho$ and \eqref{stab-Y1} in \eqref{stab-first}, we obtain
\begin{equation}\label{stab-low}
\begin{aligned}
 &\Big[\frac1{(n+1)(1-\alpha)}
 -\frac{4\rho+3p\rho^2-\frac\beta{p(1-\alpha)}}{1+(2n+1)\beta}\Big]
 \Big[\frac1{(n+1)(1-\alpha)}
 -\frac{4\rho+3p\rho^2-\frac\beta{p(1-\alpha)}}{1+(2n+1)\beta}\\
 &\qquad-\frac1{e^{\mathsf T}Me}\Big(\frac\beta{p(1-\alpha)}-p\rho^2
 +\frac{\beta(4\rho+3p\rho^2-\frac\beta{p(1-\alpha)})}
 {1+(2n+1)\beta}\Big)\Big]\\
 &\quad\le\frac{5\rho}2\Big[
 \Big(c+2\rho^2\frac{(Je)^{\mathsf T}MJe}{e^{\mathsf T}Me}\Big)^2
 +(2\rho+4\rho^2)^2\frac{(Je)^{\mathsf T}MJe}{e^{\mathsf T}Me}\Big],
\end{aligned}
\end{equation}
where $c$ is the coefficient of $x^2\xi$ in \eqref{stab-first}.
By \eqref{stab-rel}, the left-hand side minus the right-hand side
is concave in $(Je)^{\mathsf T}MJe/e^{\mathsf T}Me\in[0,1]$.
At either endpoint, multiplying this difference by $\rho$ gives
a concave polynomial on $[1/7,3/14]$ which is positive at both
endpoints. This contradicts \eqref{stab-low}.

For $\rho\ge3/14$ when $n=4,5$ and $\rho\ge1/7$ when $n\ge6$,
we complete the square in \eqref{stab-second} to obtain
\begin{equation}\label{stab-high}
\begin{aligned}
 &\frac1{(n+1)(1-\alpha)}
 +\frac{(1-\alpha)(4\rho+3p\rho^2)-\frac\beta p}
 {(1-\alpha+\beta)[Q(1-\alpha^2)-1]}
 -\frac1{e^{\mathsf T}Me}\Big[
 \frac{\beta(\frac1p+4\rho+3p\rho^2)}{1-\alpha+\beta}-p\rho^2\Big]\\
 &\quad\le\frac{(n+1)|b|^2}{4a^2(1-\alpha)r(1-r)}\cdot
 \frac1{(e^{\mathsf T}Me)^2}\Big|\int_*
 \big[(cx^2+2\rho^2y^2)\xi+(2\rho+4\rho^2)xyJ\xi\big]u^p\Big|^2,
\end{aligned}
\end{equation}
where $c$ is now the coefficient of $x^2\xi$ in \eqref{stab-second}.
For $n=4,5$, the first factor on the right of \eqref{stab-high}
is at most $15(n+1)(1-\alpha)/32$ by \eqref{stab-source}.

For $n\ge6$, we simplify the coefficients in \eqref{stab-high}.
By the exponential series,
\[
 \frac{\log2}{n+1}+\frac{(\log2)^2}{2(n+1)^2}
 \le\frac1\alpha-1\le\frac{2\log2}{2(n+1)-\log2}.
\]
Since $(1-\alpha)/\beta=n^2(1/\alpha-1)$, we obtain
\begin{equation}\label{stab-ratio}
 \frac1\alpha\le1+\frac{7n-3}{10n^2}\quad(n\ge4),\qquad
 \frac{10}{7n-3}\le\frac\beta{1-\alpha}
 <\min\Big\{\frac7{26},\frac5{3n}\Big\}\quad(n\ge6).
\end{equation}
Similarly, for $n\ge6$,
\[
 Q(1-\alpha^2)-1
 \le4\log2-1-\frac{4(\log2)^2}{n+1}
 \Big(1-\frac{2\log2}{3(n+1)}\Big)
 \le\frac{16n}{9(n+1)}.
\]
Thus $\beta/(1-\alpha+\beta)<7/33$ and
$(1-\alpha+\beta)[Q(1-\alpha^2)-1]\le2(1-\alpha)$.
Together with $(n+1)(1-\alpha)<\log2$, these inequalities give
\begin{equation}\label{stab-six}
\begin{aligned}
 \frac1{(n+1)(1-\alpha)}
 +\frac{(1-\alpha)(4\rho+3p\rho^2)-\frac\beta p}
 {(1-\alpha+\beta)[Q(1-\alpha^2)-1]}&\ge\frac{11}8+2\rho+3\rho^2,\\
 \frac{\beta(\frac1p+4\rho+3p\rho^2)}{1-\alpha+\beta}-p\rho^2
 &\le\frac{\beta(\frac12+4\rho+6\rho^2)}{1-\alpha+\beta}-2\rho^2,\\
 2\rho+4\rho^2-\frac{\beta(\frac65+4\rho+6\rho^2)}{1-\alpha+\beta}
 \le c&\le
 2\rho+4\rho^2-\frac{\beta(\frac25+4\rho+\frac95\rho^2)}{1-\alpha+\beta}.
\end{aligned}
\end{equation}
Moreover, the second bound in \eqref{stab-min} is at most $3/2$
at both $e^{\mathsf T}Me=0$ and $e^{\mathsf T}Me=1$. Arguing as
in the proof of \eqref{stab-source}, we obtain
\[
 \frac{(n+1)|b|^2}{4a^2(1-\alpha)r(1-r)}\le\frac38(n+1)(1-\alpha)
 <\frac4{15}.
\]

Suppose first that $\rho\le1/2$. We apply \eqref{stab-Y1} in
\eqref{stab-high}. For $n\ge6$ we may use the upper bound for $c$
in \eqref{stab-six}, since the sum of the two bounds for $c$ is
positive. The resulting difference between the left- and right-hand
sides is concave in $(Je)^{\mathsf T}MJe/e^{\mathsf T}Me\in[0,1]$
and, for $n\ge6$, separately in
$\beta/(1-\alpha+\beta)\in[0,7/33]$. It suffices to consider the
endpoints of these intervals.

In each case $\rho$ times the difference is a quintic polynomial
in $\rho$ with coefficient signs $-,+,+,+,-,-$ in increasing
powers of $\rho$, except that the constant term vanishes at
$\beta/(1-\alpha+\beta)=0$. By Descartes' rule of signs its
derivative has a unique positive root, corresponding to a maximum.
The polynomial is positive at $\rho=1/2$ and at the lower endpoint
$\rho=3/14$ for $n=4,5$ or $\rho=1/7$ for $n\ge6$. This contradicts
\eqref{stab-high}.

Suppose next that $\rho\ge1/2$. We use \eqref{stab-Y2} and note
that $\rho\le c\le2\rho+6\rho^2$. If the maximum in
\eqref{stab-Y2} equals $4c(2\rho+6\rho^2-c)$, the coefficient of
the square of $(Je)^{\mathsf T}MJe/e^{\mathsf T}Me$ is
$(2\rho+6\rho^2-3c)^2$. Otherwise it is bounded below by
\[
 (3\rho+6\rho^2)^2-2(2\rho+4\rho^2)^2=\rho^2(1+2\rho)^2>0.
\]
Thus \eqref{stab-Y2} is convex in
$(Je)^{\mathsf T}MJe/e^{\mathsf T}Me\in[0,1/(2\rho)]$, with
endpoint values $c^2/\rho^2$ and $(2\rho+6\rho^2-c)^2/(4\rho^2)$.
For $n\ge6$, we use the upper bound for $c$ in \eqref{stab-six}
in the first expression and the lower bound in the second, and
again consider the endpoints $0$ and $7/33$ for
$\beta/(1-\alpha+\beta)$. In each case $\rho^2$ times the
difference between the left- and right-hand sides of
\eqref{stab-high} is a quartic polynomial in $\rho-1/2$ with
positive coefficients. This proves \eqref{stab-t} by contradiction.
\end{proof}

\begin{proposition}\label{stab-main}
For $n\ge4$, the only stable solution of the relaxed problem is
$u\equiv1$ with no atoms. In particular, every stable solution
of \eqref{EL} is constant.
\end{proposition}

\begin{proof}
Suppose that $r<1$. By Lemma~\ref{four-principal} and
\eqref{stab-rel}, we have $m\le\rho<1/7$ and $M\preceq B/7$.
Thus $B\succeq I-M\succeq I-B/7$, so $B\succeq7I/8$.

Since $M\preceq mI$, the integrals of $|(pB^{-1}M-I/n)\xi|^2$
and $|(pB^{-1}M-I/n)J\xi|^2$ against $u^p$, including the atoms,
are bounded by $m\|pB^{-1}M-I/n\|_{\rm F}^2$. The same holds for
the transpose. Using $\int_*|b\cdot(\xi+\mathrm iJ\xi)|^2u^p\le2m|b|^2$
and Cauchy--Schwarz, we bound the absolute value of the last term
of \eqref{stab-trace} by
\begin{equation}\label{stab-cubic}
 \frac{m|b|}{a(1-\alpha)}\Big[2\sqrt2\Big(1+\frac2{n+1}\Big)
 \Big\|pB^{-1}M-\frac1nI\Big\|_{\rm F}
 +\frac4p\Big\|pB^{-1}M-\frac1nI\Big\|_{\rm F}^2\Big].
\end{equation}
For the quadratic term we also used $|b\cdot(\xi+\mathrm iJ\xi)|\le|b|$.
To estimate $b$, we rewrite \eqref{mass-grad} as
\[
 \Big[(1-\alpha)(M+B)+\Big(\frac{1+n\beta}p-(1-\alpha)\Big)B\Big]
 \frac b{a(1-\alpha)}
 =\frac\beta a\int\xi|\HH u|^2\,d\sigma
 +\frac\alpha a\sum_i\xi^{(i)}u_i^2.
\]
Since $M+B\succeq I$, $B\succeq7I/8$ and the right-hand side has norm at most $1-r$ by \eqref{mass-eq},
\begin{equation}\label{stab-b}
 \frac{|b|}{a(1-\alpha)}
 \le\frac{8p(1-r)}{7(1+n\beta)+p(1-\alpha)}\le\frac{16}7(1-r).
\end{equation}
Furthermore, $M\preceq B/7$ implies $MB^{-1}M\preceq M/7$.
Using $\tr M=1$ and $\tr B=Q$, we find
\begin{equation}\label{stab-frob}
\begin{aligned}
 \frac78\Big\|pB^{-1}M-\frac1nI\Big\|_{\rm F}^2
 &\le\tr\Big[\Big(pMB^{-1}-\frac1nI\Big)B\Big(pB^{-1}M-\frac1nI\Big)\Big]\\
 &=p^2\tr(MB^{-1}M)-\frac pn\le p^2\Big(\frac17-\frac1Q\Big).
\end{aligned}
\end{equation}

To estimate the two trace terms in \eqref{stab-trace}, we first note that
by \eqref{stab-source} and \eqref{stab-ratio},
\[
 \frac{|b|}{a(1-\alpha)}\le\sqrt{\frac{15}{32}}
 <\frac{(2n-6)\beta}{1-\alpha}.
\]
Applying \eqref{stab-pde} to a principal eigenvector of
$\int\xi\xi^{\mathsf T}u^2\,d\sigma$ and using $m<1/7$ gives
\begin{equation}\label{stab-second-moment}
 \frac1a\Big\|\int\xi\xi^{\mathsf T}u^2\,d\sigma\Big\|_{\rm op}
 \le\frac{(1+|b|/a)m+\beta r}{1+(2n+1)\beta}\le\frac17.
\end{equation}
Only the trace-free part of this moment matrix enters the linear
term in \eqref{stab-trace}. We claim that
\begin{equation}\label{stab-spread}
 \Big\|\frac1a\int\xi\xi^{\mathsf T}u^2\,d\sigma-\frac rQ I\Big\|_{\rm F}^2
 \le\frac{1-r}{a\alpha}
 \Big\|\int\xi\xi^{\mathsf T}u^2\,d\sigma\Big\|_{\rm op}.
\end{equation}
Decompose the trace-free matrix on the left into its parts
commuting and anticommuting with $J$. They are orthogonal in the
Frobenius inner product and their quadratic forms have eigenvalues
$4(n+1)$ and $4n$ under $-\Delta_H$, respectively. Thus applying
$(-\Delta_H)^{-1}$ to the corresponding mean-zero quadratic form
reduces the Frobenius norm of its matrix by a factor of at least
$4n$. Since the horizontal gradient of a quadratic form is twice
the horizontal projection of its matrix applied to $\xi$,
integration by parts, Cauchy--Schwarz and \eqref{mass-eq} give
\begin{align*}
 &\Big\|\frac1a\int\xi\xi^{\mathsf T}u^2\,d\sigma-\frac rQ I\Big\|_{\rm F}^2\\
 &\quad=\frac2a\int u\HH u\cdot\HH(-\Delta_H)^{-1}
 \Big[\frac1a\int(\xi\cdot\eta)^2u(\eta)^2\,d\sigma(\eta)-\frac rQ\Big]\,d\sigma(\xi)\\
 &\quad\le\frac1n\Big[\frac{1-r}{a\beta}
 \Big\|\int\xi\xi^{\mathsf T}u^2\,d\sigma\Big\|_{\rm op}\Big]^{\frac12}
 \Big\|\frac1a\int\xi\xi^{\mathsf T}u^2\,d\sigma-\frac rQ I\Big\|_{\rm F},
\end{align*}
which proves \eqref{stab-spread} since $n^2\beta=\alpha$.

By \eqref{stab-second-moment} and \eqref{stab-spread}, the linear and
quadratic terms in \eqref{stab-trace} are bounded above by
\[
 \Big(4+\frac8n\Big)\sqrt{\frac{1-r}{7\alpha}}
 \Big\|pB^{-1}M-\frac1nI\Big\|_{\rm F}\qquad\text{and}\qquad
 \Big(\frac37-r\Big)\Big\|pB^{-1}M-\frac1nI\Big\|_{\rm F}^2,
\]
respectively. To absorb the linear term as $r\to1$, we retain
the contribution of $-4/7$ in $3/7-r=(1-r)-4/7$. Dividing the
sum by $1-r$ and completing the square gives
\begin{align*}
 &\frac{4+\frac8n}{\sqrt{7\alpha(1-r)}}\Big\|pB^{-1}M-\frac1nI\Big\|_{\rm F}
 +\Big(1-\frac4{7(1-r)}\Big)\Big\|pB^{-1}M-\frac1nI\Big\|_{\rm F}^2\\
 &\quad\le\frac{(4+\frac8n)^2}{16\alpha}
 +\Big\|pB^{-1}M-\frac1nI\Big\|_{\rm F}^2.
\end{align*}
Substituting this estimate and \eqref{stab-cubic} into
\eqref{stab-trace} and using \eqref{stab-b} and $m<1/7$, we obtain
\begin{equation}\label{stab-final}
 \frac{p-2}{1-\alpha}\le\frac{(4+\frac8n)^2}{16\alpha}
 +\Big(1+\frac{64}{49p}\Big)\Big\|pB^{-1}M-\frac1nI\Big\|_{\rm F}^2
 +\frac{32\sqrt2}{49}\Big(1+\frac2{n+1}\Big)
 \Big\|pB^{-1}M-\frac1nI\Big\|_{\rm F}.
\end{equation}
By \eqref{stab-frob},
\begin{align*}
 \Big\|pB^{-1}M-\frac1nI\Big\|_{\rm F}^2
 &\le\frac{32}{49}\Big(1+\frac1n\Big)\Big(1-\frac5{2n}\Big),\\
 \Big(1+\frac2{n+1}\Big)\Big\|pB^{-1}M-\frac1nI\Big\|_{\rm F}
 &\le\frac{4\sqrt2}7\Big(1+\frac3n\Big)\Big(1-\frac5{3n}\Big),
\end{align*}
where the second inequality follows from the first since
$(1-5/(2n))/(1+1/n)\le(1-5/(3n))^2$.
On the other hand, $(1-\alpha)^{-1}\ge(n+1)/\log2+1/2$
and $\log2<52/75$ give
\[
 \frac{p-2}{1-\alpha}>\frac{75}{26}\Big(1+\frac1n\Big)+\frac1n.
\]
Using the upper bound for $1/\alpha$ in \eqref{stab-ratio} and
comparing coefficients in powers of $1/n$, we find that the
left-hand side of \eqref{stab-final} exceeds the right-hand side
by more than
\[
 \frac1{20}+\frac1{5n}-\frac6{5n^2}-\frac8{5n^3}
 =\frac{(n-4)(n^2+8n+8)}{20n^3}\ge0.
\]
This contradiction shows that $r=1$. By \eqref{mass-eq},
$u\equiv1$ and there are no atoms.
\end{proof}

\section{Instability in CR dimensions one and two}\label{sec:low}

For $n=1,2$ the equations and constraints of the relaxed problem
alone exclude $0<r<1$. We can thus dispense with the stability
assumption of Section~\ref{sec:stab}. As in the three-dimensional
case of \cite{WYY}, we measure concentration at antipodal points by
\[
 1-\tr(M^2)=\int_*\!\int_*
 \big[1-(\xi\cdot\eta)^2\big]u(\xi)^pu(\eta)^p.
\]
This quantity vanishes precisely when the critical measure consists
of two antipodal point masses, necessarily equal by the barycenter
condition. We combine an angular average of the dual Sobolev
inequality with estimates on spherical harmonics to bound
$1-\tr(M^2)$ from above. We then show that this bound is incompatible
with the moment estimates derived from \eqref{EL}.

\subsection{An angular estimate}\label{src-angular}

We apply the dual Sobolev inequality separately to the positive
and negative parts of $xu^{p-1}$. Before averaging over $e$, we
retain the remainder in the interpolation estimate for $(\pm x)_+$.
Its average accounts for the term linear in $1-\tr(M^2)$ in
Lemma~\ref{src-common}.

For $-1\le t\le1$, set
\[
 G(t)=\frac{\sqrt{1-t^2}+t(\pi-\arccos t)}\pi.
\]
On $\SSS$ we multiply the kernel of $\mathcal P_2^{-1}$ by
$G(\xi\cdot\eta)$ and denote the resulting operator by $\mathcal T$.
We extend $\mathcal T$ by the identity at the atoms and write
$\mathcal T_{jk}$ for its eigenvalue on $\mathcal H_{j,k}$.
Recall from \cite{FL} that the kernel of $\mathcal P_2^{-1}$ is
\begin{equation}\label{kernels}
 \frac\pi{4|1-\xi\cdot\eta+\mathrm i\eta\cdot J\xi|}\quad\text{for }n=1,\qquad
 \frac1{2|1-\xi\cdot\eta+\mathrm i\eta\cdot J\xi|^2}\quad\text{for }n=2.
\end{equation}

\begin{lemma}\label{src-common}
For $n=1,2$, every solution of the relaxed problem satisfies
\[
 \frac1\alpha\langle u^{p-1},\mathcal Tu^{p-1}\rangle
 \le\Big[1-\Big(1-\frac2\pi\Big)(1-\tr(M^2))\Big]^{\frac2Q}
 -(1-\tr(M^2))
 \begin{cases}1/48,&n=1,\\(1-\alpha)/12,&n=2.\end{cases}
\]
\end{lemma}

\begin{proof}
In this proof $\int_{\mathbb R^Q}$ denotes integration in $e$
against the standard Gaussian probability measure. Write
$x=e\cdot\xi$ and $t=\xi\cdot\eta$. Polar coordinates in the plane
spanned by $\xi$ and $\eta$ give
\[
 \int_{\mathbb R^Q}\sum_\pm(\pm e\cdot\xi)_+(\pm e\cdot\eta)_+=G(t),\qquad
 \int_{\mathbb R^Q}(e\cdot\xi^{(i)})^2=1.
\]
By duality, \eqref{relaxed-sobolev} gives
\[
 \big\langle(\pm x)_+u^{p-1},\mathcal P_2^{-1}\big((\pm x)_+u^{p-1}\big)\big\rangle
 \le\Big(\int_*(\pm x)_+^{\frac p{p-1}}u^p\Big)^{\frac{2(p-1)}p}.
\]
Summing over both signs and averaging in $e$, we obtain
\begin{equation}\label{src-average}
 \langle u^{p-1},\mathcal Tu^{p-1}\rangle\le\int_{\mathbb R^Q}\sum_\pm
 \Big(\int_*(\pm x)_+^{\frac p{p-1}}u^p\Big)^{\frac{2(p-1)}p}.
\end{equation}
We first retain the remainder for each fixed $e\ne0$. We claim that
\begin{equation}\label{src-common-scalar}
\begin{aligned}
 &\frac1\alpha\sum_\pm
 \Big(\int_*(\pm x)_+^{\frac p{p-1}}u^p\Big)^{\frac{2(p-1)}p}
 \le\Big(\int_*|x|u^p\Big)^{\frac4Q}(e^{\mathsf T}Me)^{\frac2p}\\
 &\quad-\frac{e^{\mathsf T}Me\int_*|x|u^p-(\int_*|x|^{\frac32}u^p)^2}
 {(e^{\mathsf T}Me)^{\frac12}}
 \begin{cases}1/2,&n=1,\\2(1-\alpha),&n=2.\end{cases}
\end{aligned}
\end{equation}
The barycenter condition gives $2\int_*(\pm x)_+u^p=\int_*|x|u^p$.
For $n=1$, interpolating between $L^1$ and $L^{3/2}$ with respect
to the critical measure gives
\[
 \sum_\pm\Big(\int_*(\pm x)_+^{\frac43}u^4\Big)^{\frac32}
 \le\sum_\pm\Big(\int_*(\pm x)_+u^4\Big)^{\frac12}
 \int_*(\pm x)_+^{\frac32}u^4
 =\alpha\Big(\int_*|x|u^4\Big)^{\frac12}\int_*|x|^{\frac32}u^4.
\]
By the concavity of the square root,
\[
 \int_*|x|^{\frac32}u^4\le\Big(e^{\mathsf T}Me\int_*|x|u^4\Big)^{\frac12}
 -\frac{e^{\mathsf T}Me\int_*|x|u^4-(\int_*|x|^{\frac32}u^4)^2}
 {2(e^{\mathsf T}Me\int_*|x|u^4)^{\frac12}},
\]
and \eqref{src-common-scalar} follows.

For $n=2$, Cauchy--Schwarz gives
\[
 \sum_\pm\Big(\int_*(\pm x)_+^{\frac32}u^3\Big)^2
 \le\sum_\pm\int_*(\pm x)_+u^3\int_*(\pm x)_+^2u^3
 =\frac12e^{\mathsf T}Me\int_*|x|u^3.
\]
Since $(e^{\mathsf T}Me\int_*|x|u^3)^{\frac13}\le(e^{\mathsf T}Me)^{\frac12}$,
it suffices to prove
\begin{equation}\label{src-two}
 \frac{\sum_\pm(\int_*(\pm x)_+^{\frac32}u^3)^{\frac43}}
 {\alpha(e^{\mathsf T}Me\int_*|x|u^3)^{\frac23}}
 \le2\alpha-1+2(1-\alpha)
 \frac{(\int_*|x|^{\frac32}u^3)^2}{e^{\mathsf T}Me\int_*|x|u^3}.
\end{equation}
Regard \eqref{src-two} as an inequality in the two numbers
$(\int_*(\pm x)_+^{3/2}u^3)^2$ with the denominators fixed.
It suffices to consider the largest sum allowed by Cauchy--Schwarz.
Indeed, at the largest sum the left-hand side is at least
$2^{-2/3}/\alpha=\alpha$. Multiplying both numbers by a common
factor in $(0,1]$ scales the left-hand side by the $2/3$ power of
this factor. Its derivative with respect to the factor is therefore
at least $2\alpha/3$, while the right-hand side is affine with
slope at most $2(1-\alpha)<2\alpha/3$.
For the largest sum we may write
\[
 \Big(\int_*(\pm x)_+^{\frac32}u^3\Big)^2
 =\frac{1\pm s}4e^{\mathsf T}Me\int_*|x|u^3,\qquad|s|\le1,
\]
and \eqref{src-two} reduces to
\begin{equation}\label{src-powers}
 \frac12\sum_\pm(1\pm s)^{\frac23}\le\alpha+(1-\alpha)(1-s^2)^{\frac12}.
\end{equation}
In \eqref{src-powers} the coefficient of $s^{2k}$, $k\ge1$, on
the right minus that on the left is
\[
 -\binom{2/3}{2k}-(1-\alpha)(-1)^{k+1}\binom{1/2}k.
\]
The ratio of $-\binom{2/3}{2k}$ to $(-1)^{k+1}\binom{1/2}k$ is
$2/9>1-\alpha$ at $k=1$. Passing from $k$ to $k+1$ multiplies it
by $(2k-2/3)(2k+1/3)/(4k^2-1)$, which exceeds one for $k=1$ and
is less than one for $k\ge2$. Thus the coefficients change sign
at most once, from positive to negative. Their sum is zero by
equality at $s=1$, so the difference is nonnegative for $|s|\le1$.
This proves \eqref{src-common-scalar}.

We now average the two terms on the right of \eqref{src-common-scalar}
separately. Since
$\int_{\mathbb R^Q}e^{\mathsf T}Me=\tr M=1$, H\"older's inequality gives
\begin{equation}\label{src-holder}
 \int_{\mathbb R^Q}\Big(\int_*|x|u^p\Big)^{\frac4Q}(e^{\mathsf T}Me)^{\frac2p}
 \le\Big[\int_{\mathbb R^Q}\Big(\int_*|x|u^p\Big)^2\Big]^{\frac2Q}
 \le\Big[1-\Big(1-\frac2\pi\Big)(1-\tr(M^2))\Big]^{\frac2Q}.
\end{equation}
For the second inequality we used
\[
 \int_{\mathbb R^Q}|e\cdot\xi||e\cdot\eta|
 =\frac2\pi\big(\sqrt{1-t^2}+t\arcsin t\big)
 \le\frac2\pi+\Big(1-\frac2\pi\Big)t^2,
\]
and the fact that the average of $t^2$ with respect to the critical
measure in both variables is $\tr(M^2)$. The power series of the
middle expression in $t^2$ has nonnegative coefficients, so this
function is convex and lies below the chord joining its endpoint values.

The numerator of the remainder in \eqref{src-common-scalar} is
the integral of
\begin{equation}\label{src-weight}
 \frac12|e\cdot\xi||e\cdot\eta|
 \big(|e\cdot\xi|^{\frac12}-|e\cdot\eta|^{\frac12}\big)^2
\end{equation}
against the critical measure in both variables. To recover
$1-\tr(M^2)$ after integration, we show that
\begin{equation}\label{src-lower}
 \int_{\mathbb R^Q}\frac{|e\cdot\xi||e\cdot\eta|}{2(e^{\mathsf T}Me)^{\frac12}}
 \big(|e\cdot\xi|^{\frac12}-|e\cdot\eta|^{\frac12}\big)^2
 \ge\frac1{24}(1-t^2).
\end{equation}
We may assume $|t|<1$. Conditioning on $e\cdot\xi$ or $e\cdot\eta$
gives the Gaussian average of \eqref{src-weight} as
\begin{equation}\label{eq:gaussian-remainder}
 \sqrt{\frac2\pi}(1+t^2)
 -\int_{\mathbb R^Q}|e\cdot\xi|^{\frac32}|e\cdot\eta|^{\frac32}.
\end{equation}
Expanding $|x|^{3/2}$ in Hermite polynomials, we see that the
integral in \eqref{eq:gaussian-remainder} has a power series in
$t^2$ with nonnegative coefficients. The coefficient of $t^2$ is
$9/8$ times the constant term, which satisfies
\[
 \frac9{10}\sqrt{\frac2\pi}<\Big(\int_{\mathbb R^Q}|x|^{\frac32}\Big)^2
 =\frac{2\sqrt2}\pi\Gamma\Big(\frac54\Big)^2<\frac{89}{96}\sqrt{\frac2\pi}.
\]
Thus all nonconstant coefficients in \eqref{eq:gaussian-remainder}
are nonpositive. The expression is decreasing and concave in $t^2$
and vanishes at $t^2=1$. Dividing by $1-t^2$ therefore gives a
series with nonnegative coefficients. Its constant term is at least
$(7/96)\sqrt{2/\pi}$ and the coefficient of $t^2$ is at least $2/5$
of the constant term. Now \eqref{src-weight} is homogeneous of
degree three in the projection of $e$ onto the plane spanned by
$\xi$ and $\eta$. The third moment of the length of this projection
is $3\sqrt{\pi/2}$, so the average of \eqref{src-weight} over the
unit circle in this plane is at least
\begin{equation}\label{src-common-angular}
 \frac7{144\pi}\Big(1+\frac25t^2\Big)(1-t^2).
\end{equation}

To account for the denominator in \eqref{src-lower}, we also need
the second moments on this circle with weight \eqref{src-weight}.
The coordinates of the projection along the two bisectors are
\[
 \frac{e\cdot(\xi+\eta)}{\sqrt{2(1+t)}}\qquad\text{and}\qquad
 \frac{e\cdot(\xi-\eta)}{\sqrt{2(1-t)}}.
\]
Weight the Gaussian measure by \eqref{src-weight} and normalize it
to have mass one. By symmetry the product of the two coordinates
has mean zero, and by homogeneity the sum of their squares has mean
$5$. With these coordinates fixed, the derivative of
\eqref{src-weight} in $t$ is almost everywhere the Euler derivative
in the first coordinate divided by $2(1+t)$ minus that in the
second divided by $2(1-t)$. Integrating by parts in each coordinate
gives the difference of their second moments as
\[
 3t+2(1-t^2)\frac d{dt}\log\Big[\sqrt{\frac2\pi}(1+t^2)
 -\int_{\mathbb R^Q}|e\cdot\xi|^{\frac32}|e\cdot\eta|^{\frac32}\Big].
\]
By concavity and monotonicity, the logarithmic derivative of
\eqref{eq:gaussian-remainder} with respect to $t^2$ lies between
$-1/(1-t^2)$ and $0$. Thus the two moments differ by at most
$3|t|$. Dividing by their sum $5$, we find that the second moment
matrix on the unit circle with density proportional to
\eqref{src-weight} is bounded above by $(1/2+3|t|/10)I$.

We now divide the weight \eqref{src-weight} by the length of
the projection. This leaves the angular distribution unchanged.
Since the Gaussian second moment of the length is $2$, the new
measure has mass twice the circular average of \eqref{src-weight}.
After normalization the reciprocal of the squared length has mean
$1/2$. Conditional on the projection, the mean of $e^{\mathsf T}Me$
is the quadratic form evaluated at the projection plus the trace
of $M$ on the orthogonal complement. Thus the mean of the ratio
of $e^{\mathsf T}Me$ to the squared length is at most
$(1/2+3|t|/10)$ times the trace on the plane plus $1/2$ times the
trace on its complement. Since $\tr M=1$, this is at most
$1/2+3|t|/10$. Jensen's inequality for the power $-1/2$ and
\eqref{src-common-angular} now bound the left-hand side of
\eqref{src-lower} from below by
\[
 \frac{7(1+\frac25t^2)(1-t^2)}{72\pi(\frac12+\frac3{10}|t|)^{\frac12}}
 \ge\frac1{24}(1-t^2).
\]
Integrating \eqref{src-lower} in both variables against the critical
measure gives the lower bound $(1-\tr(M^2))/24$ for the Gaussian
average of the quotient in \eqref{src-common-scalar}. Together with
\eqref{src-average} and \eqref{src-holder}, this proves the lemma.
\end{proof}

\subsection{The case \texorpdfstring{$n=1$}{n = 1}}\label{cr3:main}

Here $p=Q=4$, $\alpha=\beta=1/\sqrt2$ and $\mathcal P_2=I-\Delta_H$ on
$\SSS$. Thus \eqref{relaxed-sobolev} reads
$(\int_*f^4)^{\frac12}\le\langle f,\mathcal P_2f\rangle$.
For $|e|=1$, the horizontal gradients of $x=e\cdot\xi$ and
$y=e\cdot J\xi$ are orthogonal and have squared length $1-x^2-y^2$.
Also, $-\Delta_Hx=2x$.

\begin{theorem}\label{cr3:rigid}
Let $n=1$, $a\le1$ and $b\in\mathbb R^Q$. Suppose $u>0$ is smooth
on $\SSS$ and solves the equation \eqref{EL}. If the
constraints in \eqref{relaxed-energy} hold with finitely many atoms
(possibly none) of masses $u_i^p>0$ satisfying \eqref{atom}, then $u\equiv1$,
$a=1$, $b=0$ and there are no atoms.
\end{theorem}

Suppose that $0<r<1$. Lemma~\ref{cr3:mean} bounds the mean of $u$
and gives $r<\alpha$. We then use Lemma~\ref{cr3:dual} to bound
$\langle u^3,\mathcal Tu^3\rangle$ from below. By
Lemma~\ref{src-common} this gives an upper bound for $1-\tr(M^2)$.
For the reverse bound we estimate $1-m$ and the sum of the two
smallest eigenvalues of $M$.

\begin{lemma}\label{cr3:mean}
Let $n=1$, $0<r<1$ and $Me=me$ with $|e|=1$. Then
\begin{equation}\label{cr3:hemisphere}
 \sqrt{\frac{1+m}2}\le\frac\alpha a\sqrt{1+m}\le1-\Big(1-\frac{5\alpha}4\Big)r
 -\frac\alpha{4a}\int\frac{y^2u^2}{1-x^2}\,d\sigma.
\end{equation}
Moreover, $r<\alpha$ and
\begin{equation}\label{cr3:contact}
 \frac1{\sqrt a}\int u\,d\sigma\le\frac12\sqrt{2r(1+r)},\qquad
 \frac1{\sqrt a}\int u\,d\sigma+\sqrt a\int u^3\,d\sigma\le\sqrt{2r(1+r)}.
\end{equation}
\end{lemma}

\begin{proof}
Apply \eqref{relaxed-sobolev} to $u\sqrt{(1\pm x)/2}$ and add the
two inequalities. Since $\int_*(1\pm x)^2u^4=1+m$ and
\[
 \Big|\HH\sqrt{\frac{1+x}2}\Big|^2+\Big|\HH\sqrt{\frac{1-x}2}\Big|^2
 =\frac{1-x^2-y^2}{4(1-x^2)}
\]
almost everywhere, \eqref{loc} and $a\le1$ give \eqref{cr3:hemisphere}.

To prove \eqref{cr3:contact}, we use a square whose leading term
$u^4$ has prescribed mass and zero first moment. Consider the
nonnegative measure given by
\[
 \frac r{2\sqrt{2r(1+r)}}\Big(u^2-\sqrt{2a+\frac{2a}r}u+a\Big)^2\,d\sigma
 \qquad\text{and}\qquad\frac{ru_i^4}{2\sqrt{2r(1+r)}}
\]
on $\SSS$ and at $\xi^{(i)}$, respectively. Testing \eqref{EL}
against $1$ and $\xi$ gives
\[
 \int u\,d\sigma=\int(a+b\cdot\xi)u^3\,d\sigma,\qquad
 (1+2\alpha)\int\xi u\,d\sigma=\int\xi(a+b\cdot\xi)u^3\,d\sigma.
\]
Since $\int_*\xi u^4=\int\xi\,d\sigma=0$, only the cubic, quadratic
and linear terms contribute to the first moment. By \eqref{KW},
\begin{equation}\label{cr3:vector}
\begin{aligned}
 \frac{1+2\alpha+a^2}{\sqrt a}\int\xi u\,d\sigma
 ={}&\Big[\frac1{\sqrt a}\int\xi\xi^{\mathsf T}u^3\,d\sigma
 -\frac{a(1+2r)}{4(1-\alpha)\sqrt{2r(1+r)}}B\Big]b\\
 &-\int\xi\Big[\frac{a(1+2r)u^2}{\sqrt{2r(1+r)}}-\sqrt a(au+u^3)\Big]\,d\sigma,
\end{aligned}
\end{equation}
where the last integral is the first moment of the measure. Taking
the inner product with $b$ and computing the total mass yields
\begin{equation}\label{cr3:mass}
\begin{aligned}
 &(1+a^2)\Big(\frac12\sqrt{2r(1+r)}-\frac1{\sqrt a}\int u\,d\sigma\Big)
 =\frac{(1-a^2)r(1+2r)}{2\sqrt{2r(1+r)}}\\
 &\quad+\frac r{2\sqrt{2r(1+r)}}\int
 \Big(1+\frac{(1+2\alpha)b\cdot\xi}{a(1+2\alpha+a^2)}\Big)
 \Big(u^2-\sqrt{2a+\frac{2a}r}u+a\Big)^2\,d\sigma\\
 &\quad+\frac r{2\sqrt{2r(1+r)}}\sum_i
 \Big(1+\frac{(1+2\alpha)b\cdot\xi^{(i)}}{a(1+2\alpha+a^2)}\Big)u_i^4\\
 &\quad+\frac1{1+2\alpha+a^2}\Big[
 \frac{(1+2\alpha)(1+2r)}{4(1-\alpha)\sqrt{2r(1+r)}}b^{\mathsf T}Bb
 +\sqrt a\int(b\cdot\xi)^2u^3\,d\sigma\Big].
\end{aligned}
\end{equation}
By Lemma~\ref{identities}, $|b|\le a(1-r)<a$. Hence each term on
the right is nonnegative, proving the first bound in \eqref{cr3:contact}.
Nonnegativity of the total mass also gives
\begin{align*}
 \frac1{\sqrt a}\int u\,d\sigma+\sqrt a\int u^3\,d\sigma
 &\le\frac r{2\sqrt{2r(1+r)}}+\frac1{\sqrt a}\int u\,d\sigma
 +a^2\Big(\frac{r(3+4r)}{2\sqrt{2r(1+r)}}
 -\frac1{\sqrt a}\int u\,d\sigma\Big)\\
 &\le\sqrt{2r(1+r)},
\end{align*}
where the last bracket is nonnegative by the first bound in
\eqref{cr3:contact} and we used $a\le1$.

To exclude $r\ge\alpha$, we use the remainder in \eqref{cr3:mass}
to control the projection of $u$ onto the linear harmonics.
Suppose $r\ge\alpha$. Then $a[1-(1-\alpha)r]\ge\alpha$,
\eqref{cr3:hemisphere} and H\"older's inequality
$\int u\,d\sigma\ge(ar)^{\frac32}$ give
\[
 a^2>\frac34,\qquad m<\frac7{10},\qquad
 \frac12\sqrt{2r(1+r)}+\frac1{\sqrt a}\int u\,d\sigma>\frac54.
\]
Moreover,
\[
 \frac32\le\frac{1+2r}{\sqrt{2r(1+r)}}<\frac85,\qquad
 \frac r{2\sqrt{2r(1+r)}}\le\frac14,\qquad(1-m)I\preceq B\preceq(1+m)I.
\]
By H\"older's inequality,
\[
 0\preceq\sqrt a\int\xi\xi^{\mathsf T}u^3\,d\sigma
 \preceq4^{-\frac14}m^{\frac34}I
 \preceq\frac{a^2(1+2r)}{2(1-\alpha)\sqrt{2r(1+r)}}B.
\]
Conjugating the matrix in \eqref{cr3:vector} by $B^{-\frac12}$ now gives
\[
 \Big|\Big[\frac1{\sqrt a}\int\xi\xi^{\mathsf T}u^3\,d\sigma
 -\frac{a(1+2r)}{4(1-\alpha)\sqrt{2r(1+r)}}B\Big]b\Big|^2
 \le\frac{a^2(1+2r)^2(1+m)}{32r(1+r)(1-\alpha)^2}b^{\mathsf T}Bb.
\]
Since $1+2r<2\sqrt{2r(1+r)}$, we have
$(u^2-\sqrt{2a+2a/r}u+a)^2\le u^4+a^2$. By Cauchy--Schwarz,
the squared norm of the first moment is at most the total mass
times the first of the two quantities
\[
 \frac r{2\sqrt{2r(1+r)}}\Big(\frac14+m\Big),\qquad
 1-\frac{(1+2\alpha)(1-r)}{1+2\alpha+a^2},
\]
while the second bounds the weight in \eqref{cr3:mass} from below.
We apply Cauchy--Schwarz to the two terms on the right of
\eqref{cr3:vector}, using the coefficient of $b^{\mathsf T}Bb$ in
\eqref{cr3:mass} and this lower bound as weights. The resulting
coefficients are increasing and decreasing in $a^2\in[3/4,1]$,
respectively. Evaluating each at the corresponding endpoint
and using $2\alpha^2=1$ and $r\ge\alpha$, we obtain
\begin{align*}
 \frac1a\Big|\int\xi u\,d\sigma\Big|^2
 &\le\Big[\frac{4(1+m)}{5(1+2\alpha)}
 +\frac{7(\frac14+m)}{(7+8\alpha)(7+4\alpha)}\Big]
 \Big(\frac12\sqrt{2r(1+r)}-\frac1{\sqrt a}\int u\,d\sigma\Big)\\
 &\le\frac58\Big(\frac12\sqrt{2r(1+r)}-\frac1{\sqrt a}\int u\,d\sigma\Big)
 \le\frac12\Big[\frac{r(1+r)}2-\frac1a\Big(\int u\,d\sigma\Big)^2\Big].
\end{align*}
Equality in the first bound of \eqref{cr3:contact} would force the
right-hand side of \eqref{cr3:mass} to vanish. There would be no atoms
and $u^2-\sqrt{2a+2a/r}u+a=0$ on $\SSS$, so $u$ would be constant
by continuity, contrary to $r<1$. Since
$\frac12\sqrt{2r(1+r)}+\frac1{\sqrt a}\int u\,d\sigma>5/4$,
the last inequality above is strict.
The first two positive eigenvalues of $-\Delta_H$ are $2$ and $4$,
and the squared norm of the projection of $u$ onto
$\mathcal H_{1,0}\oplus\mathcal H_{0,1}$ is $4|\int\xi u\,d\sigma|^2$.
Hence \eqref{mass-eq} gives
\[
 \frac{1-r}\alpha\ge4\Big[r-\frac1a\Big(\int u\,d\sigma\Big)^2\Big]
 -\frac8a\Big|\int\xi u\,d\sigma\Big|^2>4r-2r(1+r)=2r(1-r).
\]
Thus $r<1/(2\alpha)=\alpha$, a contradiction.
\end{proof}

We compare $\mathcal T$ with $\alpha H^{-1}$ for two choices of $H$.
For small $r$ we keep the coefficient $\alpha$ of the horizontal
gradient term in $\langle f,Hf\rangle$. For larger $r$ a slight
increase in this coefficient allows us to reduce $H_{00}$. On
$\mathcal H_{j,k}$ let $H$ have eigenvalues
\begin{equation}\label{cr3:H1}
 H_{00}=\frac32,\qquad
 H_{jk}=\frac9{10}+\alpha\lambda_{jk}\quad(j+k\ge1)
\end{equation}
for $0<r\le1/4$, and
\begin{equation}\label{cr3:H2}
 H_{00}=\frac\alpha{\frac16+\frac6{5\pi}},\qquad
 H_{jk}=\alpha+\frac{20\alpha}{19}\lambda_{jk}\quad(j+k\ge1)
\end{equation}
for $1/4\le r<\alpha$. At the atoms $H$ acts by multiplication by
$\alpha$ and $20\alpha/19$, respectively. Either choice applies at $r=1/4$.

\begin{lemma}\label{cr3:dual}
For either choice of $H$ and every nonnegative $f$,
\[
 \langle f,\mathcal Tf\rangle\ge\alpha\langle f,H^{-1}f\rangle.
\]
\end{lemma}

\begin{proof}
At the atoms $\mathcal T$ acts as the identity and the multiplier
of $H$ is at least $\alpha$, so the inequality holds there.
On $\SSS$ fix the second kernel variable at $e$. By \eqref{kernels},
the kernel of $\mathcal T$ is $\pi G(x)/(4|1-x+\mathrm iy|)$.

For \eqref{cr3:H2} we compare the eigenvalues directly. The
variable $x-\mathrm iy$ is uniformly distributed on the unit disk.
For $j\ge k$ the zonal function in $\mathcal H_{j,k}$ is the disk polynomial
\[
 (x-\mathrm iy)^{j-k}P_k^{(0,j-k)}(2x^2+2y^2-1).
\]
Multiplication by $x-\mathrm iy$ gives the sum of the disk
polynomials of bidegrees $(j+1,k)$ and $(j,k-1)$ with coefficients
$(j+1)/(j+k+1)$ and $k/(j+k+1)$, respectively. Averaging this
recurrence with its conjugate, we see that multiplying a zonal
kernel by $x$ replaces its eigenvalue on $\mathcal H_{j,k}$ by
the average of the eigenvalues on $\mathcal H_{j+1,k}$,
$\mathcal H_{j,k+1}$, $\mathcal H_{j-1,k}$ and $\mathcal H_{j,k-1}$
with weights
\begin{equation}\label{cr3:average}
 \frac{j+1}{2(j+k+1)},\qquad\frac{k+1}{2(j+k+1)},\qquad\frac j{2(j+k+1)},\qquad
 \frac k{2(j+k+1)}.
\end{equation}
The eigenvalues of $\mathcal P_2^{-1}$ are
$(1+\lambda_{jk})^{-1}=[(2j+1)(2k+1)]^{-1}$. The weighted average
\eqref{cr3:average} of their reciprocals is $3+\lambda_{jk}$.
Thus, by iteration and Jensen's inequality, multiplying the kernel of
$\mathcal P_2^{-1}$ by $x^h$ gives eigenvalues at least
$(1+\lambda_{jk}+2h)^{-1}$. Since the coefficients of
\[
 G(x)=\frac1\pi+\frac x2+\frac1\pi\sum_{i\ge1}
 \binom{2i-2}{i-1}\frac{x^{2i}}{4^{i-1}(2i-1)2i}
\]
are nonnegative and the series converges uniformly on $[-1,1]$,
each partial sum yields a lower bound for $\mathcal T_{jk}$.
The recurrences for $x\pm\mathrm iy$ also show that the kernels
\[
 \frac{\pi(1-x)}{4|1-x+\mathrm iy|},\qquad
 \frac{\pi(1-x)^2}{4|1-x+\mathrm iy|},\qquad
 \frac\pi4|1-x+\mathrm iy|
\]
have eigenvalues
\begin{equation}\label{cr3:shifts}
\begin{aligned}
 &-\frac{2(1-\frac4{1+\lambda_{jk}})}{(2j-1)(2j+3)(2k-1)(2k+3)},\\
  &\frac2{1+\lambda_{jk}}\Big[\frac3{(2j-1)(2k+3)(2j-3)(2k+5)}
 +\frac3{(2k-1)(2j+3)(2k-3)(2j+5)}\\
 &\phantom{\frac2{1+\lambda_{jk}}\Big[}
 +\frac2{(2j-1)(2j+3)(2k-1)(2k+3)}\Big],\\
 &\frac8{(1+\lambda_{jk})(2j-1)(2j+3)(2k-1)(2k+3)},
\end{aligned}
\end{equation}
respectively.

For $j,k\ge1$ the first eigenvalue in \eqref{cr3:shifts} is at most
$-2/(1+\lambda_{jk})^2$. Thus multiplying the kernel of
$\mathcal P_2^{-1}$ by $x$ and $x^2$ gives eigenvalues at least
\[
 \frac1{1+\lambda_{jk}}+\frac2{(1+\lambda_{jk})^2}\qquad\text{and}\qquad
 \frac1{5+\lambda_{jk}}\ge
 \frac1{1+\lambda_{jk}}-\frac4{(1+\lambda_{jk})^2},
\]
respectively. Retaining the terms of $G$ through $i=1$ gives
\[
 \mathcal T_{jk}\ge\frac{\frac12+\frac3{2\pi}}{1+\lambda_{jk}}
 +\frac{1-\frac2\pi}{(1+\lambda_{jk})^2}
 \ge\frac1{1+\frac{20}{19}\lambda_{jk}},
\]
since $1+\lambda_{jk}\ge9$. For $k=0$ and $j\ge2$, the first two
eigenvalues in \eqref{cr3:shifts} are
\[
 \frac{2(2j-3)}{3(2j+1)(2j-1)(2j+3)},\qquad
 \frac{32(2j^2-7j+15)}{15(2j+1)(2j-1)(2j+3)(2j-3)(2j+5)}>0.
\]
We use $x^2=1-2(1-x)+(1-x)^2$ and retain the terms of $G$ through
$i=3$. Applying Jensen's inequality to $x^4$ and $x^6$ gives, for $j\ge5$,
\[
 (2j+1)\mathcal T_{j0}
 \ge\frac12+\frac3{2\pi}
 -\Big(\frac13+\frac2{3\pi}\Big)\frac{2j-3}{(2j-1)(2j+3)}
 +\frac{2j+1}{24\pi(2j+9)}+\frac{2j+1}{80\pi(2j+13)}
 \ge\frac{2j+1}{1+\frac{20}{19}\lambda_{j0}}.
\]
In the last inequality the left-hand side increases with $j$ and
the right-hand side decreases, so it suffices to take $j=5$.
For $0\le j\le4$, applying \eqref{cr3:average} to the same partial sum
gives $\mathcal T_{00}>1/6+6/(5\pi)$ and
$\mathcal T_{j0}>(1+20\lambda_{j0}/19)^{-1}$ for $1\le j\le4$.
By symmetry this proves the assertion for \eqref{cr3:H2} for all $f$.

For \eqref{cr3:H1} we use $f\ge0$ to compare the kernels pointwise.
As a function of $x^2$, $G(x)-x/2$ is convex. Its tangent at $x^2=1$
gives $G(x)\ge(1+x)^2/4$. For $x\ne1$, $0\le1-x\le|1-x+\mathrm iy|\le2$, so
\begin{align*}
 &-\frac{1-x}{|1-x+\mathrm iy|}+\frac{(1-x)^2}{4|1-x+\mathrm iy|}
 +1-\frac{|1-x+\mathrm iy|}4\\
 &\quad=\frac{y^2}{|1-x+\mathrm iy|^2}
 \Big(\frac{|1-x+\mathrm iy|}{|1-x+\mathrm iy|+1-x}
 -\frac{|1-x+\mathrm iy|}4\Big)
 \ge\frac{y^2}{3|1-x+\mathrm iy|^2}\Big(1-\frac{|1-x+\mathrm iy|}2\Big).
\end{align*}
Using $y^2=|1-x+\mathrm iy|^2-(1-x)^2$, we obtain
\begin{equation}\label{new-kernel}
 \frac{\pi G(x)}{4|1-x+\mathrm iy|}\ge
 \frac\pi{4|1-x+\mathrm iy|}-\frac\pi4+\frac\pi{48}|1-x+\mathrm iy|
 +\frac{\pi y^2}{12|1-x+\mathrm iy|^2}
 +\frac{\pi(1-x)^2}{24|1-x+\mathrm iy|}.
\end{equation}
To compute the eigenvalues of the kernel on the right, we expand
\[
 \frac{y^2}{|1-x+\mathrm iy|^2}=\frac12-\frac14\Big(
 \frac{1-x+\mathrm iy}{1-x-\mathrm iy}
 +\frac{1-x-\mathrm iy}{1-x+\mathrm iy}\Big).
\]
At fixed $x^2+y^2$, the Fourier coefficients in the argument of $x+\mathrm iy$ are
\[
 \frac12(x^2+y^2),\qquad\frac14(x^2+y^2)^{\frac32},\qquad
 -\frac14(1-x^2-y^2)(x^2+y^2)^{\frac h2}
\]
at frequencies $0$, $1$ and $h\ge2$, respectively. Integrating
against the disk polynomials and using \eqref{cr3:shifts}, we find
that for $j\ge k$ the eigenvalue of the kernel on the right of
\eqref{new-kernel} is
\[
 \frac1{1+\lambda_{jk}}\Big[1+\frac2{3(2j-1)(2j+3)(2k-1)(2k+3)}\Big]+
 \begin{cases}
 \pi/48-\pi/4,&j=k=0,\\
 \pi/144,&j=1,\\
 (-1)^{k+1}\pi/[48(j+1)(j+2)],&j\ge2,\ k\le1,\\
 0,&k\ge2
 \end{cases}
\]
plus one sixth of the second eigenvalue in \eqref{cr3:shifts}.
For $j,k\ge2$ all terms are nonnegative and the sum is at least
$(1+\lambda_{jk})^{-1}$. For $j\ge2$ and $k=0$, the second
eigenvalue in \eqref{cr3:shifts} is positive, so the sum is at least
\[
 \frac1{2j+1}-\frac2{9(2j+1)(2j-1)(2j+3)}-\frac\pi{48(j+1)(j+2)}
 \ge\frac1{1+\lambda_{j0}+\frac4{15}}.
\]
For $j\ge2$ and $k=1$ we have $1+\lambda_{j1}=3(2j+1)$, and the eigenvalue
exceeds $(1+\lambda_{j1})^{-1}$ by at least
\[
 \frac\pi{48(j+1)(j+2)}
 -\frac{8(2j-4)(22j-15)}{315(2j+1)(2j-1)(2j+3)(2j-3)(2j+5)}>0.
\]
For $(j,k)=(0,0),(1,0),(1,1)$ the eigenvalues are
\[
 \frac{2576-495\pi}{2160}>\frac{2\alpha}3,\qquad
 \frac{4304+105\pi}{15120}>\frac1{3+\frac4{15}},\qquad
 \frac{8368+525\pi}{75600}>\frac19.
\]
Since $4/15<9/(10\alpha)-1$, every eigenvalue is at least
$\alpha/H_{jk}$ with $H$ as in \eqref{cr3:H1}. Integrating
\eqref{new-kernel} against $f(\xi)f(\eta)\ge0$ concludes the proof.
\end{proof}

For $0<r<\alpha$ we choose $H$ as in \eqref{cr3:H1} or
\eqref{cr3:H2}. Applying Lemma~\ref{cr3:dual} to $u^3$, using
Lemma~\ref{src-common} and completing the square, we obtain,
for every real $f$ of finite energy,
\begin{equation}\label{cr3:dualinverse}
 a\Big[\sqrt{1-\Big(1-\frac2\pi\Big)(1-\tr(M^2))}
 -\frac1{48}(1-\tr(M^2))\Big]
 \ge a\langle u^3,H^{-1}u^3\rangle
 \ge2\langle u^3,f\rangle-\frac1a\langle f,Hf\rangle.
\end{equation}
By \eqref{cr3:H1} and \eqref{cr3:H2},
\begin{equation}\label{cr3:form1}
 \langle f,Hf\rangle=\alpha\langle f,\mathcal P_2f\rangle
 +\Big(\frac9{10}-\alpha\Big)\int f^2\,d\sigma
 +\Big(H_{00}-\frac9{10}\Big)\Big(\int f\,d\sigma\Big)^2
\end{equation}
for $0<r\le1/4$, and
\begin{equation}\label{cr3:form2}
 \langle f,Hf\rangle=\frac{20\alpha}{19}\langle f,\mathcal P_2f\rangle
 -\frac\alpha{19}\int f^2\,d\sigma
 +(H_{00}-\alpha)\Big(\int f\,d\sigma\Big)^2
\end{equation}
for $1/4\le r<\alpha$. We first take $f=u$ in \eqref{cr3:dualinverse}
to bound the mean of $u$ from below. This allows us to retain the
last term in \eqref{cr3:hemisphere} and improve the bound on $m$.

\begin{lemma}\label{cr3:first}
Let $n=1$ and $0<r<1$. Then
\begin{equation}\label{cr3:mfirst}
 \frac{1-m}r>\frac{49}{100}\quad\text{for }0<r\le\frac14,\qquad
 \frac{1-m}r>\frac{12}{25}\quad\text{for }\frac14\le r<\alpha.
\end{equation}
\end{lemma}

\begin{proof}
Since $\langle u^3,u\rangle=1$,
$\alpha\langle u,\mathcal P_2u\rangle=a[1-(1-\alpha)r]$ and $a\le1$,
\eqref{cr3:dualinverse} with $f=u$ gives
\begin{equation}\label{cr3:zbound}
\begin{aligned}
 &1-\sqrt{1-\Big(1-\frac2\pi\Big)(1-\tr(M^2))}+\frac1{48}(1-\tr(M^2))\\
 &\quad\le
 \begin{cases}
 -\frac r{10}+\frac1a\big(H_{00}-\frac9{10}\big)
 \big(\int u\,d\sigma\big)^2,&0<r\le\frac14,\\[3pt]
 (\alpha-1)r+\frac{1-r}{19}+\frac1a(H_{00}-\alpha)
 \big(\int u\,d\sigma\big)^2,&\frac14\le r<\alpha.
 \end{cases}
\end{aligned}
\end{equation}
By \eqref{cr3:hemisphere} and $r<\alpha$, $m\le1-4r/9$. Thus
the eigenvalues of $M$ are majorized by $(1-4r/9,4r/9,0,0)$.
Since $(1-2/\pi)/2+1/48>1/5$, the left-hand side of
\eqref{cr3:zbound} is at least
\[
 \frac15\big(1-\tr(M^2)\big)\ge\frac25\cdot\frac{4r}9\Big(1-\frac{4r}9\Big)
 =\frac{8r}{45}\Big(1-\frac{4r}9\Big).
\]
As $H_{00}-9/10$ and $H_{00}-\alpha$ are at most $3/5$ in the respective ranges, we obtain
\begin{align*}
 \frac1{ar}\Big(\int u\,d\sigma\Big)^2
 &\ge\frac53\Big[\frac8{45}\Big(1-\frac{4r}9\Big)+\frac1{10}\Big]>\frac37
 &&\text{for }0<r\le\frac14,\\
 \frac1{ar}\Big(\int u\,d\sigma\Big)^2
 &\ge\frac53\Big[\frac8{45}\Big(1-\frac{4r}9\Big)+1-\alpha
 -\frac{1-r}{19r}\Big]>\frac{10}{21}
 &&\text{for }\frac14\le r<\alpha,
\end{align*}
where the first lower bound is decreasing in $r$ and the second is concave.

Testing \eqref{EL} against $\xi\xi^{\mathsf T}$ gives
\[
 0\preceq\int\xi\xi^{\mathsf T}(a+b\cdot\xi)u^3\,d\sigma
 =(1+6\alpha)\int\xi\xi^{\mathsf T}u\,d\sigma
 +2\alpha J\Big(\int\xi\xi^{\mathsf T}u\,d\sigma\Big)J^{\mathsf T}
 -2\alpha I\int u\,d\sigma\preceq I\int u\,d\sigma.
\]
Solving this identity together with its conjugate by $J$ gives, for any unit vector $e$,
\[
 \int y^2u\,d\sigma\ge\frac{8\alpha^2}{(1+4\alpha)(1+8\alpha)}\int u\,d\sigma.
\]
Hence by Cauchy--Schwarz,
\[
 \int\frac{y^2u^2}{1-x^2}\,d\sigma
 \ge\frac{(\int y^2u\,d\sigma)^2}{\int y^2(1-x^2)\,d\sigma}
 =\frac{24}5\Big(\int y^2u\,d\sigma\Big)^2
 >\frac7{60}\Big(\int u\,d\sigma\Big)^2.
\]
By the bounds on the mean, this integral exceeds $ar/20$ for
$0<r\le1/4$ and $ar/18$ for $1/4\le r<\alpha$. Taking $e$ to be a
principal eigenvector of $M$ in \eqref{cr3:hemisphere} and squaring gives
\begin{align*}
 \frac{1-m}r&\ge4\Big(1-\frac{99\alpha}{80}\Big)
 -\frac12\Big(1-\frac{99\alpha}{80}\Big)^2>\frac{49}{100}
 &&\text{for }0<r\le\frac14,\\
 \frac{1-m}r&\ge4\Big(1-\frac{89\alpha}{72}\Big)
 -2\alpha\Big(1-\frac{89\alpha}{72}\Big)^2>\frac{12}{25}
 &&\text{for }\frac14\le r<\alpha. \qedhere
\end{align*}
\end{proof}

We next multiply $u$ by an affine function of $b\cdot\xi$ and
optimize the constant component of $f$ in \eqref{cr3:dualinverse}.
This gives a negative multiple of $b^{\mathsf T}Mb/a^2$ which
offsets the corresponding term in Lemma~\ref{cr3:translate}.

\begin{lemma}\label{cr3:affine}
Let $n=1$ and $0<r<1$. Then
\begin{equation}\label{cr3:upperD}
\begin{aligned}
 &1-a\Big[\sqrt{1-\Big(1-\frac2\pi\Big)(1-\tr(M^2))}
 -\frac1{48}(1-\tr(M^2))\Big]\\
 &\quad\le
 \begin{cases}
 -\frac r{10}+\frac{23}{100}r(1+r)-\frac49\cdot\frac{b^{\mathsf T}Mb}{a^2},
 &0<r\le\frac14,\\[3pt]
 (\alpha-1)r+\frac{1-r}{19}+\frac7{27}r(1+r)
 -\frac{27}{50}\cdot\frac{b^{\mathsf T}Mb}{a^2},&\frac14\le r<\alpha.
 \end{cases}
\end{aligned}
\end{equation}
\end{lemma}

\begin{proof}
Take $c=1/3$ for \eqref{cr3:form1} and $c=1/2$ for \eqref{cr3:form2}.
The optimal choice of the constant component gives
\[
 f=\Big(1-\frac cab\cdot\xi\Big)u
 -\int\Big(1-\frac cab\cdot\xi\Big)u\,d\sigma
 +\frac a{H_{00}}\int u^3\,d\sigma,\qquad
 f_i=\Big(1-\frac cab\cdot\xi^{(i)}\Big)u_i
\]
on the sphere and at the atoms, respectively.
Testing \eqref{EL} against $(b\cdot\xi)u$ and using \eqref{atom},
\eqref{KW} and $\int_*(b\cdot\xi)u^4=0$, we obtain
\begin{gather*}
 \langle u^3,f\rangle=1-\int\Big(1-\frac cab\cdot\xi\Big)u\,d\sigma
 \int u^3\,d\sigma+\frac a{H_{00}}\Big(\int u^3\,d\sigma\Big)^2,\\
 \int(b\cdot\xi)u^2\,d\sigma=-\frac{b^{\mathsf T}Bb}{4(1-\alpha)},\qquad
 \alpha\langle \mathcal P_2u,(b\cdot\xi)u\rangle
 +(1-\alpha)\int(b\cdot\xi)u^2\,d\sigma=b^{\mathsf T}Mb.
\end{gather*}
For $0<r\le1/4$, expanding \eqref{cr3:dualinverse} using
\eqref{cr3:form1} bounds the left-hand side of \eqref{cr3:upperD} by
\begin{equation}\label{cr3:expand}
\begin{aligned}
 &2\int\Big(1-\frac{b\cdot\xi}{3a}\Big)u\,d\sigma\int u^3\,d\sigma
 -\frac a{H_{00}}\Big(\int u^3\,d\sigma\Big)^2
 -\frac9{10a}\Big[\int\Big(1-\frac{b\cdot\xi}{3a}\Big)u\,d\sigma\Big]^2
 -\frac r{10}\\
 &\quad-\frac2{3a^2}\Big[b^{\mathsf T}Mb
 +\frac{b^{\mathsf T}Bb}{40(1-\alpha)}\Big]
 +\frac1{9a^3}\Big[\alpha\langle \mathcal P_2((b\cdot\xi)u),(b\cdot\xi)u\rangle
 +\Big(\frac9{10}-\alpha\Big)\int(b\cdot\xi)^2u^2\,d\sigma\Big].
\end{aligned}
\end{equation}
For $1/4\le r<\alpha$, \eqref{cr3:form2} gives the upper bound
\begin{equation}\label{cr3:expand2}
\begin{aligned}
 &2\int\Big(1-\frac{b\cdot\xi}{2a}\Big)u\,d\sigma\int u^3\,d\sigma
 -\frac a{H_{00}}\Big(\int u^3\,d\sigma\Big)^2
 -\frac\alpha a\Big[\int\Big(1-\frac{b\cdot\xi}{2a}\Big)u\,d\sigma\Big]^2
 +(\alpha-1)r+\frac{1-r}{19}\\
 &\quad-\frac1{a^2}\Big[\frac{20}{19}b^{\mathsf T}Mb
 +\frac{\frac{20}{19}-\alpha}{4(1-\alpha)}b^{\mathsf T}Bb\Big]
 +\frac1{4a^3}\Big[\frac{20\alpha}{19}
 \langle \mathcal P_2((b\cdot\xi)u),(b\cdot\xi)u\rangle
 -\frac\alpha{19}\int(b\cdot\xi)^2u^2\,d\sigma\Big].
\end{aligned}
\end{equation}

To estimate the first three terms in each expansion, we test
\eqref{EL} against $1$ and $b\cdot\xi$ to obtain
\[
 \frac{1+2\alpha}a\int(b\cdot\xi)u\,d\sigma
 =\int u\,d\sigma-a\int u^3\,d\sigma+\frac1a\int(b\cdot\xi)^2u^3\,d\sigma.
\]
Since $|b|<a$, \eqref{cr3:contact} gives
\begin{align*}
 0&<\frac1{\sqrt a}\int\Big(1-\frac cab\cdot\xi\Big)u\,d\sigma
 +\Big(1-\frac{2c}{1+2\alpha}\Big)\sqrt a\int u^3\,d\sigma\\
 &\le\Big(1-\frac c{1+2\alpha}\Big)
 \Big(\frac1{\sqrt a}\int u\,d\sigma+\sqrt a\int u^3\,d\sigma\Big)
 \le\Big(1-\frac c{1+2\alpha}\Big)\sqrt{2r(1+r)}.
\end{align*}
Keeping the sum on the first line fixed and completing the square
in $\sqrt a\int u^3\,d\sigma$, we bound the first three terms by
$23r(1+r)/100$ in \eqref{cr3:expand} and $7r(1+r)/27$ in \eqref{cr3:expand2}.

For the remaining terms, \eqref{loc} with $\phi=b\cdot\xi$ gives
\begin{align*}
 &\alpha\langle \mathcal P_2((b\cdot\xi)u),(b\cdot\xi)u\rangle
 +(1-\alpha)\int(b\cdot\xi)^2u^2\,d\sigma\\
 &\quad=\int_*(a+b\cdot\xi)(b\cdot\xi)^2u^4
 +\alpha\int|\HH(b\cdot\xi)|^2u^2\,d\sigma
 \le(a+|b|)b^{\mathsf T}Mb+\alpha ar|b|^2.
\end{align*}
This bounds the last bracket in \eqref{cr3:expand} and, after
multiplication by $20/19$, that in \eqref{cr3:expand2}. Moreover,
\begin{align*}
 \frac1{60(1-\alpha)}&\ge\frac{\alpha r}9&&\text{for }0<r\le\frac14,\\
 \frac{\frac{20}{19}-\alpha}{4(1-\alpha)}
 &\ge\frac{20}{19}\cdot\frac{\alpha r}4
 &&\text{for }\frac14\le r<\alpha.
\end{align*}
Using $b^{\mathsf T}Bb\ge|b|^2-b^{\mathsf T}Mb$ and
$|b|\le a(1-r)$, we cancel the terms in $|b|^2$. The coefficient
of $-b^{\mathsf T}Mb/a^2$ in the upper bound is at least
\begin{align*}
 \frac23-\frac19\big[2-(1-\alpha)r\big]&\ge\frac49
 &&\text{for }0<r\le\frac14,\\
 \frac{20}{19}\Big(1-\frac14\big[2-(1-\alpha)r\big]\Big)&>\frac{27}{50}
 &&\text{for }\frac14\le r<\alpha.
\end{align*}
This proves \eqref{cr3:upperD}.
\end{proof}

Using both $\HH x$ and $\HH y$, we improve the coefficient of $r$
in the lower bound for $1-m$ at the expense of a term involving $b$.

\begin{lemma}\label{cr3:translate}
Let $n=1$ and $0<r<1$. Then
\begin{equation}\label{cr3:msecond}
 m\le1-\frac{13}{20}r+\frac{b^{\mathsf T}Mb}{a^2}
 \begin{cases}
 19/3,&0<r\le1/4,\\
 27/[4(1+r)],&1/4\le r<\alpha.
 \end{cases}
\end{equation}
\end{lemma}

\begin{proof}
Fix a unit eigenvector $e$ of $M$ with eigenvalue $m$.
By \eqref{loc} with $\phi=x$,
\[
 \alpha\langle xu,\mathcal P_2(xu)\rangle
 =am+\int_*x^2(b\cdot\xi)u^4+\alpha ar-\int(x^2+\alpha y^2)u^2\,d\sigma.
\]
Integration by parts using $-\Delta_Hx=2x$ and \eqref{mass-eq} also gives
\[
 \alpha\langle xu,\mathcal P_2(xu)\rangle
 =a(1-r)+3\alpha\int x^2u^2\,d\sigma-\alpha\int(1-x^2)|\HH u|^2\,d\sigma
 -\alpha\sum_i\big(1-(e\cdot\xi^{(i)})^2\big)u_i^2.
\]
Where $x^2+y^2<1$, $\HH x$ and $\HH y$ form an orthogonal basis
of the horizontal space, each of squared length $1-x^2-y^2$. Thus
\[
 (1-x^2)|\HH u|^2\ge(\HH x\cdot\HH u)^2+(\HH y\cdot\HH u)^2,
\]
and the inequality holds everywhere by continuity. Completing the
squares with $xu/6$ and $-2yu/3$ and integrating by parts gives
\begin{align*}
 \int(1-x^2)|\HH u|^2\,d\sigma
 &\ge\int\Big[\frac{3x^2+y^2-1}6-\frac{2(x^2+3y^2-1)}3
 -\frac{x^2}{36}-\frac{4y^2}9\Big]u^2\,d\sigma\\
 &=\frac{ar}2-\frac7{36}\int x^2u^2\,d\sigma
 -\frac{41}{18}\int y^2u^2\,d\sigma.
\end{align*}
Substituting this bound in the second identity and adding $41/18$
times the first eliminates $\int y^2u^2\,d\sigma$. The coefficient
of $\int x^2u^2\,d\sigma$ is negative since $115\alpha/36<41/18$.
We obtain
\begin{equation}\label{cr3:Ebound}
 \frac\alpha a\langle xu,\mathcal P_2(xu)\rangle
 \le\frac{18}{59}\Big[1+\Big(\frac{16\alpha}9-1\Big)r\Big]
 +\frac{41}{59}\Big(m+\frac1a\int_*x^2(b\cdot\xi)u^4\Big).
\end{equation}

For the reverse bound, we need the same third moment as in
\eqref{cr3:Ebound}. We may assume $b^{\mathsf T}Mb/a^2<1/10$,
since otherwise \eqref{cr3:msecond} follows from \eqref{cr3:mfirst}.
For $c\in\mathbb R$ and either sign, $\int_*x(b\cdot\xi)u^4=m(e\cdot b)$
implies that the functions
\[
 c^2+m\pm2cx,\qquad
 \frac{b\cdot\xi}a\mp\frac{2cm(e\cdot b)}{a(c^2+m)}
\]
are orthogonal with respect to the critical measure. The first has
squared norm $c^4+6mc^2+m^2$. By Cauchy--Schwarz the second has
squared norm at most $2b^{\mathsf T}Mb/a^2$. Hence
\[
 \int_*\Big[
 \Big(\frac12-\frac{41^2}{59^2}\cdot\frac{2b^{\mathsf T}Mb}{a^2}\Big)^{\frac12}
 \frac{c^2+m\pm2cx}{(c^4+6mc^2+m^2)^{\frac12}}
 +\frac{41}{59a}\Big(b\cdot\xi\mp\frac{2cm(e\cdot b)}{c^2+m}\Big)\Big]^2u^4
 \le\frac12=\alpha^2.
\]
Moreover,
\begin{gather*}
 \frac12\sum_\pm\int_*(c\pm x)^2(c^2+m\pm2cx)u^4=c^4+6mc^2+m^2,\\
 \int_*(c\pm x)^2\Big(b\cdot\xi\mp\frac{2cm(e\cdot b)}{c^2+m}\Big)u^4
 =\int_*x^2(b\cdot\xi)u^4.
\end{gather*}
We apply \eqref{relaxed-sobolev} to $(c\pm x)u$ and average over
the signs. Using $a\le1$, Cauchy--Schwarz and the preceding identities, we get
\begin{align*}
 &[1-(1-\alpha)r]c^2+\frac\alpha a\langle xu,\mathcal P_2(xu)\rangle
 \ge\frac\alpha{2a}\sum_\pm\Big(\int_*(c\pm x)^4u^4\Big)^{\frac12}\\
 &\quad\ge
 \Big(\frac12-\frac{41^2}{59^2}\cdot\frac{2b^{\mathsf T}Mb}{a^2}\Big)^{\frac12}
 (c^4+6mc^2+m^2)^{\frac12}+\frac{41}{59a}\int_*x^2(b\cdot\xi)u^4.
\end{align*}
We have $c^4+6mc^2+m^2=(c^2+3m)^2-8m^2$ and, since
$0<r<1$ and $b^{\mathsf T}Mb/a^2<1/10$,
\[
 \Big(\frac12-\frac{41^2}{59^2}\cdot\frac{2b^{\mathsf T}Mb}{a^2}\Big)^{\frac12}
 \le\alpha<1-(1-\alpha)r<
 3\Big(\frac12-\frac{41^2}{59^2}\cdot\frac{2b^{\mathsf T}Mb}{a^2}\Big)^{\frac12}.
\]
We subtract $[1-(1-\alpha)r]c^2$ and maximize the lower bound
over $c^2\ge0$. The maximum occurs at $c^2>0$ and gives
\begin{align*}
 \frac\alpha a\langle xu,\mathcal P_2(xu)\rangle
 \ge{}&\Big(3[1-(1-\alpha)r]-\Big[8[1-(1-\alpha)r]^2-4
 +\frac{41^2}{59^2}\cdot\frac{16b^{\mathsf T}Mb}{a^2}\Big]^{\frac12}\Big)m\\
 &+\frac{41}{59a}\int_*x^2(b\cdot\xi)u^4.
\end{align*}
Comparing with \eqref{cr3:Ebound} cancels the third moment.
By concavity of the square root,
\begin{equation}\label{cr3:mraw}
\begin{aligned}
 &\Big(3[1-(1-\alpha)r]-\frac{41}{59}
 -\sqrt{8[1-(1-\alpha)r]^2-4}\Big)m\\
 &\quad\le\frac{18}{59}\Big[1+\Big(\frac{16\alpha}9-1\Big)r\Big]
 +\frac{41^2}{59^2}\cdot\frac{8m}{\sqrt{8[1-(1-\alpha)r]^2-4}}
 \cdot\frac{b^{\mathsf T}Mb}{a^2}.
\end{aligned}
\end{equation}

We first estimate the part of \eqref{cr3:mraw} independent of $b$.
For $0\le r\le\alpha$,
\[
 \Big(3[1-(1-\alpha)r]-\frac{41}{59}\Big)\Big(1-\frac{13}{20}r\Big)
 -\frac{18}{59}\Big[1+\Big(\frac{16\alpha}9-1\Big)r\Big]
 \ge\Big(1-\frac{13}{20}r\Big)\sqrt{8[1-(1-\alpha)r]^2-4}.
\]
Indeed, both sides are positive. The difference of their squares
divided by $r$ is a cubic with positive coefficients of $r^2$ and
$r^3$. Its derivative is negative and its value positive at
$r=\alpha$, so it is decreasing and positive on $[0,\alpha]$.
Thus the coefficient of $m$ in \eqref{cr3:mraw} is positive, and
after division the first term on the right is at most $1-13r/20$.
For the second term, consider
\[
 \Big(3[1-(1-\alpha)r]-\frac{41}{59}
 -\sqrt{8[1-(1-\alpha)r]^2-4}\Big)\sqrt{8[1-(1-\alpha)r]^2-4}.
\]
Its third derivative is negative on $[0,\alpha]$ and its second
derivative is negative at $0$, so it is concave. Its values at
$0,1/4,\alpha$ give a lower bound of $36/59$ on $[0,\alpha]$ and
$33/50$ on $[1/4,\alpha]$. Since $m\le1-12r/25$ by \eqref{cr3:mfirst},
the coefficient of $b^{\mathsf T}Mb/a^2$ is at most
\[
 \frac{8\cdot41^2}{59^2}\cdot\frac{59}{36}<\frac{19}3,\qquad
 \frac{8\cdot41^2}{59^2}\cdot\frac{50}{33}\Big(1-\frac{12}{25}r\Big)
 <\frac{27}{4(1+r)}
\]
for $0<r\le1/4$ and $1/4\le r<\alpha$, respectively. This proves
\eqref{cr3:msecond}.
\end{proof}

\begin{proof}[Proof of Theorem~\ref{cr3:rigid}]
Suppose $0<r<1$, so $r<\alpha$ by Lemma~\ref{cr3:mean}.
To bound $1-\tr(M^2)$ from below, we supplement the bounds on $m$
with one on $\lambda_3(M)+\lambda_4(M)$. In an orthonormal
eigenbasis of $M$ ordered by decreasing eigenvalue, $\xi_3^2+\xi_4^2$
is uniform on $[0,1]$ under $d\sigma$. Thus Cauchy--Schwarz gives
\[
 a^2r^2=\Big(\int u^2\,d\sigma\Big)^2
 \le\int_*\Big(\xi_3^2+\xi_4^2+\frac1{10}\Big)u^4
 \int\frac{d\sigma}{\xi_3^2+\xi_4^2+\frac1{10}}
 =\Big(\lambda_3(M)+\lambda_4(M)+\frac1{10}\Big)\log11.
\]
Since $\log11<12/5$ and $5r^2/12-1/10\ge(r-1/2)/2$, we have
\[
 \lambda_3(M)+\lambda_4(M)\ge
 \Big[\frac12\Big(r-\frac12\Big)-\frac5{12}(1-a^2)r^2\Big]_+.
\]
Consider the vector with entries
\begin{gather*}
 1-\min\Big\{1-m,\frac{13}{20}r\Big\},\qquad
 \min\Big\{1-m,\frac{13}{20}r\Big\}
 -\Big[\frac12\Big(r-\frac12\Big)-\frac5{12}(1-a^2)r^2\Big]_+,\\
 \Big[\frac12\Big(r-\frac12\Big)-\frac5{12}(1-a^2)r^2\Big]_+,\qquad0.
\end{gather*}
By \eqref{cr3:mfirst} we have
\[
 \Big(r-\frac12\Big)_+\le\frac{12}{25}r
 \le\min\Big\{1-m,\frac{13}{20}r\Big\}\le\frac12,
\]
so the entries are nonincreasing and majorize the eigenvalues of $M$.
Hence $1-\tr(M^2)$ is at least one minus the squared norm of this
vector. As the third entry varies in $[0,\min\{1-m,13r/20\}/2]$,
this bound increases with derivative at most $2\min\{1-m,13r/20\}\le1$.
Thus
\begin{equation}\label{cr3:trace}
\begin{aligned}
 1-\tr(M^2)\ge{}&2\min\Big\{1-m,\frac{13}{20}r\Big\}
 \Big(1-\min\Big\{1-m,\frac{13}{20}r\Big\}\Big)\\
 &+\Big(r-\frac12\Big)_+\Big[\min\Big\{1-m,\frac{13}{20}r\Big\}
 -\frac12\Big(r-\frac12\Big)_+\Big]-\frac5{12}(1-a^2)r^2.
\end{aligned}
\end{equation}

In the left-hand side of \eqref{cr3:zbound} replace $1-\tr(M^2)$ by
the sum of the first two terms in \eqref{cr3:trace}. The left-hand
side is increasing in $1-\tr(M^2)$ on $[0,1]$, with value and
derivative at most $1/4$. The substitution thus increases it by
at most $5(1-a^2)r^2/48$. This is absorbed by the difference between
the left-hand sides of \eqref{cr3:upperD} and \eqref{cr3:zbound},
which is at least $3(1-a)/4$. By \eqref{cr3:upperD} and
\eqref{cr3:msecond}, the resulting expression is therefore at most
\begin{equation}\label{cr3:compare}
 \begin{cases}
 -\frac r{10}+\frac{23}{100}r(1+r)
 -\frac7{100}\big(m-1+\frac{13}{20}r\big)_+,&0<r\le\frac14,\\[3pt]
 (\alpha-1)r+\frac{1-r}{19}+\frac7{27}r(1+r)
 -\frac2{25}(1+r)\big(m-1+\frac{13}{20}r\big)_+,&\frac14\le r<\alpha.
 \end{cases}
\end{equation}
We prove the strict reverse inequality. Since
$(m-1+13r/20)_+=13r/20-\min\{1-m,13r/20\}$, we use
$\min\{(1-m)/r,13/20\}$ and $r$ as variables. By \eqref{cr3:mfirst}
they lie in one of the rectangles
\[
 \Big[\frac{49}{100},\frac{13}{20}\Big]\times\Big[0,\frac14\Big],\qquad
 \Big[\frac{12}{25},\frac{13}{20}\Big]\times\Big[\frac14,\frac12\Big],\qquad
 \Big[\frac{12}{25},\frac{13}{20}\Big]\times\Big[\frac12,\alpha\Big].
\]
On each rectangle the difference between the modified left-hand
side of \eqref{cr3:zbound} and \eqref{cr3:compare} is separately concave. Indeed,
for the left-hand side of \eqref{cr3:zbound} the ratio of the second
derivative to the first in $1-\tr(M^2)$ is at most $(\pi-2)/4<2/7$.
The first derivatives of the sum substituted for $1-\tr(M^2)$ are
bounded in absolute value by $2r$ and $7/4$, respectively. Its second
derivative in the first variable is $-4r^2$ and that in $r$ is at
most $-9/10<-(2/7)(7/4)^2$. Moreover, \eqref{cr3:compare} is affine
in the first variable and convex in $r$. Direct substitution gives
zero at the vertices with $r=0$ and a positive difference at all
other vertices. Thus the difference is positive for $r>0$, a
contradiction. Hence $r=1$, $u=1$, $a=1$, $b=0$ and there are no atoms.
\end{proof}

\subsection{The case \texorpdfstring{$n=2$}{n = 2}}\label{src-n2}

Here $p=3$, $Q=6$, $\alpha=2^{-\frac13}$ and $\beta=\alpha/4$.

\begin{theorem}\label{src-n2-rigidity}
Let $n=2$, $a\le1$ and $b\in\mathbb R^Q$. Suppose $u>0$ is smooth
on $\SSS$ and solves the equation \eqref{EL}. If the
constraints in \eqref{relaxed-energy} hold with finitely many atoms
(possibly none) of masses $u_i^p>0$ satisfying \eqref{atom}, then $u\equiv1$,
$a=1$, $b=0$ and there are no atoms.
\end{theorem}

We first estimate the two largest eigenvalues of $M$. The bound on
$m$ alone will exclude $9/16\le r<1$ by Proposition~\ref{mass-both}.
For smaller $r$ we compare the angular estimate in Lemma~\ref{src-common}
with a lower bound for $\langle u^2,\mathcal Tu^2\rangle$.

\begin{lemma}\label{src-eigenvalues}
Let $n=2$ and $0<r<1$. Then
\begin{equation}\label{src-l-upper}
 m+\lambda_2(M)\le\frac{105-51r}{100},
\end{equation}
\begin{equation}\label{src-d-lower}
 1-m\ge\frac{38r-1}{50}\quad\text{for }\frac17\le r\le\frac9{16},\qquad
 1-m>\frac25\quad\text{for }r\ge\frac9{16}.
\end{equation}
\end{lemma}

\begin{proof}
Let $\{\phi_j\}$ be a finite family of Lipschitz functions with
$\sum_j\phi_j^2=1$. Applying \eqref{relaxed-sobolev} to $u\phi_j$,
summing \eqref{loc} over $j$ and using $a\le1$, we obtain
\begin{equation}\label{src-partition}
 \alpha\sum_j\Big(\int_*|\phi_j|^3u^3\Big)^{\frac23}
 \le1-(1-\alpha)r+\frac\beta a\int u^2\sum_j|\HH\phi_j|^2\,d\sigma.
\end{equation}
To estimate $m$, take a unit eigenvector $e$ of $M$ with eigenvalue
$m$ and set $x=e\cdot\xi$, $\phi_\pm=\sqrt{(1\pm x)/2}$. Then
$|\HH\phi_+|^2+|\HH\phi_-|^2\le1/4$ since $|\HH x|^2\le1-x^2$.
We claim that
\begin{equation}\label{src-hemisphere}
 1-\Big[1-\Big(1-\alpha-\frac\beta4\Big)r\Big]^3
 \le\frac34(1-m)-\frac14(1-m)^{\frac32}+\frac1{160}m^2(1-m)^2.
\end{equation}
By the binomial expansion, $\sum_\pm(1\pm x)^{\frac32}$ is convex
in $x^2$ on $[0,1]$. Jensen's inequality gives
\[
 \sum_\pm\int_*\phi_\pm^3u^3
 \ge\frac1{2\sqrt2}\sum_\pm(1\pm\sqrt m)^{\frac32}
 =\Big[1-\frac34(1-m)+\frac14(1-m)^{\frac32}\Big]^{\frac12}.
\]
Integrating $(1\mp x)(x\pm m)^2\ge0$ gives
$|\int_*x^3u^3|\le m(1-m)$. Since $\int_*x^2(1-x^2)u^3\le m(1-m)$,
induction gives $|\int_*x^{2j+1}u^3|\le jm(1-m)$ for $j\ge1$.
Using $\int_*xu^3=0$ in the odd part of the expansion, we obtain
\[
 \Big|\int_*(\phi_+^3-\phi_-^3)u^3\Big|
 \le\frac{m(1-m)}{\sqrt2}\sum_{j\ge1}j\Big|\binom{3/2}{2j+1}\Big|
 =\frac{m(1-m)}8.
\]
The sum of the $2/3$-powers increases with the sum of the two integrals
at fixed difference and decreases with their absolute difference at
fixed sum. Since
$2^{-\frac23}\alpha=1/2$, the left-hand side of \eqref{src-partition}
is at least
\[
 \frac12\sum_\pm\Big(\Big[1-\frac34(1-m)+\frac14(1-m)^{\frac32}\Big]^{\frac12}
 \pm\frac{m(1-m)}8\Big)^{\frac23}.
\]
The ratio of $m(1-m)/8$ to the square root is less than $1/20$.
Using $\sum_\pm(1\pm s)^{\frac23}\ge2-s^2/4$ for $|s|\le1/20$, we get
\[
 1-\Big(1-\alpha-\frac\beta4\Big)r\ge
 \Big[1-\frac34(1-m)+\frac14(1-m)^{\frac32}\Big]^{\frac13}
 \Big(1-\frac{m^2(1-m)^2}
 {8^3[1-\frac34(1-m)+\frac14(1-m)^{\frac32}]}\Big),
\]
which gives \eqref{src-hemisphere} upon cubing, since $3/8^3<1/160$.

The right-hand side of \eqref{src-hemisphere} decreases with $m$.
For $1/7\le r\le9/16$, set $1-m=(38r-1)/50$. In this range
the second derivative of the left-hand side in $r$ exceeds $-3/20$,
while that of the right-hand side in $m$ is less than $-4/15$.
Since $(38/50)^2\cdot4/15>3/20$, the left-hand side minus the
right-hand side is convex in $r$. At $r=1/2$ its value exceeds the
absolute value of its derivative, so its tangent line is positive
throughout the interval. This proves the first bound in \eqref{src-d-lower}.
For the second, the left-hand side increases with $r$ and already
exceeds the right-hand side at $r=9/16$, $m=3/5$.

To bound $m+\lambda_2(M)$, we use the same partition in two orthogonal
directions. Let $\xi_1,\dots,\xi_6$ be real coordinates in an orthonormal
eigenbasis of $M$ ordered by decreasing eigenvalue. Take
$\phi_j=\sqrt{(1\pm\xi_1)(1\pm\xi_2)}/2$ with independent signs in
\eqref{src-partition}. Then $\sum_j|\HH\phi_j|^2\le1/2$.
Since $\xi_1$, $\xi_2$ and $\xi_1\xi_2$ have mean zero with respect
to the critical measure, $\int_*4\phi_j^2u^3=1$. As
$0\le4\phi_j^2\le(1+1/\sqrt2)^2<3$, we have
$1\le8\int_*\phi_j^3u^3\le\sqrt3$. We claim that
\begin{equation}\label{src-product}
 \Big[\frac12\sum_\pm(1\pm\xi_1)^{\frac32}\Big]
 \Big[\frac12\sum_\pm(1\pm\xi_2)^{\frac32}\Big]
 \ge\frac12\sum_\pm\Big(1\pm\sqrt{\xi_1^2+\xi_2^2}\Big)^{\frac32}.
\end{equation}
By symmetry we may assume $\xi_1^2\le\xi_2^2$. Then
\[
 \frac d{d(\xi_1^2)}\log\Big[\frac12\sum_\pm(1\pm\xi_1)^{\frac32}\Big]
 =\frac3{4\big(1+\sqrt{1-\xi_1^2}\big)\big(2-\sqrt{1-\xi_1^2}\big)},
\]
which is at least the corresponding derivative for $\xi_2$ since
$\sqrt{1-\xi_1^2}+\sqrt{1-\xi_2^2}\ge1$. Thus for fixed
$\xi_1^2+\xi_2^2$ the product on the left of \eqref{src-product}
is minimized at $\xi_1=0$. This product equals $2\sum_j\phi_j^3$.
Applying Jensen's inequality and using the chord bound for $t^{2/3}$
on $[1,\sqrt3]$ in \eqref{src-partition}, we obtain
\[
 \frac12\sum_\pm\Big(1\pm\sqrt{m+\lambda_2(M)}\Big)^{\frac32}
 \le2\sum_j\int_*\phi_j^3u^3
 \le1+\frac{\sqrt3-1}{3^{\frac13}-1}
 \Big(\frac{1-(1-\alpha-\frac\beta2)r}\alpha-1\Big).
\]
The left-hand side is increasing and convex in $m+\lambda_2(M)$.
Its tangent line at $25/32$, evaluated at $(105-51r)/100$, exceeds
the right-hand side at $r=0,1$. Since both are affine in $r$,
the comparison holds on $[0,1]$, proving \eqref{src-l-upper}.
\end{proof}

We next compare $\alpha\mathcal T^{-1}$ with $I-\beta\Delta_H$
on the nonconstant harmonics. We use the uniform bound below for
$0<r\le1/7$ and the bound affine in $\lambda_{jk}$ for
$1/7\le r<9/16$.

\begin{lemma}\label{ang-n2}
Let $n=2$. Then $\mathcal T_{00}=1-32/(9\pi^2)$, and for $j+k>0$ we have
\[
 \frac\alpha{\mathcal T_{jk}}-1-\frac{\alpha\lambda_{jk}}4
 <\min\Big\{\frac1{12}\Big(1+\frac{\lambda_{jk}}{44}\Big),
 \frac{3\alpha}2-1\Big\},\qquad
 \frac{\lambda_{jk}}4=jk+j+k.
\]
\end{lemma}

\begin{proof}
Fix the second variable of the kernel of $\mathcal T$ at $e\in\SSS$
and write $x=e\cdot\xi$, $y=e\cdot J\xi$. By \eqref{kernels} the kernel
is $G(x)/(2|1-x+\mathrm iy|^2)$. Since
$G'(x)=1/2+(\arcsin x)/\pi$ and $G(1)=1$, the expansion of $G(x)$
in $x+\mathrm iy$ and $x-\mathrm iy$ has nonnegative coefficients
with sum one. Expanding $(1-x\mp\mathrm iy)^{-1}$ as well, we obtain
\[
 \frac{G(x)}{2|1-x+\mathrm iy|^2}=\frac12
 \Big(\sum_{l,i\ge0}\frac{G^{(l+i)}(0)}{2^{l+i}l!i!}
 (x+\mathrm iy)^l(x-\mathrm iy)^i\Big)
 \Big(\sum_{l,i\ge0}(x+\mathrm iy)^l(x-\mathrm iy)^i\Big),
\]
where $i$ is an index and $\mathrm i$ denotes the imaginary unit.
We take Abel limits by scaling $x,y$ by the same factor in $[1/2,1)$.
The resulting kernels are dominated by the integrable function
$|1-x+\mathrm iy|^{-2}$. For $f\in\mathcal H_{j,k}$ the integral
of $f$ against $(x+\mathrm iy)^l(x-\mathrm iy)^i$ vanishes unless
$l=j+h$ and $i=k+h$ for some $h\ge0$, in which case it equals
\[
 \frac{2(j+h)!(k+h)!}{h!(j+k+h+2)!}f(e).
\]
Therefore
\begin{equation}\label{ang-sum}
 \mathcal T_{jk}=\sum_{h\ge0}\frac{(h+j)!(h+k)!}{h!(h+j+k+2)!}
 \sum_{l=0}^{j+h}\sum_{i=0}^{k+h}\frac{G^{(l+i)}(0)}{2^{l+i}l!i!}.
\end{equation}
The identity
\[
 \frac{(h+j)!(h+k)!}{h!(h+j+k+2)!}=\frac1{(j+1)(k+1)}\Big[
 \prod_{i=0}^k\frac{h+1+i}{h+j+2+i}-\prod_{i=0}^k\frac{h+i}{h+j+1+i}\Big]
\]
shows by telescoping that the sum of the factorial ratios over $h\ge0$
is $[(j+1)(k+1)]^{-1}$, the eigenvalue of $\mathcal P_2^{-1}$ on
$\mathcal H_{j,k}$.

For $j,k\ge1$, we estimate the two tails omitted from the inner sum
in \eqref{ang-sum}. Their combined contribution bounds
$[(j+1)(k+1)]^{-1}-\mathcal T_{jk}$ from above. For $i>k+h$,
summing over all $l$ gives $G^{(i)}(1/2)/(2^ii!)$ by Taylor's formula.
For fixed $i>k$, the telescoping identity gives
\[
 \sum_{h=0}^{i-k-1}\frac{(h+j)!(h+k)!}{h!(h+j+k+2)!}
 =\frac1{(j+1)(k+1)}\prod_{l=0}^k\frac{i-l}{i+j+1-l}
 \le\frac1{(j+1)(k+1)}\Big(\frac i{i+j+1}\Big)^{k+1}.
\]
Multiplying the contribution of this tail by $(j+1)^2(k+1)^2$, we
therefore obtain the upper bound
\[
 (j+1)(k+1)\sum_{i>k}\frac{G^{(i)}(\frac12)}{2^ii!}
 \Big(\frac i{i+j+1}\Big)^{k+1}
 \le\Big(\frac k{k+1}\Big)^k
 \Big(\frac{G'(1)}2-\frac{G'(\frac12)}2\Big)\le\frac1{12}.
\]
Here we used
\[
 \frac{(j+1)i^k}{(i+j+1)^{k+1}}\le\frac{k^k}{(k+1)^{k+1}},\qquad
 \sum_{i\ge2}\frac{iG^{(i)}(\frac12)}{2^ii!}
 =\frac{G'(1)}2-\frac{G'(\frac12)}2=\frac12-\frac13.
\]
The same estimate holds for the other tail. Hence
\[
 \mathcal T_{jk}\ge\frac1{(j+1)(k+1)}\Big(1-\frac1{6(j+1)(k+1)}\Big),\qquad
 \frac\alpha{\mathcal T_{jk}}-1-\frac{\alpha\lambda_{jk}}4
 \le\alpha-1+\frac\alpha{6-\frac1{(j+1)(k+1)}}<0.
\]

By symmetry it remains to estimate $\mathcal T_{j0}$. The pair
$(x,y)$ has density $2(1-x^2-y^2)/\pi$ on the unit disk.
For $j=0,1$, integration in $y$ gives
\[
 \mathcal T_{j0}=\frac2\pi\int_{-1}^1G(x)x^j
 \big(\pi-\arccos x-\sqrt{1-x^2}\big)\,dx,
\]
so $\mathcal T_{00}=1-32/(9\pi^2)$ and
$\mathcal T_{10}=13/24-32/(27\pi^2)$, as required.
For $j\ge2$ the factorial ratio in \eqref{ang-sum} with $k=0$ is
$[(h+j+1)(h+j+2)]^{-1}$. Summing first in $h$ gives
\begin{align*}
 \mathcal T_{j0}
 &=\sum_{l,i\ge0}\frac{G^{(l+i)}(0)}{2^{l+i}l!i!}
 \frac1{\max\{1+l,j+1+i\}}\\
 &=2\int_{\frac12}^1(2x-1)^jG(x)\,dx
 -\sum_{l,i\ge0}\frac{G^{(l+i)}(0)}{2^{l+i}l!i!}
 \frac{(l-i-j)_+}{(1+l)(j+1+i)}.
\end{align*}
Expanding $G''(x)=1/(\pi\sqrt{1-x^2})$ at $x=1$ and integrating the
first two terms twice gives
\[
 G(x)\ge x+\frac{[2(1-x)]^{\frac32}}{3\pi}\Big(1+\frac{1-x}{20}\Big).
\]
In the subtracted sum the coefficients with $l-i=j+h$, $h\ge1$,
sum to the Fourier coefficient
\[
 \frac1\pi\int_{-1}^1G(x)\cos((j+h)\arccos x)\frac{dx}{\sqrt{1-x^2}},
\]
which equals $4\pi^{-2}((j+h)^2-1)^{-2}$ for $j+h$ even and vanishes
for $j+h$ odd. Since $(j+h+1)((j+h)^2-1)^2\ge(j+h)^5$ for $j+h\ge3$,
the subtracted sum is bounded by
\[
 \frac4{\pi^2(j+1)}\sum_{\substack{h\ge1\\j+h\text{ even}}}\frac h{(j+h)^5}
 \le\frac{1+\frac2{j^2}}{6\pi^2(j+1)j^3}.
\]
Here we used $24(j+h)^{-5}=\int_0^\infty s^4\exp(-(j+h)s)\,ds$
and the bound $1/(2s^2)+1/12$ for the sum of $h\exp(-hs)$ over
the positive integers of either parity. It follows that
\begin{equation}\label{ang-beta}
 \mathcal T_{j0}\ge\frac1{j+1}-\frac1{2(j+1)(j+2)}
 +\frac{j!\Gamma(\frac52)}{3\pi\Gamma(j+\frac72)}
 \Big(1+\frac1{16(j+\frac72)}\Big)
 -\frac{1+\frac2{j^2}}{6\pi^2(j+1)j^3}.
\end{equation}
For $2\le j\le6$, direct substitution in \eqref{ang-beta} gives
the desired bounds. For $j\ge7$, log-convexity gives
$\Gamma(j+7/2)\le\Gamma(j+3)\sqrt{j+3}$. Multiplying the last two
terms in \eqref{ang-beta} by $(j+1)(j+2)\sqrt{j+3}$ gives a sum at least
\[
 \frac1{4\sqrt\pi}-\frac{(1+\frac2{j^2})(j+2)\sqrt{j+3}}{6\pi^2j^3}
 >\frac2{15},
\]
since the subtracted term decreases with $j$. Hence
\[
 \frac\alpha{\mathcal T_{j0}}-1-\alpha j<\alpha\Big(1+
 \frac{(j+1)(\frac12\sqrt{j+3}-\frac2{15})}
 {(j+\frac32)\sqrt{j+3}+\frac2{15}}\Big)-1.
\]
The fraction on the right is less than $1/2$, giving the bound
$3\alpha/2-1$. Subtracting the right-hand side from $(1+j/11)/12$
and multiplying by $(j+3/2)\sqrt{j+3}+2/15$ gives a polynomial in
$\sqrt{j+3}-3>1/10$. All coefficients except the constant term are
positive, and the sum of the constant and linear terms is positive.
This proves the other bound.
\end{proof}

\begin{proof}[Proof of Theorem~\ref{src-n2-rigidity}]
Suppose $0<r<1$. If $r\ge9/16$, then \eqref{src-d-lower} gives
$m<3/5$, contradicting Proposition~\ref{mass-both}. Thus $r<9/16$.

To bound $a\langle u^2,\mathcal Tu^2\rangle/\alpha$ from below,
we separate the constant component on $\SSS$, which contributes
$\mathcal T_{00}a^3r^2/\alpha$. For the remaining part, take
$f=(u-\int u\,d\sigma)/\sqrt a$ on $\SSS$ and $f_i=u_i/\sqrt a$
at the atoms. Its scalar product with $\sqrt a u^2$ is
\[
 \int_*u^3-\int u^2\,d\sigma\int u\,d\sigma=1-ar\int u\,d\sigma.
\]
Since $\mathcal T$ acts as the identity at the atoms, the bound
$3\alpha/2-1$ in Lemma~\ref{ang-n2} and \eqref{mass-eq} give
\[
 \alpha\langle f,\mathcal T^{-1}f\rangle
 \le1+\Big(\frac{3\alpha}2-1\Big)r-\frac{3\alpha}{2a}\Big(\int u\,d\sigma\Big)^2.
\]
Completing the square gives, for every $c>0$,
\begin{equation}\label{src-square}
 \frac a\alpha\langle u^2,\mathcal Tu^2\rangle
 \ge\frac{\mathcal T_{00}}\alpha a^3r^2
 +2c\Big(1-ar\int u\,d\sigma\Big)
 -c^2\Big[1+\Big(\frac{3\alpha}2-1\Big)r
 -\frac{3\alpha}{2a}\Big(\int u\,d\sigma\Big)^2\Big].
\end{equation}
Minimizing first in $\int u\,d\sigma$ and then maximizing in $c$ gives
\[
 \frac a\alpha\langle u^2,\mathcal Tu^2\rangle\ge
 \frac1{1+(\frac{3\alpha}2-1)r}
 -\frac{\frac23-\mathcal T_{00}}\alpha a^3r^2.
\]
The other estimate in Lemma~\ref{ang-n2} similarly gives
\[
 \frac a\alpha\langle u^2,\mathcal Tu^2\rangle\ge
 \Big[1+\frac1{12}\Big(r+\frac{1-r}{11\alpha}\Big)\Big]^{-1}
 -\Big(\frac{12}{13}-\frac{\mathcal T_{00}}\alpha\Big)a^3r^2.
\]

\begin{samepage}
Since $a\le1$ and $\mathcal T_{00}<2/3<12\alpha/13$,
comparison with Lemma~\ref{src-common} shows that the quantity
\begin{equation}\label{src-final}
 1-\Big[1-\Big(1-\frac2\pi\Big)(1-\tr(M^2))\Big]^{\frac13}
 +\frac{1-\alpha}{12}(1-\tr(M^2))
\end{equation}
admits the two upper bounds
\begin{equation}\label{src-bounds}
 \frac{(\frac{3\alpha}2-1)r}{1+(\frac{3\alpha}2-1)r}
 +\frac{\frac23-\mathcal T_{00}}\alpha r^2,\qquad
 \frac{r+\frac{1-r}{11\alpha}}{12+r+\frac{1-r}{11\alpha}}
 +\Big(\frac{12}{13}-\frac{\mathcal T_{00}}\alpha\Big)r^2.
\end{equation}
\end{samepage}

For $0<r\le1/7$, the first bound in \eqref{src-bounds} forces
concentration along a principal direction of $M$. Indeed, it is
at most $(3\alpha/2-1)r$, while concavity of the cube root bounds
\eqref{src-final} from below by
\[
 \Big[\frac13\Big(1-\frac2\pi\Big)+\frac{1-\alpha}{12}\Big]
 \big(1-\tr(M^2)\big).
\]
Hence
\[
 \max\{1-m,2m(1-m)\}\le1-\tr(M^2)
 \le\frac{(\frac{3\alpha}2-1)r}{\frac13(1-\frac2\pi)+\frac{1-\alpha}{12}}
 <2\cdot\frac89\cdot\frac{7r}9\le2\cdot\frac89\cdot\frac19.
\]
It follows that $m>8/9$ and $1-m<7r/9<4r/5$.

Choose a principal unit eigenvector $e$ of $M$ with $e\cdot b\ge0$
and set $x=e\cdot\xi$. To derive conflicting bounds on
$\int(1-x^2)u^2\,d\sigma$, we first estimate $b$ along $e$ and
on $e^\perp$. Jensen's inequality for the probability density
$(1-x)u^3$ gives
\[
 \alpha\Big(\int_*(1-x)^3u^3\Big)^{\frac23}\ge\alpha(1+m)^{\frac43}
 \ge1+m-\frac{1-m}3.
\]
Applying \eqref{relaxed-sobolev} to $u(1-x)$ and using \eqref{loc}
and $|\int_*x^2(b\cdot\xi)u^3|=|\int_*(1-x^2)(b\cdot\xi)u^3|\le|b|(1-m)$
gives
\[
 2m(e\cdot b)\le\frac a3(1-m)+|b|(1-m)+a\beta r.
\]
On $e^\perp$ the compression of $B$ is bounded below by $mI$.
Since $|(I-ee^{\mathsf T})Be|\le|MJe|\le1-m$, \eqref{KW} gives
\[
 m|(I-ee^{\mathsf T})b|\le3a(1-\alpha)r+(1-m)(e\cdot b).
\]
Combining the two estimates by the triangle inequality and using
$1-m<4r/5$, we obtain
\[
 \Big(m-\frac{\sqrt5}2(1-m)\Big)|b|\le
 \Big[\Big(\frac2{15}+\frac\beta2\Big)^2+9(1-\alpha)^2\Big]^{\frac12}ar
 \le\frac23ar,\qquad|b|<\frac a8.
\]

Now apply \eqref{gap} to $xu$ and \eqref{relaxed-sobolev} to
$\sqrt{1-x^2}u$. Adding \eqref{loc} for $\phi=x$ and
$\phi=\sqrt{1-x^2}$ cancels the term involving $b$. Since
$|\HH x|^2+|\HH\sqrt{1-x^2}|^2=|\HH x|^2/(1-x^2)\le1$, we obtain
\[
 \alpha\Big(\int_*(1-x^2)^{\frac32}u^3\Big)^{\frac23}
 \le1-m+(\alpha+\beta-1)r<\alpha r.
\]
Testing \eqref{EL} against $1$ and using \eqref{KW} gives
$\int u\,d\sigma\le a^2r$. Hence by Cauchy--Schwarz,
\[
 \Big(\frac1{ar}\int(1-x^2)u^2\,d\sigma\Big)^2
 \le\frac1{a^2r^2}\int(1-x^2)^2u^3\,d\sigma\int u\,d\sigma
 \le\frac1r\int_*(1-x^2)^{\frac32}u^3<\sqrt r.
\]
On the other hand, $Q(1-\alpha^2)-1<5/4$, so \eqref{shift}
for $f=xu$ and \eqref{loc} for $\phi=x$ give
\[
 (1-\alpha)\Big(1+\frac45m\Big)
 \le\frac{1-\alpha+\beta}{ar}\int(1-x^2)u^2\,d\sigma+\frac{|b|(1-m)}{ar}
 \le(1-\alpha+\beta)7^{-\frac14}+\frac1{10}.
\]
This is impossible for $m>8/9$.

For $1/7\le r<9/16$, the two largest eigenvalues of $M$ give
a lower bound for $1-\tr(M^2)$. By \eqref{src-l-upper} and
\eqref{src-d-lower},
\begin{equation}\label{src-trace}
 1-\tr(M^2)\ge(1-m)(1+m-\lambda_2(M))\ge
 \frac{38r-1}{50}\Big[3-\frac{38r-1}{25}-\frac{105-51r}{100}\Big].
\end{equation}
Indeed, \eqref{src-l-upper} bounds the second expression minus
the third from below by
\[
 \Big[1-m-\frac{38r-1}{50}\Big]
 \Big[1+m-\lambda_2(M)-\frac{38r-1}{25}\Big]\ge0,
\]
since $(38r-1)/50\le\min\{1-m,1/2\}$ and $m\ge\lambda_2(M)$.
The last expression in \eqref{src-trace} lies in $[0,1]$.
Its derivative lies in $[0,4/3]$ and its second derivative is less
than $-3/2$. As a function of $1-\tr(M^2)$, \eqref{src-final} is
increasing, with the ratio of its second derivative to its first
less than $2/5$ on $[0,1]$. Thus substituting the lower bound
\eqref{src-trace} into \eqref{src-final} gives a concave function
of $r$. The second bound in \eqref{src-bounds} is convex since
\[
 \frac1{12}\Big|1-\frac1{11\alpha}\Big|<\frac1{10}
 <\frac{12}{13}-\frac{\mathcal T_{00}}\alpha.
\]
The lower bound exceeds the upper bound at $r=1/7$ and $r=9/16$.
By concavity of their difference, the same holds throughout the interval.
This contradiction proves $r=1$. We conclude by \eqref{mass-eq}.
\end{proof}

\section{Variational reduction and proof of the inequality}
\label{sec:variational}

We return to the relaxed problem \eqref{relaxed-energy}. The choice
of the atomic energy is dictated by \eqref{ordinary}. If a mass
$u_i^p$ concentrates at a point, the corresponding energy is at least
$\alpha u_i^2$. Including this atom in the limit thus preserves both
the mass and the first moment without increasing the energy.
The results of Sections~\ref{sec:stab} and~\ref{sec:low} apply only
when the regular part of the minimizer is nonzero.

\begin{proposition}\label{attainment}
The infimum in \eqref{relaxed-energy} is attained and is at most one.
Let $u$ be a nonnegative minimizer. If its regular part vanishes,
then the minimum is one and $u$ consists of two antipodal atoms of
mass $1/2$ each. Otherwise, the regular part is smooth and strictly
positive, there are only finitely many atoms, and the differential
equation in \eqref{EL} and the conditions \eqref{atom} hold with $a$
equal to the minimum. In this case the constrained second variation
is nonnegative.
\end{proposition}

\begin{proof}
The constant $u\equiv1$ without atoms gives the upper bound. Taking
absolute values, we may choose a nonnegative minimizing sequence.
We first consider its regular parts. Since $\lambda_{jk}\to\infty$
as $j+k\to\infty$, they converge along a subsequence weakly in
$S^{1,2}(\SSS)$, strongly in $L^2(\SSS)$ and almost everywhere.
Write $f$ for the difference between each regular part and its weak
limit. Passing to a further subsequence, we may assume that the
measures $|f|^p\,d\sigma$ and $|\HH f|^2\,d\sigma$ converge weakly.
Applying \eqref{ordinary} to $\phi f$ for smooth real $\phi$ and using
$f\to0$ in $L^2(\SSS)$, we obtain
\[
 \alpha\Big(\int|\phi f|^p\,d\sigma\Big)^{\frac2p}
 \le\beta\int\phi^2|\HH f|^2\,d\sigma+o(1).
\]
Passing to the limit and approximating characteristic functions,
we find that on every Borel set the limiting gradient energy,
weighted by $\beta$, is at least $\alpha$ times the $2/p$ power
of the limiting $L^p$ mass. Since $2/p<1$, subdividing a set of
positive nonatomic mass into arbitrarily many parts of equal mass
would force the energy to be infinite. Thus the weak limit of
$|f|^p\,d\sigma$ is a sum of at most countably many point masses.

Since $f$ converges weakly to zero in $S^{1,2}(\SSS)$, the mixed
term in the energy tends to zero. Thus each point mass $u_i^p$
contributes at least $\alpha u_i^2$ in addition to the energy of
the weak limit.
The Brezis--Lieb lemma \cite{BL} with weights $1$ and $\xi$ gives
the corresponding splitting of the mass and the first moment.

It remains to pass to the limit in the atoms already present in
the sequence. Order them by nonincreasing mass, appending zeros
if necessary. Since
$i u_i^2\le\sum_j u_j^2$ is uniformly bounded and $p/2>1$,
the tails of $\sum_i u_i^p$ tend to zero uniformly. Along a diagonal
subsequence, $u_i$ and $\xi^{(i)}$ converge for every $i$. Thus both
the mass and the first moment pass to the limit, while Fatou's lemma
gives lower semicontinuity of $\sum_i u_i^2$. Including the atoms
from concentration, we obtain an admissible limit whose energy is
at most the infimum. This proves attainment.

Let $u$ be a nonnegative minimizer. If the regular part vanishes,
the barycenter condition gives
$u_i^p\le\sum_{j\ne i}u_j^p=1-u_i^p$ for each $i$. Hence
$u_i^p\le1/2$. Since $\alpha t^{\frac2p}\ge t$ on $[0,1/2]$,
with equality only at the endpoints, we have
\[
 1\ge\alpha\sum_iu_i^2=\alpha\sum_i(u_i^p)^{\frac2p}\ge\sum_iu_i^p=1.
\]
There are therefore exactly two atoms of mass $1/2$, and the
barycenter condition forces their positions to be antipodal.

Suppose now that the regular part is nonzero. Since $\{u>0\}$
has positive surface measure, an affine function of $\xi$ vanishing
on this set must vanish identically. Thus the derivative of the
constraints with respect to the regular part is onto.
The Lagrange multiplier rule gives the differential
equation in \eqref{EL} for some $a\in\mathbb R$ and $b\in\mathbb R^Q$.
The same surjectivity allows us to vary the value or position of
each atom while preserving the constraints by a smooth correction
to the regular part. These variations give \eqref{atom}. In
particular, $u_i^{p-2}\ge\alpha/(|a|+|b|)$ at every atom, so there
are only finitely many.

Testing \eqref{EL} against $u$ and summing \eqref{atom} against
$u_i$, we obtain \eqref{mass-eq} by the two constraints. Thus $a$
equals the minimum and $a\le1$. Since the regular part is a nonzero
nonnegative weak solution in $L^p(\SSS)$, it is smooth and strictly
positive by \cite[Corollary~5.16]{JL}. Finally, the implicit function
theorem realizes every tangent direction as the velocity of an
admissible curve. Minimality therefore gives the stability condition
of Section~\ref{sec:stab}, including variations of the atomic positions.
\end{proof}

\begin{proof}[Proof of Theorem~\ref{high-main}]
Choose a nonnegative minimizer $u$ in \eqref{relaxed-energy}. If its
regular part vanishes, the minimum is one by
Proposition~\ref{attainment}. Otherwise, for $n=1,2$ the equations
and constraints alone give $u\equiv1$ with no atoms by
Theorems~\ref{cr3:rigid} and~\ref{src-n2-rigidity}, respectively.
For $n\ge3$ we use in addition the stability furnished by
Proposition~\ref{attainment} and reach the same conclusion by
Proposition~\ref{three-main} for $n=3$ and
Proposition~\ref{stab-main} for $n\ge4$. Thus the minimum is one
in every dimension.

Let $u\in S^{1,2}(\SSS)$ be nonzero and satisfy \eqref{center}.
Then $|u|/\|u\|_p$ without atoms is admissible in
\eqref{relaxed-energy}. Since $|\HH |u||\le|\HH u|$ almost everywhere,
\[
 \|u\|_p^2\le\|u\|_2^2+\beta\|\HH |u|\|_2^2
 \le\|u\|_2^2+\beta\|\HH u\|_2^2.
\]
If equality holds in \eqref{target}, then $|u|/\|u\|_p$ is a
minimizer without atoms, so $|u|$ is constant. Equality in the
second inequality now gives $\HH u=0$, and the spectral gap implies
that $u$ is constant. Conversely, constants give equality and show
that the coefficient of $\|u\|_2^2$ is optimal.

To prove the sharpness of $\beta$, we return to the family in the
introduction whose critical measures converge to the two antipodal
masses in Proposition~\ref{attainment}. For $e\in\mathbb R^Q$ with
$0<|e|<1$, consider the two extremals
\begin{equation}\label{bubbles}
 \Big(\frac{\sqrt{1-|e|^2}}
 {|1\mp e\cdot(\xi+\mathrm iJ\xi)|}\Big)^n
\end{equation}
of \eqref{ordinary} (see \cite{JLsharp,FL}). With pole $e/|e|$ and
$|e|=\sinh\tau/\cosh\tau$, the functions in \eqref{bubbles} are
precisely $v_\tau$ and $v_{-\tau}$. Each has unit $L^p$ norm,
and their sum satisfies \eqref{center} by antipodal
symmetry. As $|e|\to1$ along a fixed radius, the two critical
measures concentrate at opposite poles and both $L^2$ norms tend
to zero. H\"older's inequality on disjoint neighborhoods of the
poles and on their complement gives
$\int v_{\pm\tau}^{p-1}v_{\mp\tau}\,d\sigma\to0$.
Since $\mathcal P_2v_{\pm\tau}=v_{\pm\tau}^{p-1}$, the mixed term
in the energy also tends to zero. Hence
\[
 \|v_\tau+v_{-\tau}\|_p^p\to2,\qquad
 \|\HH(v_\tau+v_{-\tau})\|_2^2\to2n^2.
\]
Thus the coefficient of $\|\HH u\|_2^2$ in \eqref{target} is at
least $2^{\frac2p-1}/n^2=\beta$.
\end{proof}

\end{document}